\documentclass[11pt,reqno,a4paper]{amsart}

\usepackage[T1]{fontenc}
\usepackage[utf8]{inputenc}
\usepackage{lmodern}
\usepackage[english]{babel}
\usepackage[colorlinks=true,urlcolor=teal,citecolor=magenta,linkcolor=teal,breaklinks=true]{hyperref}
\usepackage{amsthm}
\usepackage{amsmath}
\usepackage{amssymb}
\usepackage{mathtools}
\usepackage[dvipsnames]{xcolor}
\usepackage{enumitem}
\usepackage{graphicx}
\usepackage{tikz}
\usetikzlibrary{decorations.pathreplacing}
\usetikzlibrary{arrows.meta, calc}
\usepackage{comment}

\mathtoolsset{showonlyrefs}
\allowdisplaybreaks
\numberwithin{equation}{section}

\theoremstyle{plain}
\newtheorem{theorem}{Theorem}[section]
\newtheorem{lemma}[theorem]{Lemma}
\newtheorem{proposition}[theorem]{Proposition}
\newtheorem{corollary}[theorem]{Corollary}

\theoremstyle{definition}
\newtheorem{definition}[theorem]{Definition}

\newtheorem{remark}[theorem]{Remark}
\newtheorem{asmpt}[theorem]{Assumption}

\newcommand{\R}{\mathbb{R}}
\newcommand{\N}{\mathbb{N}}
\newcommand{\I}{{\mathrm{I}}}
\newcommand{\df}{\mathrm{d}}
\newcommand{\ceq}{\coloneqq}
\newcommand{\uu}{{u^\perp}}
\renewcommand{\a}{\alpha}
\newcommand{\g}{\gamma}

\renewcommand{\k}{\kappa}
\newcommand{\s}{\sigma}

\newcommand{\cc}{{\Gamma_{\negmedspace\g}}}
\newcommand{\w}{\omega}
\newcommand{\ww}{{\bar \omega}}
\newcommand{\ee}{{\mathbf{e}}}
\newcommand{\<}{\langle}
\renewcommand{\>}{\rangle}
\newcommand{\spt}{{\mathrm{spt}}}
\newcommand{\Aprim}[2]{\sigma_0\!\int_0^{#2}\!A_1^\varphi(#1,\zeta)\,\df\zeta}
\newcommand{\Aprimz}[2]{\int_0^{#2}\!A_1^\varphi(#1,\zeta)\,\df\zeta}
\DeclareMathOperator{\End}{End}
\DeclareMathOperator{\LL}{L}
\DeclareMathOperator{\Ad}{Ad}
\DeclareMathOperator{\sgn}{sgn}

\DeclareMathOperator{\Lie}{Lie}

\definecolor{deepgreen}{rgb}{0.1,0.6,0.1}

\definecolor{corrcolor}{rgb}{0.85,0.4,0.0}

\newcommand{\RFm}{\mbox{\hypersetup{linkcolor=red}\color{red}\footnotemark}}

\begin{document}

\title[Minimality of strongly $C^1$ isolated strictly abnormal curves]{Necessary and sufficient conditions for length-minimality of strongly $C^1$ isolated strictly abnormal curves 
}

\author[F.~Boarotto]{Francesco Boarotto}
\email{francesco.boarotto@gmail.com}

\author[N.~Paddeu]{Nicola Paddeu}
\address{ENSTA Paris, 828 Bd des Maréchaux, 91120 Palaiseau, France}
\email{nicola.paddeu@ensta.fr}

\author[A.~Socionovo]{Alessandro Socionovo}
\address{ENSTA Paris, 828 Bd des Maréchaux, 91120 Palaiseau, France}
\email{alessandro.socionovo@ensta.fr}

\subjclass[2020]{53C17}              
\keywords{sub-Riemannian geometry, abnormal curves, length-minimizing curves}  

\begin{abstract}
We study the local length-minimality of strictly abnormal curves (that are not nice abnormal) in a class of three-dimensional sub-Riemannian manifolds. For such curves, we introduce the property of being strongly $C^1$-isolated. Then, we prove a necessary and sufficient condition for strongly $C^1$-isolated curves to be locally length-minimizing. Finally, through a reduction procedure, we derive a length-minimality criterion for abnormal curves in metabelian Carnot groups of rank two.
\end{abstract}

\maketitle
\tableofcontents

\section{Introduction}

The study of geodesics is one of the central
problems in sub-Riemannian geometry. By the Pontryagin Maximum Principle, there are two non-disjoint classes of candidate curves to be geodesics, named \emph{normal} and
\emph{abnormal} curves.
Normal curves are always smooth and locally length-minimizing. Abnormal curves are much less well
understood. For a long time it was believed that every geodesic was normal
\cite{Str86, Str89}. Montgomery proved this to be false in
\cite{Mon94}, giving the first example of a \emph{strictly abnormal}
geodesic, i.e., a length-minimizing curve that is abnormal but not normal.

The first general criterion for the minimality of abnormal curves is due to
Liu and Sussmann \cite{LS95}. Agrachev and Sarychev later gave an alternative
proof using chronological calculus \cite{AgrachevSarychev1995}.
Further examples of strictly abnormal geodesics have been found since then,
see \cite{CJMRSSS25,RSS25,CLN26}. However, the minimality of each of them has been proved by an ad hoc
argument, and no criterion beyond the one of Liu and Sussmann is available. In
particular, no condition that is both necessary and sufficient for the
minimality of strictly abnormal curves is known. In this paper, we give a necessary and sufficient criterion for the local
minimality of a particular class of abnormal curves in a family of three-dimensional sub-Riemannian
manifolds.

On $\R^3$ with coordinates $x=(x_1,x_2,x_3)$ we consider the distribution with orthonormal frame
\begin{equation}\label{eq:frame-intro}
X_1(x)=\partial_1,\qquad X_2(x)=\partial_2+A(x_1,x_2)\,\partial_3,\qquad A\in\R[x_1,x_2], \partial_1A\not \equiv 0.
\end{equation}
In this setting, a horizontal curve $\gamma$ is abnormal if and only if it is supported in the Martinet surface $\{x\in\R^3\mid \partial_1 A(x)=0\}$. In the following, we denote $A_1\ceq\partial_1A$. For $v\in\R^2$, we also denote $X_v\ceq v_1X_1+v_2X_2$.

Let $q>1$ and $d>0$. We assume the polynomial $A_1$ to be $q$-homogeneous of degree $d$.
{
\addtocounter{theorem}{-1}
\renewcommand{\thetheorem}{H}
\begin{asmpt}[$q$-homogeneity of degree $d$]
    \label{a:homogeneous}
    We assume that
\begin{enumerate}[label=\textup{(H)}, ref=\textup{(H)}]
\item\label{H1} $A_1(t x_1,t^qx_2)=t^d A_1(x_1,x_2)$, for all $t>0$.
\end{enumerate}
\end{asmpt}
}
Under Assumption \ref{a:homogeneous}, the Martinet surface is the union of the images of the curves $\R_+\ni t\mapsto (at, b t^q,x_3)$, with $a,b,x_3\in \R$ such that $A_1(a,b)=0$. For $c,c_-\in\R$, define
\begin{equation}
    \varphi:\R\to\R, \quad \varphi(x)\ceq
    \begin{cases}
        cx^q, \quad & x\ge0,
        \\
        c_-|x|^q, \quad & x<0.
    \end{cases}
\end{equation}
The graph of $\varphi$ is supported in the Martinet surface if and only if $A_1(1,c)=A_1(-1,c_-)=0$.

\begin{definition}
    \label{def:gammaintro}
    We define $\g:\R\to\R^3$ as the horizontal curve such that $(\g_1,\g_2)$ is the arc-length reparameterization of the graph of $\varphi$ and $\gamma(0)=0$, with $\gamma_1$ increasing. 
\end{definition}

In the following, we assume that $\gamma$ is abnormal, i.e., $A_1(1,c)=A_1(-1,c_-)=0$. Given an abnormal lift $\lambda:\R\to (\R^3)^*$ of $\g$, and denoting $u=(u_1,u_2)\ceq(\dot\g_1,\dot\g_2)$, we define the \emph{Legendre coefficient} of $\gamma$ at $t\in\R$ as
\begin{equation}
\label{eq:definition-Legendre-coefficient}
c_\gamma(t)\ceq\langle\lambda(t),[[X_u,X_\uu],X_\uu](\g(t))\rangle,
\end{equation}
where $u^\perp\ceq(-u_2,u_1)$. We point out that $c_\gamma$ depends on the choice of the lift $\lambda$. For corank-one extremals, covectors associated to $\gamma$ form a $1$-dimensional vector space and $c_\gamma$ is determined up to rescaling by a constant. 
Up to change the sign of $\lambda$, we have $c_\gamma\geq0$ if and only if the curve $\gamma$ satisfies the Legendre condition, while $c_\g>0$ if and only if the curve satisfies the strong Legendre condition, see \cite{AgrachevSarychev1995}. All curves with $c_\gamma(t)\neq 0$ for all $t$ on an interval are smooth and locally length-minimizing on that interval, see \cite{LS95}. Thus, both the regularity and minimality of such curves are completely understood. The next natural case to consider is that of curves that are nice abnormal on an open interval and then admit a \textit{degeneracy point}, that is, a time $t$ at which $c_\gamma(t)=0$.
This is the case that we investigate in this article.
Our next assumption is that $\gamma$ is \emph{nice abnormal} in some interval outside the origin, that is, the Legendre coefficient is not constantly 0.
{
\addtocounter{theorem}{-1}
\renewcommand{\thetheorem}{L}
\begin{asmpt}[Legendre condition and nice abnormal at a point]
\label{a:niceabnormal}
    We assume that $c_\g\ge0$ and $c_\gamma \not \equiv 0$ on every branch which is not a segment.
\end{asmpt}
}

Finally, in this article, we assume the curve $\gamma$ to be strongly $C^1$ isolated.

{
\addtocounter{theorem}{-1}
\renewcommand{\thetheorem}{S}
\begin{asmpt}[{{Strongly $C^1$-isolated}}]
    \label{a:C1isolata}
    We assume that
    \begin{itemize}
        \item[(i)] $\displaystyle \sgn(\partial_2A_1(1,c))\int_0^{\eta} A_1(1,c+\tau)\df \tau \geq 0$, for all $\eta\in\R$;
        \item[(ii)] $\displaystyle \sgn(\partial_2A_1(1,c))\int_0^{\eta} A_1(-1,c_-+\tau)\df \tau \geq 0$, for all $\eta\in\R$;
        \item[(iii)] if $c\ne0$, for all $\eta\in\R$ with $\sgn(\eta)=\sgn(c)$ there holds
        \begin{equation}
            \sgn(\partial_2A_1(1,c)) \int_0^{\eta} A_1(1,c+\tau)\df \tau >0;
        \end{equation}
        \item[(iv)] if $c_-\ne0$, for all $\eta\in\R$ with $\sgn(\eta)=\sgn(c_-)$ there holds
        \begin{equation}
           \sgn(\partial_2A_1(1,c)) \int_0^{\eta} A_1(-1,c_-+\tau)\df \tau >0.
        \end{equation}
        \item[(v)] 
           $A_1(0,1)\neq0$ and the curvature $\kappa$ of $(\gamma_1,\gamma_2)$, parametrized with respect to the first coordinate, satisfies
            $\displaystyle \int_{-1}^{1}|\kappa(\xi)|^{\frac{d+q}{d}}\df\xi<+\infty$. 
        \end{itemize}
\end{asmpt}
}
When $\gamma$ has an isolated degeneracy point, Assumptions \ref{a:C1isolata}(i)(ii) are equivalent for $\gamma$ to be $C^1$-isolated, see Proposition \ref{prop:C1-isolated}. Assumptions \ref{a:C1isolata}(iii)(iv) make this property strict (and therefore quantitative away from the degeneracy points) in the region where competitors gain length. Finally, Assumption \ref{a:C1isolata}(v) makes the property of being $C^1$-isolated quantitative in a neighborhood of the boundary of the set of degeneracy points.

Our main result is a necessary and sufficient condition, within the class defined by \ref{a:homogeneous}, for $\gamma$ to be locally length-minimizing.

\begin{theorem}
    \label{thm:MAIN}
    Let $\R^3$ be the sub-Riemannian manifold with horizontal orthonormal frame \eqref{eq:frame-intro} and let $\gamma:\R\to\R^3$ be the curve defined in Definition \ref{def:gammaintro}. Assume that $A_1$ is $q$-homogeneous, that $c_\g\ge0$ with $c_\g\not \equiv0$ on every branch of $\gamma$ which is not a segment, and that $\g$ is strongly $C^1$ isolated. Then, $\gamma$ is locally length-minimizing if and only if
\begin{equation}
    \label{C}
    \tag{C}
    \text{there is $C_0>0$ such that} \quad t^4k_\gamma(t)^4\leq C_0c_\gamma(t), \quad \text{for a.e. $t\in [-1,1]$,}
\end{equation}
where $k_\gamma$ is the (Euclidean) curvature of $(\gamma_1,\gamma_2)$ in $\R^2$.
\end{theorem}

We point out that Theorem \ref{thm:MAIN} deals with the minimality of $\g$ as a union of two arcs of parabolas, with some degeneracy point (the point $\gamma(0)$) that belongs to the interior of the domain. If one wants to prove the minimality of just one arc of parabola, with a degeneracy point at the boundary, then it is enough to assume only (i) and (iii) in Assumption \ref{a:C1isolata}. The fact that competitors start at a degeneracy point makes the proof easier since we can get a direct estimate of the gain of length near the degeneracy point. Therefore, we do not need to assume the quantitative condition Assumption \ref{a:C1isolata}(v).

Theorem~\ref{thm:MAIN} recovers all the results in \cite{S25, CJMRSSS25,RSS25}, see Section \ref{sec:applications}. We still emphasize that the primary purpose of this article is not to provide examples, rather to establish a necessary and sufficient criterion for minimality. A second important aspect of our approach is that the criterion is rooted in a concrete geometric idea. Ever since the first example of a strictly abnormal minimizer was introduced, the underlying intuition has been that strictly abnormal extremals are isolated in the $C^1$ topology (but not in the $H^1$ topology!) and that this phenomenon should, in certain circumstances, imply minimality (see, for instance, \cite[Section 3]{Mon02}). In this article, we try to formalize this long-standing intuition into a rigorous proof within a very concrete geometrical setting. More precisely, we quantify the property of being $C^1$-isolated through the Legendre coefficient and we show that minimality is in fact governed by the inequality \eqref{C}.

\subsection{Metabelian Carnot groups}

From Theorem~\ref{thm:MAIN} and a reduction procedure to dimension $3$ we deduce a minimality criterion in metabelian Carnot groups of rank $2$.

Let $G$ be a metabelian Carnot group of rank $2$ and first layer $V_1$.
For a curve $\gamma$ starting from the origin, we write $k_\gamma$ for Euclidean curvature of the projection of $\gamma$ to $G/[G,G]$, when it is defined. Moreover, to every $C^1$ abnormal curve $\gamma$ with control $u\in L^2(I,V_1)$ and covector $\lambda$, we identify $\dot \gamma(0)$ and $\dot \gamma(0)^{\perp} $ as elements in the Lie algebra and we define the Legendre coefficient
\begin{equation}
\label{eq:Legendre-groups}
    c^G_\gamma(t)\ceq \lambda \Ad_{\gamma(t)}[[\dot\gamma(0), \dot\gamma(0)^\perp] , \dot\gamma(0)^\perp]
\end{equation}
We recall that abnormal geodesics in rank-2 metabelian Carnot groups are $C^1$ and almost everywhere analytic, therefore we do not lose generality in restrict to $C^1$ curves when we investigate the minimality properties of abnormal curves, see \cite{LPS24}.\

We define a polynomial $Q_\lambda$ which describes the dominant part of the end-point map, in a neighborhood of $u$, along the direction which is not annihilated by $\lambda$.
Since in a metabelian Carnot group $G$ of rank $2$, for $\xi\in[\mathfrak g,\mathfrak g]$, the polynomial function $g\mapsto \Ad_g \xi$ is $[G,G]$-invariant, with a slight abuse of notation we identify it as a polynomial function over $G/[G,G]\simeq \R^2$.

\begin{theorem}
\label{thm:intro-metabelian}
Let $G$ be a metabelian Carnot group of rank $2$, $X_{12}$ a vector spanning the second layer, and $\pi:G\to G/[G,G]$ the projection to the abelianization. Let $\g:\R\to G$ be a $C^1$ abnormal curve with covector $\lambda\in T^*_{1_G}G$ and $\gamma(0)=1_G$. Let $c_\gamma$ be the associated Legendre coefficient and $k_\gamma$ the Euclidean curvature of $\pi\gamma$.
Assume that
\begin{itemize}
    \item[1.] the polynomial $Q_\lambda\ceq \lambda \Ad X_{12}$ is $q$-homogeneous of degree $d$;
    \item[2.] $c^G_\g\geq0$ and $c^G_\g\not \equiv 0$ on every branch of $\gamma$ which is not a segment;
    \item[3.] The polynomial $Q_\lambda$ satisfies the same conditions (i)-(v) in Assumption \ref{a:C1isolata} as $A_1$ with $c,c_-\in\R$ such that $(1,c)(-1,c)\in \pi\gamma(\R)$.
\end{itemize}
If there exists $C_0>0$ such that
\begin{equation}
    \label{C-groups}
    \tag{C'}
    \text{$t^4k_\gamma(t)^4\leq C_0c^G_\gamma(t)$, for a.e. $t\in [-1,1]$},
\end{equation}
then $\gamma$ is locally length-minimizing.
\end{theorem}

Thanks to Theorem \ref{thm:intro-metabelian}, we find an example of a non-$C^2$ geodesic in a Carnot group, see Section~\ref{sec:Carnot}.

\subsection{Idea of the proof}
\label{sec:idea-proof}

We sketch here the proof of Theorem \ref{thm:MAIN}.

We start explaining the proof of the minimality when \eqref{C} holds.
The first part is computing the variation of length and end-point (Proposition \ref{lem:variations}) and show that, for every competitor, such variations coincide (up to a small error $o(1)\beta$), to the variation made by a subarc of the competitor $\eta(\xi)\ceq (\xi,Y(\xi))$ of the curve which is monotone with respect to the first coordinate, see Lemma \ref{lem:slicing} and Remark \ref{rem:monotone-curve}.
We then investigate the variation of end-point for curves monotone with respect to the first coordinate. We bound quantitatively the variation of the third component of the end-point in terms of $Y$, the Legendre coefficient $c_\gamma$ and the curvature $k_\gamma$, see
Propositions \ref{prop:legendre-coeff-appare-in-aprim}-\ref{prop:legendre-coeff-appare-in-aprim-nbh}. We then substitute such a bound in the variation of length and estimate it in terms of the variation of the-end-point, see Corollaries \ref{cor:estimate-length-out-singularity}-\ref{cor:estimate-length-nbh-singularity}. For curves monotone with respect to the first coordinate, we deduce that a positive variation of length implies a positive variation of the third component of the end-point. For arbitrary competitors, this is not always the case, it depends on the comparison between the error made by approximating the variation of end-point and the error made approximating the variation of length. This is condition \eqref{C}.

To prove that $\gamma$ is not locally length-minimizing if \eqref{C} does not hold, we find shorter competitors: we perform a cut of the curve $\gamma$ using a curve monotone in the first coordinate, for which we know the explicit variations of length and end-point. We then use the ball-box theorem to show that this cut can be completed to a curve of shorter length having the same end-point as $\gamma$.

\vspace{4mm}
\noindent \textbf{Acknowledgments.} 
We warmly thank Roberto Monti for his invaluable help in the development of this paper. Indeed, this project originated from a series of discussions we had with Roberto in 2024, during which we had the idea of proving length-minimality by exploiting the differential expansion of the end-point map. 
This idea led us to introduce the Legendre coefficient, which represents the weight appearing in the second differential of the end-point map.
Even before that discussion, Roberto was suggesting 
to prove the minimality of the curve presented in Appendix A. Furthermore, the assumption that the dominant part of the end-point map is sign-definite (which later became the notion of strong $C^1$-isolated curve) emerged from a discussion we had with Roberto in Padova one year later.
We are therefore deeply grateful to Roberto for his many suggestions and insightful comments, which helped us to develop this work in the right direction.

N.  Paddeu  was  partially  supported  by  the Swiss National Science Foundation (grant P500-2242163, ‘Geodesics in sub-Finsler manifolds with symmetries’). A. Socionovo  benefited from the support of the Fondation Mathématique Jacques Hadamard.

\vspace{4mm}

\noindent \textbf{AI statement.} The exposition of this article was revised with the assistance of Claude Opus 5.5 (Anthropic), which helped the authors identify and correct several minor mistakes and inaccuracies. All the ideas underlying the article, as well as all the statements of the results, were originally formulated by the authors. AI tools were used primarily to improve the exposition and to check technical details in the proofs.

There are, however, two significant exceptions to this general account. First, the idea of parameterizing competitors with respect to the first coordinate, rather than with respect to time (Lemma \ref{lem:slicing}), was first suggested during a revision carried out with Claude Opus 5.5 (Anthropic). Since this idea led to a substantial simplification of the original proof, we decided to adopt it.

Second, Appendix A was entirely developed with the assistance of Claude Opus 5.5 (Anthropic), by asking it to extend our original result so as to also establish the minimality of the example in Section \ref{ex:roberto}. We subsequently revised the argument and take responsibility for its correctness, but we do not claim authorship of the underlying contribution. We nevertheless decided to include this particular example in an appendix, as we believe it may help guide future research over the minimality of abnormal curves.

\section{The setting in dimension $3$}
\label{sec:setting}

On $\R^3$ with coordinates $x=(x_1,x_2,x_3)$ we consider the sub-Riemannian manifold with horizontal orthonormal frame
\begin{equation}\label{eq:frame}
X_1=\partial_1,\qquad X_2=\partial_2+A\,\partial_3,\qquad A\in\R[x_1,x_2], \partial_1A\not\equiv0.
\end{equation}
The distribution $\Delta\ceq \mathrm{span}\{X_1,X_2\}$ is bracket generating since $\partial_1 A$ is a non-zero polynomial. We denote $A_1\ceq\partial_1 A$ and we define the step $s=s(x)\in\N$ at $x$ as
\begin{equation}
\label{eq:def-step}
    s(x)=2+\min \{k\in\N\mid \partial_1^i\partial_2^j A_1(x)\neq 0, \; i+j=k \}.
\end{equation}
A curve $\eta:[0,T]\to\R^3$, $T>0$, is \emph{horizontal} (or {\em admissible}) if it is absolutely continuous and a.e. tangent to $\Delta$. The control $u\in L^1([0,T],\R^2)$ of $\eta$ is $u\ceq(\dot\eta_1,\dot\eta_2)$ and the length of $\eta$, denoted by $\LL(\eta)$ or $\LL(u)$, is
\begin{equation}
    \LL(\eta)=\LL(u)\ceq\int_0^T|u(t)|\df t.
\end{equation}
The sub-Riemannian distance between $x,y\in \R^3$ is the infimum among the length of horizontal curves joining $x,y$. A horizontal curve $\eta:[0,T]\to \R^3$ is \emph{length-minimizing} if $\LL(\eta)=d(\eta(0),\eta(T))$.

To every control $u\in L^1([0,T],\R^2)$ and every $x\in \R^3$ we associate the horizontal curve $\eta_u:=\eta_{u,x}:[0,T]\to \R^3$ such that $\eta_u(0)=x$, $(\eta_{u,1},\eta_{u,2})'=u$ and
\begin{equation}\label{eq:third}
\eta_{u,3}(t)=\eta_{u,3}(0)+\int_0^tA(\eta_{u,1},\eta_{u,2})\,\dot \eta_{u,2}\df \tau .
\end{equation}
Every horizontal curve is determined by its projection $((\eta_u)_{1},(\eta_u)_{2})$ and its initial point, and its length is the Euclidean length of its projection.

We denote by $\End_x^T:L^2([0,T],\R^2)\to \R^3$ the map
\begin{equation}
    \End_x^T(u):=\eta_{u,x}(T), \quad \text{for all $u\in L^2([0,T],\R^2)$}
\end{equation}

We denote by $\pi$ the projection in the first two coordinates, that is
\begin{equation}
    \label{eq:proj}
    \pi:\R^3\to\R^2, \quad \pi(x)=\pi x=(x_1,x_2).
\end{equation}

\begin{definition}
\label{def:goh3D}
A horizontal curve $\eta:I\to\R^3$, $0\in I\subset\R$, is Goh abnormal if and only if $A_1(\pi\eta(t))=0$ for all $t\in I$. In this case, the curve
\begin{equation}
\label{eq:3D-lift}
\lambda:I\to(\R^3)^*, \quad \lambda(t)\ceq\df x_3-A(\pi\eta(t))\df x_2,
\end{equation}
is an abnormal lift of $\eta$. Moreover, if $u= \pi\dot\eta$ is the control of $\eta$, we define the Legendre coefficient of $\eta$ as
\begin{equation}
    c_\eta(t)\ceq \langle \lambda(t),[[X_{u(t)},X_{\uu(t)}],X_{\uu(t)}](\eta(t)) \rangle, \quad t\in I.
\end{equation}
\end{definition}

\subsection{The candidate curve to minimality.}
\label{sec:the-curve}
Let $q>1$ and $c_\pm\in\R$. Define $c\ceq c_+$. Let $\varphi:\R\to\R$ defined by
\begin{equation}
    \label{eq:phi}
    \varphi(x)\ceq
    \begin{cases}
        c_+x^q=cx^q, \quad &\text{for } x\geq0,\\
        c_-|x|^q, &\text{for } x<0.
    \end{cases}
\end{equation}

A horizontal curve $\eta$ with $\spt(\pi\eta)\subset\mathrm{graph}(\varphi)$ is abnormal iff $A_1(1,c)=0$ when $\spt(\pi\eta)\cap\mathrm{graph}(\varphi|_{(0,\infty)})\neq \emptyset$, and $A_1(-1,c_-)=0$ when $\spt(\pi\eta)\cap\mathrm{graph}(\varphi|_{(-\infty,0)})\neq \emptyset$. We assume $\gamma|_{[0,+\infty)}$ to be abnormal, that is, $A_1(1,c)=0$.
\begin{definition}
    \label{def:I}
    We define $\I\subseteq\R$ as the maximal interval such that curves with projection taking values in $\mathrm{graph}(\varphi|_\I)$ are abnormal, that is
    \begin{equation}
        \I\ceq
        \begin{cases}
            [0,+\infty), \quad &\text{if } A_1(1,c)=0\neq A_1(-1,c_-),\\
            \R, &\text{if } A_1(\pm1,c_\pm)=0.
        \end{cases}
    \end{equation}
\end{definition}

\begin{definition}
    \label{def:gamma}
    We define $\gamma:\R\to\R^3$ as the horizontal curve such that $(\gamma_1,\gamma_2)$ is the arc-length parameterization of the graph of $\varphi$, with $\g_1$ increasing, and $\g(0)=0$.
\end{definition}

If $c_+=c_-=0$, then $\pi\g$ is a segment, and thus $\g$ is a geodesic.
In the following, we assume that $\gamma$ is not a segment, that is, up to a reflection, we assume
\begin{equation}
\label{eq:c+>0}
    c=c_+>0 \qquad \text{and} \qquad \g|_{[0,+\infty)} \text{ is abnormal}.
\end{equation}

\begin{remark}
\label{rem:dico}
We introduce the dichotomy in Definition \ref{def:I} for the interval $\I$ to allow us to present a unified proof of local length-minimality, covering both a single branch of the parabola and the entire curve.

The arguments in the two cases are largely identical. However, when considering only one branch of the parabola, the assumption $A_1(-1,c_-)=0$ (i.e., that the other branch of $\gamma$ is abnormal) is not needed; and Assumptions (i) and (iii) in Assumption \ref{a:C1isolata} suffice. We therefore treat the two cases simultaneously, highlighting only the points at which the arguments differ and providing alternative arguments where necessary.
\end{remark}

In the following, for every $s>0$, we denote $\I_s\ceq \I\cap[-s,s]$.

The main aim of this paper is to deduce necessary and sufficient conditions for $\gamma$ to be length minimizing via the comparison between the curvature of $(\g_1,\g_2)$ and the Legendre coefficient $c_\g$ defined in \eqref{eq:definition-Legendre-coefficient}. To do this, the first step is to show that the behavior of the Legendre coefficient is described by $\partial_2 A_1(\gamma_1,\gamma_2)$.

\begin{proposition}
\label{lem:conto-c}
Let $\g$ be as in Definition \ref{def:gamma} and let $c_\gamma$ be its Legendre coefficient with respect to the covector $\lambda(t)\ceq \df x_3-A(\pi\gamma(t)) \df x_2$. Then, for all $T>0$ there exists $C>0$ such that for all $t\in \I_T$
\begin{align}
\label{eq:conto-c}
\frac{1}{C}|\partial_2A_1(\gamma_1(t),\gamma_2(t))|&\leq |c_\g(t)| \leq C|\partial_2A_1(\gamma_1(t),\gamma_2(t))|,\\
\sgn(c_\gamma(t))&=-\sgn (\partial_2A_1(\gamma_1(t),\gamma_2(t))).
\end{align}
\end{proposition}

\begin{proof}
We compute
\begin{align}
    [X_u,X_\uu]&=(u_1^2+u_2^2)A_1\partial_3=A_1\partial_3,\\
    [[X_u,X_\uu],X_\uu] &= (u_2 \partial_1A_1-u_1\partial_2A_1)\partial_3\\
     [[X_u,X_\uu],X_u] &= -(u_1 \partial_1A_1+u_2\partial_2A_1)\partial_3.
\end{align}
Hence by Definition \ref{def:goh3D} we have
\begin{equation}
\label{eq:contoc-legendre-1}
    c_\g(t) =u_2 \partial_1A_1(\pi\gamma(t))-u_1\partial_2A_1(\pi\gamma(t)).
\end{equation}
Moreover, by Goh conditions we have
\begin{equation}
  0=  \frac{\df}{\df t} [X_u,X_\uu](\gamma(t))= -  [[X_u,X_\uu],X_u](\gamma(t)) = (u_1 \partial_1A_1(\pi\gamma(t))+u_2\partial_2A_1(\pi\gamma(t)))\partial_3
\end{equation}
Since $u_1 >0$, we deduce that
\begin{equation}
    \partial_1A_1(\pi\gamma(t)) = -\frac{u_2}{u_1}  \partial_2A_1(\pi\gamma(t)).
\end{equation}
Substituting in \eqref{eq:contoc-legendre-1} gives
\begin{equation}
\label{eq:contoc-finale}
     c_\g(t) = -(u_1+\frac{u_2^2}{u_1} )\partial_2A_1(\pi\gamma(t)))  = -\frac{1}{u_1}\partial_2A_1(\pi\gamma(t)).
\end{equation}
Being $u_1 >0$, \eqref{eq:contoc-finale} proves the proposition with $C\ceq \max\{ \max_{I_T} u_1, \frac{1}{\min_{I_T} u_1} \}$.
\end{proof}

In this article, we assume $c_\gamma$ to satisfy the weak Legendre condition and have a non-degeneracy point, see Assumption \ref{a:niceabnormal}. By Proposition \ref{lem:conto-c}, this is equivalent to assume the following.
{
\addtocounter{theorem}{-1}
\renewcommand{\thetheorem}{L'}
\begin{asmpt} [Legendre condition and nice abnormal at a point - Equivalent form]
    \label{a:niceabnormal-equiv}
    We assume that, over $I$, $\partial_2A_1(\gamma_1(t),\gamma_2(t))$ is sign definite and that $\partial_2A_1(\gamma_1(t),\gamma_2(t)) \not \equiv 0$ on every branch of $\gamma$ that is not a segment.
\end{asmpt}
}

We conclude this preliminary section introducing the notion of $q$-norm. For $x\in\R^2$, we define $\|x\|_q\ceq|x_1|+|x_2|^{\frac1q}$, so that $\|(\mu x_1,\mu^qx_2)\|_q=\mu\|x\|_q$ for every $\mu>0$.

\begin{remark}
    \label{lem:g}
    Since $A_1$ is $q$-homogeneous of degree $d$, each monomial $x_1^ax_2^b$ of $A_1$ satisfies $a+qb=d$. Since by Assumption \ref{a:niceabnormal-equiv} we have $\partial_2A_1\not\equiv 0$, there exists at least one monomial $x_1^ax_2^b$ with $b\ge 1$, hence $\partial_2A_1$ is $q$-homogeneous of degree $ d-q\ge0$. Consequently,
\begin{equation}
\label{eq:lem:g:item-ii}
   \partial_2A_1(\pm\xi,c_{\pm}\,\xi^q)=\xi^{d-q}\partial_2A_1(\pm1,c_{\pm}), \quad \xi>0,
\end{equation}
and there exists $C_A>0$ such that for all $x\in\R^2$
\begin{align}
    \label{eq:lem:g:item-iii}
  |A_1(x)|&\le C_A\|x\|_q^d\\
 |\partial_2A_1(x)|&\le C_A\|x\|_q^{d-q}.
\end{align}
\end{remark}

By \eqref{eq:lem:g:item-ii} we have $\partial_2A_1(\gamma_1(t),\gamma_2(t))=|\gamma_1(t)|^{d-q}\partial_2A_1(\sgn(\gamma_1(t)),c_{\sgn(\gamma_1(t))})$.
In view of Proposition \ref{lem:conto-c} and being $\gamma_1(t)=t+o(t)$, for every compact set $J$, we get that there exists $C>0, C',C''\geq 0$, with $(C',C'')\neq(0,0)$ by Assumption \ref{a:niceabnormal-equiv}, such that, for all $t\in J$,
\begin{equation}
\label{eq:ordine-c-gamma}
\begin{split}
    C' |t|^{d-q} \leq  c_\gamma(t)\leq C |t|^{d-q}, \quad \text{if } t>0,\\
    C'' |t|^{d-q} \leq  c_\gamma(t)\leq C |t|^{d-q}, \quad \text{if } t<0.
\end{split}
\end{equation}
In this article, we assume $C'\neq0$.
Moreover, as $t\to0$ the curvature $k_\g$ of $(\g_1,\g_2)$ satisfies $k_\gamma(t)=q(q-1)c_{\sgn t}|t|^{q-2}(1+o(1))$. Thus, we rewrite condition \eqref{C} in Theorem \ref{thm:MAIN} as a direct inequality involving only $d$ and $q$, that is
\begin{equation}
\label{eq:C-coi-numeri}
\tag{C''}
 \text{\eqref{C} holds} \iff d-q\le4q-4.
\end{equation}

Since $\gamma_1$ is invertible, we define the Legendre coefficient parametrized with respect to the $x_1$-coordinate, that is,
\begin{equation}
    \label{eq:legendre-ascissa}
    \cc(\xi):=c_\gamma(\gamma_1^{-1}(\xi))\geq 0.
\end{equation}
Being $\gamma_1(t)=t+o(t)$, by  \eqref{eq:ordine-c-gamma} and Proposition \ref{lem:conto-c}, for every compact interval $J$, there exists a constant $C'>0$ such that, for all $\xi\in J\setminus\{0\}$, there holds

\begin{equation}
\label{eq:ordine-Gamma}
 \cc(\xi)\leq C' |\xi|^{d-q}.
\end{equation}
\begin{equation}
\label{eq:Gamma-partial-2}
  \frac{1}{C'} |\partial_2A_1(\xi,\varphi(\xi))| \leq  \cc(\xi)\leq C' |\partial_2A_1(\xi,\varphi(\xi))|.
\end{equation}

\section{Variations of the end-point and of the length}
\label{sec:variations}

In this section, we start to build the proof of Theorem \ref{thm:MAIN}. From now on, $q>1$ and $c,c_-\in\R$ are fixed, and $\varphi,\gamma$ are defined as in \eqref{eq:phi} and Definition \ref{def:gamma}. We assume that $A_1$ is $q$-homogeneous of degree $d>0$ and that $\gamma|_\I$ is an abnormal curve. We stress once again that, according to Definitions \ref{def:gamma}-\ref{def:I} and Remark \ref{rem:dico}, this assumption means that, depending on $c,c_-$, the curve $\g$ is either a parameterization of one branch of the graph $\varphi$ or a parameterization of the entire graph of $\varphi$.

We also assume that $\gamma|_\I$ satisfies the weak Legendre condition and that its Legendre coefficient is not constantly $0$, see Assumption \ref{a:niceabnormal}. 

For $\rho>0$, we restrict $\gamma$ to the interval $\I_\rho=[-\rho,\rho]\cap\I$ and we denote $\gamma_\rho\ceq \gamma|_{\I_\rho}$.  We call $t_-$ and $t_+$ the minimum and maximum of $\I_\rho$. (in particular, $t_+=\rho$). We denote $L_0\ceq t_+-t_-$ the length of $\gamma_{\rho}$  and with $x_\pm\ceq\g_1(t_\pm)$ the first coordinate of $\gamma$ at the extrema of the interval. We denote with $u$ the control of the curve $[0,L_0]\ni t\mapsto \g(t_-+ t)$, with base point $\g(t_-)$.


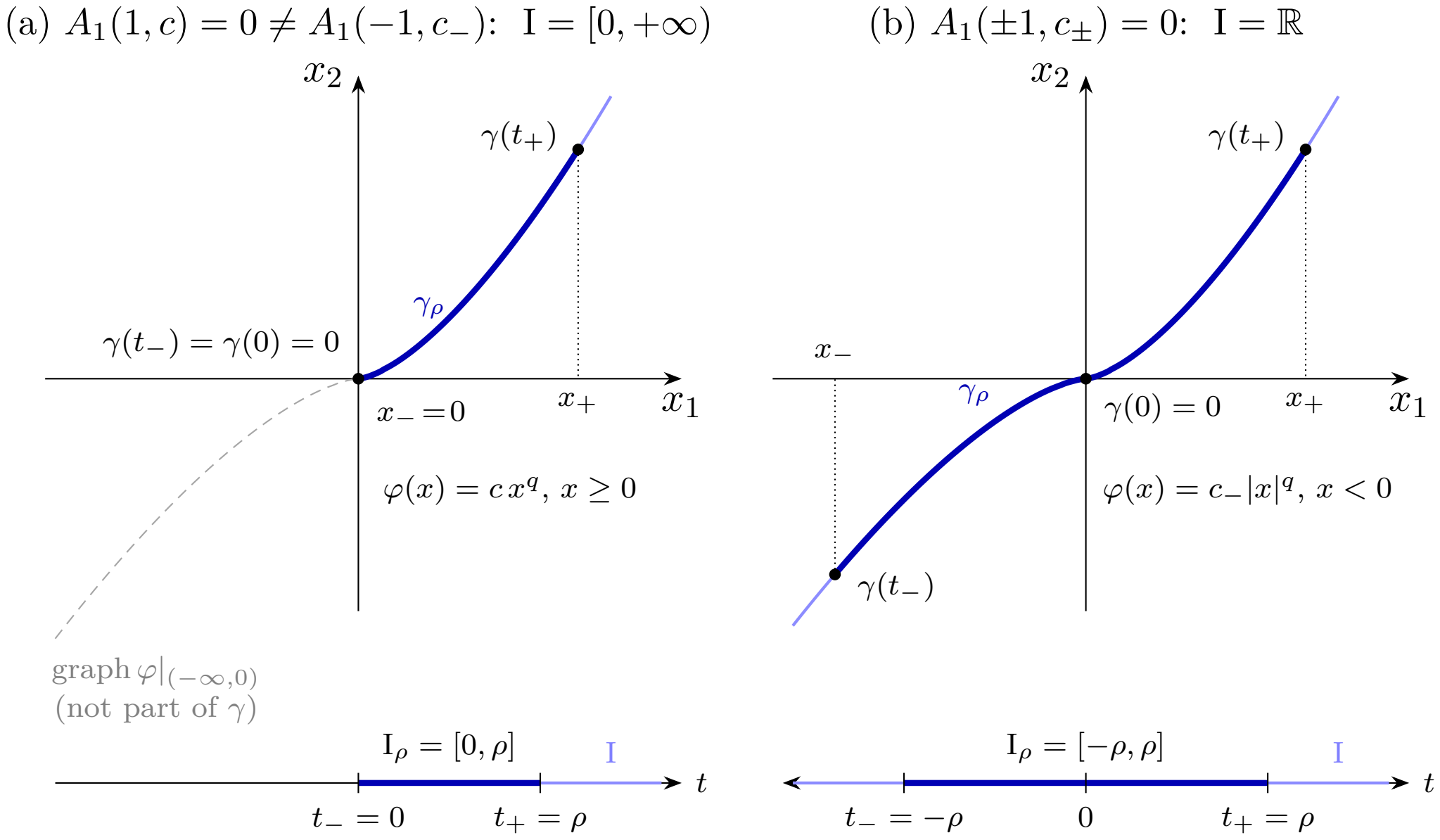
\begin{figure}[ht]
\centering
\begin{tikzpicture}[scale=1.9,
  >=Stealth,
  graphphi/.style={gray!70, densely dashed, thin},
  gammarho/.style={blue!70!black, line width=1.6pt},
  gammaI/.style={blue!45, line width=0.8pt},
  dot/.style={circle, fill, inner sep=1.1pt}]

\begin{scope}
  \node at (0,1.75) {\small (a) $A_1(1,c)=0\neq A_1(-1,c_-)$:\ \ $\I=[0,+\infty)$};
  \draw[->] (-1.55,0) -- (1.6,0) node[below] {$x_1$};
  \draw[->] (0,-1.15) -- (0,1.5) node[left] {$x_2$};
  \draw[graphphi, domain=-1.5:0, samples=60] plot (\x,{-0.7*(-\x)^1.5});
  \draw[graphphi, domain=0:1.25, samples=60] plot (\x,{(\x)^1.5});
  \node[gray, font=\scriptsize, align=center, anchor=north] at (-1.0,-1.3) {$\mathrm{graph}\,\varphi|_{(-\infty,0)}$\\ (not part of $\g$)};
  \draw[gammaI, domain=1.0876:1.25, samples=20] plot (\x,{(\x)^1.5});
  \draw[gammarho, domain=0:1.0876, samples=60] plot (\x,{(\x)^1.5});
  \node[dot] at (0,0) {};
  \node[font=\scriptsize, anchor=south east] at (-0.02,0.03) {$\g(t_-)=\g(0)=0$};
  \node[dot] at (1.0876,1.1342) {};
  \node[font=\scriptsize, anchor=east] at (1.06,1.2) {$\g(t_+)$};
  \draw[densely dotted] (1.0876,1.1342) -- (1.0876,0);
  \node[font=\scriptsize, below] at (1.0876,0) {$x_+$};
  \node[font=\scriptsize, anchor=north west] at (0.02,-0.04) {$x_-\!=\!0$};
  \node[blue!70!black, font=\scriptsize, anchor=west] at (0.2,0.35) {$\g_\rho$};
  \node[font=\scriptsize] at (0.75,-0.55) {$\varphi(x)=c\,x^q$, $x\ge0$};
\end{scope}

\begin{scope}[xshift=3.6cm]
  \node at (0,1.75) {\small (b) $A_1(\pm1,c_\pm)=0$:\ \ $\I=\R$};
  \draw[->] (-1.55,0) -- (1.6,0) node[below] {$x_1$};
  \draw[->] (0,-1.15) -- (0,1.5) node[left] {$x_2$};
  \draw[gammaI, domain=-1.45:-1.2416, samples=20] plot (\x,{-0.7*(-\x)^1.5});
  \draw[gammaI, domain=1.0876:1.25, samples=20] plot (\x,{(\x)^1.5});
  \draw[gammarho, domain=-1.2416:0, samples=60] plot (\x,{-0.7*(-\x)^1.5});
  \draw[gammarho, domain=0:1.0876, samples=60] plot (\x,{(\x)^1.5});
  \node[dot] at (0,0) {};
  \node[font=\scriptsize, anchor=north west] at (0.02,0) {$\g(0)=0$};
  \node[dot] at (1.0876,1.1342) {};
  \node[font=\scriptsize, anchor=east] at (1.06,1.2) {$\g(t_+)$};
  \node[dot] at (-1.2416,-0.9685) {};
  \node[font=\scriptsize, anchor=west] at (-1.2,-1.03) {$\g(t_-)$};
  \draw[densely dotted] (1.0876,1.1342) -- (1.0876,0);
  \node[font=\scriptsize, below] at (1.0876,0) {$x_+$};
  \draw[densely dotted] (-1.2416,-0.9685) -- (-1.2416,0);
  \node[font=\scriptsize, above] at (-1.2416,0) {$x_-$};
  \node[blue!70!black, font=\scriptsize] at (-0.55,-0.08) {$\g_\rho$};
  \node[font=\scriptsize] at (0.8,-0.55) {$\varphi(x)=c_-|x|^q$, $x<0$};
\end{scope}

\begin{scope}[yshift=-2.0cm]
  \draw[->] (-1.5,0) -- (1.6,0) node[right] {\scriptsize $t$};
  \draw[gammaI] (0,0) -- (1.5,0);
  \draw[gammarho] (0,0) -- (0.9,0);
  \foreach \p/\l in {0/{t_-=0},0.9/{t_+=\rho}} {\draw (\p,0.05)--(\p,-0.05); \node[font=\scriptsize,below] at (\p,-0.05) {$\l$};}
  \node[font=\scriptsize, above] at (0.45,0.03) {$\I_\rho=[0,\rho]$};
  \node[font=\scriptsize, above, blue!50] at (1.25,0.03) {$\I$};
  \begin{scope}[xshift=3.6cm]
  \draw[<->] (-1.5,0) -- (1.6,0) node[right] {\scriptsize $t$};
  \draw[gammaI] (-1.45,0) -- (1.5,0);
  \draw[gammarho] (-0.9,0) -- (0.9,0);
  \foreach \p/\l in {-0.9/{t_-=-\rho},0/0,0.9/{t_+=\rho}} {\draw (\p,0.05)--(\p,-0.05); \node[font=\scriptsize,below] at (\p,-0.05) {$\l$};}
  \node[font=\scriptsize, above] at (0,0.03) {$\I_\rho=[-\rho,\rho]$};
  \node[font=\scriptsize, above, blue!50] at (1.25,0.03) {$\I$};
  \end{scope}
\end{scope}
\end{tikzpicture}
\caption{The objects introduced in Section~\ref{sec:variations}, projected onto the $(x_1,x_2)$-plane. Thick: $\g_\rho=\g|_{\I_\rho}$; thin blue: the rest of
$\g|_{\I}$; dashed gray: the part of $\mathrm{graph}\,\varphi$ that is not in the image of $\g|_\I$.
Drawn with $q=\frac32$, $c=1$, $c_-=-\frac{7}{10}$.}
\label{fig:setup}
\end{figure}

\begin{definition}
    \label{def:competitor}
    Let $\rho,\ell>0$ and $\omega:[0,\ell]\to\R^3$ be a horizontal curve with control $\tilde u\in L^2([0,\ell],\R^2)$. We say that $\omega$, or equivalently $\tilde u$, is a competitor for $\gamma_\rho$ if $|\tilde u|=1$ a.e. in $[0,\ell]$, $\ell\le L_0$, $\w(0)=\g(t_-)$, and $\w_i(\ell)=\g_i(t_+)$ for $i=1,2$.
\end{definition}

The proof of Theorem \ref{thm:MAIN} consists either in showing that, for $\rho>0$ small enough, every competitor $\w$ that has the same end-point of $\gamma_\rho$ coincides with $\gamma_\rho$ itself, or in finding a shorter competitor that realizes the end-point. To this end, we need to describe the variation of length and end-point made by competitors. We start by introducing the following objects. The idea behind these definitions is to parametrize $\gamma$ and the competitors with respect to the $x_1$-coordinate when computing the variations of length and end-point. This simplifies some arguments and computations in the next sections. We set
\begin{align}
&\Theta\ceq\arctan\varphi',
\\
&K\ceq\sin\Theta=\frac{\tan \Theta}{\sqrt{1+\tan\Theta^2}}=\frac{\varphi'}{\sqrt{1+\varphi'^2}},
\\
&\kappa\ceq K'=\varphi''\big(1+\varphi'^2\big)^{-{\frac{3}{2}}}\ \text{on }\R\setminus\{0\},
\label{eq:kappapiccolo}
\\
&c_*\ceq\max\{c,|c_-|\}
\\
&\kappa_*\ceq \max\{\varphi''(1),|\varphi''(-1)|\}=q(q-1)c_*,
\label{eq:k*}
\\
&\kappa_\flat\ceq
    \begin{cases}
        \min\{\varphi''(1),|\varphi''(-1)|\},  & c_-\neq0
        \\
        \varphi''(1), & c_-=0.
    \end{cases}
    \label{eq:kbemolle}
\end{align}
If $t,\xi\in\R$ are such that $\pi\g(t)=(\xi,\varphi(\xi))$, then the function $\Theta(\xi)$ is the angle made by $\pi\dot\gamma$ with the $x_1$-axis at the time $t$, while the function $\kappa(\xi)$ is the (Euclidean) curvature $k_\g$ of $\pi\g$ at time $t$.

For a competitor $\omega$ with control $\tilde u$ we write $\ww_2\ceq \omega_2-\varphi(\omega_1)$, so that
\begin{equation}
    \pi\w(t)=(\w_1(t),\varphi(\w_1(t))+\ww_2(t))
\end{equation}
Let $\mathbf e\ceq(\cos\Theta(\w_1),\sin\Theta(\w_1))$. We define the Liu-Sussmann cost of the competitor $\w$ as
\begin{equation}
    \beta=\int_0^\ell \big( 1 - \langle \pi\dot \w(t),\mathbf{e}(t)\rangle \big)\df t.
\end{equation}

\begin{figure}[ht]
\centering
\begin{tikzpicture}[scale=2.2,
    >={Stealth[length=2.2mm]},
    every node/.style={font=\small}]
  \pgfmathsetmacro{\cp}{0.35}   
  \pgfmathsetmacro{\cm}{0.15}   
  \pgfmathsetmacro{\xa}{-1.2}   
  \pgfmathsetmacro{\xb}{2.7}    
  \pgfmathsetmacro{\xs}{1.0}    
  \pgfmathsetmacro{\amp}{0.09}  
  \pgfmathsetmacro{\xz}{-0.3}   
  \pgfmathsetmacro{\sL}{1.5}    
  \pgfmathsetmacro{\hL}{0.17}   
  \pgfmathsetmacro{\rL}{0.42}   
  \pgfmathsetmacro{\aL}{47}     
  \pgfmathsetmacro{\phis}{\cp*\xs*\xs}
  \pgfmathsetmacro{\ys}{\amp*(\xs-\xa)*(\xb-\xs)*(\xs-\xz)}
  \coordinate (Q) at (\xs,\phis);
  \coordinate (P) at (\xs,\phis+\ys);
  \pgfmathsetmacro{\xe}{1.95}   
  \pgfmathsetmacro{\The}{atan(2*\cp*\xe)}        
  \coordinate (R) at (\xe,{\cp*\xe*\xe});

  \draw[->,gray] (-1.5,0) -- (3.2,0) node[below left,black] {$x_1$};
  \draw[->,gray] (0,-0.25) -- (0,2.8) node[below left,black] {$x_2$};

  \draw[very thick,black,domain=\xa:0,samples=60] plot (\x,{\cm*\x*\x});
  \draw[very thick,black,domain=0:\xb,samples=80] plot (\x,{\cp*\x*\x})
        node[right] {$\pi\gamma(t_+)$};
  \fill (\xa,{\cm*\xa*\xa}) circle (0.9pt) node[left] {$\pi\gamma(t_-)$};
  \fill (\xb,{\cp*\xb*\xb}) circle (0.9pt);

  \begin{scope}[declare function={
      EL(\s)=exp(-((\s-\sL)/\hL)^2);
      bx(\s)=\s;
      by(\s)=(\s<0)*\cm*\s*\s+(\s>=0)*\cp*\s*\s+\amp*(\s-\xa)*(\xb-\s)*(\s-\xz);
      ltt(\s)=-2.6*1.5*(\s-\sL)*EL(\s);  
      lnn(\s)=\rL*EL(\s);                
    }]
  \draw[thick,blue!70!black,domain=\xa:\xb,samples=500,smooth]
     plot ({bx(\x)+ltt(\x)*cos(\aL)-lnn(\x)*sin(\aL)},
           {by(\x)+ltt(\x)*sin(\aL)+lnn(\x)*cos(\aL)});
  \end{scope}
  \node[blue!70!black] [left] at (1.0,1.6) {$w=(\omega_1,\omega_2)$};

  \draw[densely dotted] (P) -- (\xs,0) node[below] {$\omega_1(t)$};
  \draw[densely dotted] (P) -- (0,\phis+\ys) node[left] {$\omega_2(t)$};
  \draw[densely dotted] (Q) -- (0,\phis) node[left] {$\varphi(\omega_1(t))$};

  \draw[red!70!black,very thick] (Q) -- (P)
     node[pos=0.8,right=1pt] {$\bar\omega_2(t)$};

  \draw[densely dotted] (R) -- (\xe,0) node[below] {$\xi$};
  \draw[gray,thin] ($(R)+(\The:-0.5)$) -- ($(R)+(\The:1.25)$);
  \draw[gray,thin,dashed] (R) -- ++(0.75,0);
  \draw[thick] ($(R)+(0.4,0)$) arc[start angle=0,end angle=\The,radius=0.4];
  \node[right] at ($(R)+(0.5*\The:0.44)$) {$\Theta(\xi)$};
  \draw[->,very thick,orange!80!black] (R) -- ($(R)+(\The:1)$)
     node[below right=-1pt] {$\mathbf e(\xi)$};
  \fill (R) circle (1pt);

  \fill[blue!70!black] (P) circle (1pt);
  \node[blue!70!black,above left] at (P) {$w(t)$};
  \fill (Q) circle (1pt);
\end{tikzpicture}
\caption{A competitor $w=(\omega_1,\omega_2)$ of $\gamma_\rho$. We show the tangent vector $\mathbf e(\xi)=(\cos\Theta(\xi),\sin\Theta(\xi))$ to $\pi\gamma$ at $\gamma_1=\xi$ and the angle $\Theta(\xi)$ between this vector and the $x_1$-axis. The vertical distance from $w(t)$ to the graph is
$\bar\omega_2(t)=\omega_2(t)-\varphi(\omega_1(t))$.}
\label{fig:notation}
\end{figure}
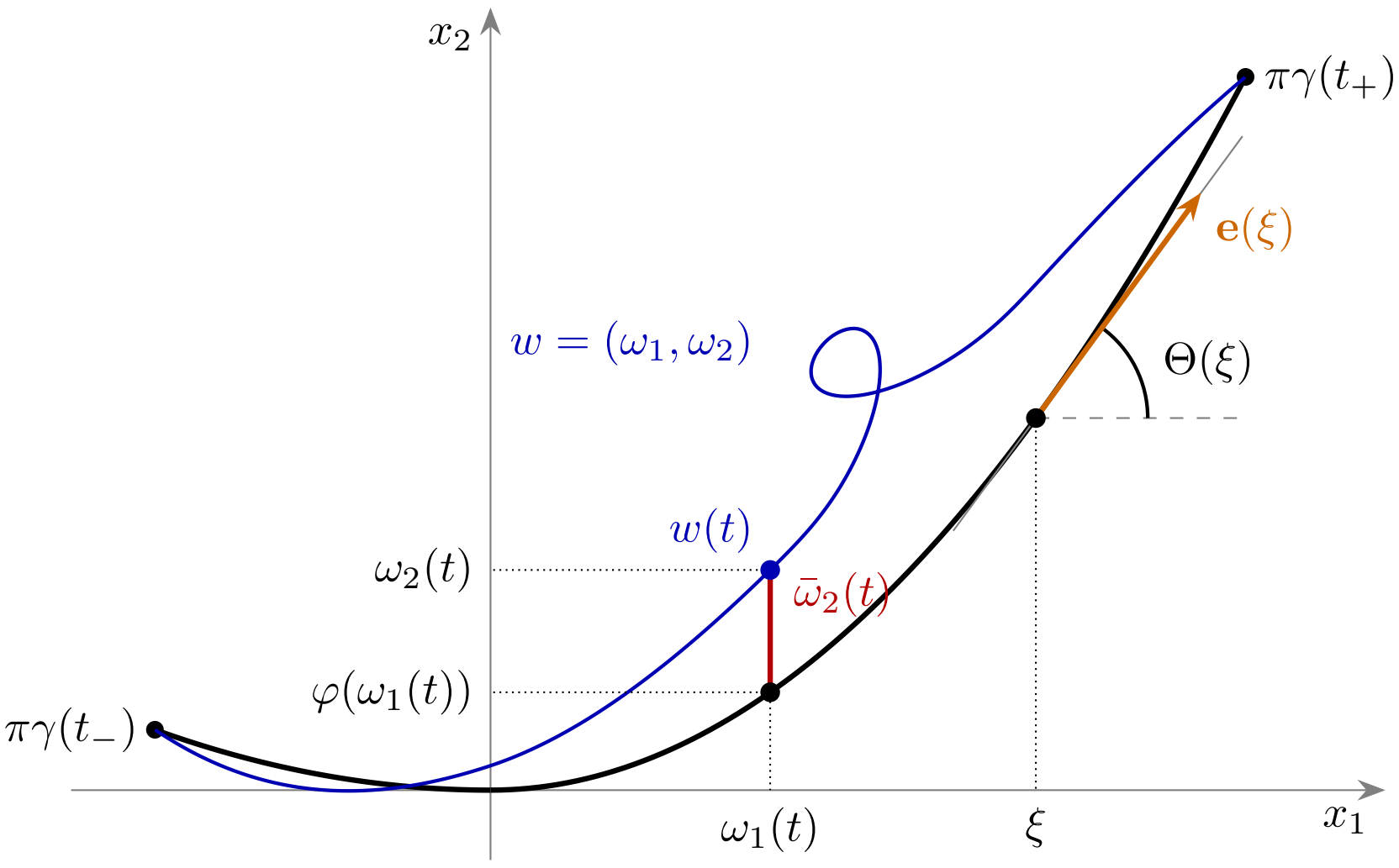

For $\rho>0$, a function $a\in L^1([-3\rho,3\rho]\times[-1,1],\R)$ and continuous in the second variable, and a competitor $\omega$, we define

\begin{equation}
\mathcal J[a]\ceq-\int_0^\ell\Big(\int_0^{\omega_1(\tau)}a\big(\xi,\bar\omega_2(\tau)\big)\df\xi\Big)\,\dot \ww_2(\tau)\df\tau.
\end{equation}
With abuse of notation, we allow the functional $\mathcal J$ to be evaluated at one-variable functions. In this case, the function $a$ is meant to be a function $a(\xi,\eta)=a(\xi)$ of the variable $\xi$. In particular, for $a(\xi,\eta)=\kappa(\xi)$ we have
\begin{equation}
    \mathcal{J}[\kappa]=-\int_0^\ell K(\w_1(\tau))\dot\ww_2(\tau)\df\tau.
\end{equation}

\begin{remark}
    The objects $\mathbf{e},\beta,\mathcal{J}$,  depend on the competitor $\w$. From now on, we omit the dependence of these objects on the competitor.
\end{remark}

The first step in the proof of Theorem \ref{thm:MAIN} is to write both the variation of length and the variation of the end-point in terms of the functional $\mathcal J$. From now on, for $\xi,\zeta\in\R$, we denote
\begin{equation}
    A_1^\varphi(\xi,\zeta)\ceq A_1(\xi,\varphi(\xi)+\zeta)
\end{equation}

\begin{proposition}[Variations of the length and of the end-point]
\label{lem:variations}
For every competitor $\tilde u\in L^\infty([0,\ell],\R^2)$ we have
\begin{enumerate}[label=\textup{(\roman*)}]
\item $\LL(u)-\LL(\tilde u)=\mathcal J[\kappa]-\beta$;
\item $\End(\tilde u)-\End(u)=\big(0,\,0,\,-\mathcal J[A_1^\varphi]\big)$;
\item if $\beta=0$, then $\ell=L_0$ and $\tilde u=u$.
\end{enumerate}
\end{proposition}

\begin{proof}
(i)
Since $\varphi'=\tan(\Theta)$, we have a.e.
\begin{equation}
    \frac{\df}{\df t}\int_{\w_1(0)}^{\w_1(t)}(1+\varphi'(\tau)^2)^{{\frac{1}{2}}}\df\tau=\frac{\dot\w_1(t)}{\cos\Theta(\w_1(t))}.
\end{equation}
Since $\langle \pi\dot\omega,\ee \rangle=\frac{\dot\w_1} {\cos\Theta(\w_1)}+K(\w_1)\dot\ww_2$, we deduce
\begin{equation}
    1=1-\langle \pi\omega,\ee \rangle + \frac{\df}{\df t}\int_{\w_1(0)}^{\w_1(t)}(1+\varphi'(\tau)^2)^{{\frac{1}{2}}}\df\tau + K(\w_1)\dot\ww_2
\end{equation}
We then integrate over $[0,\ell]$. Since $x_-=\g_1(t_-)=\w_1(0)$, $x_+=\g_1(t_+)=\w_1(\ell)$, since  $\int_{x_-}^{x_+}(1+\varphi'^2)^{{\frac{1}{2}}}\df\tau=L_0$, and since $K(\w_1)=\int_0^{\w_1}\kappa\df\tau$, we get $\ell=\beta+L_0-\mathcal J[\kappa]$, which is our claim.

(ii) The equality in the first two components is the definition of a competitor. To compare the third components, we write the $1$-form $A\,\df x_2$ as the sum of the differential of a function $\Psi$ and of a remainder. We use on $\R^2$ the coordinates $(x_1,\tilde x_2)$, where $\tilde x_2\ceq x_2-\varphi(x_1)$. In these coordinates, we have $(x_1,\tilde x_2)\circ\pi\w=(\w_1,\ww_2)$, while $\pi\g\subset\{\tilde x_2=0\}$ because $\g_2=\varphi(\g_1)$. Set
\begin{equation}
\Psi(x_1,\tilde x_2)\ceq\int_0^{x_1}A\big(\xi,\varphi(\xi)+\tilde x_2\big)\varphi'(\xi)\df\xi+\int_0^{\tilde x_2}A(0,\zeta)\df\zeta .
\end{equation}
We compute $\partial_{x_1}\Psi$ and $\partial_{\tilde x_2}\Psi$, using $\varphi\in C^1$ and $\varphi(0)=0$. We have
\begin{align}
        \partial_{x_1}\Psi(x_1,\tilde x_2)&= A(x_1,\varphi(x_1)+\tilde x_2)\varphi'(x_1),\\
        \partial_{\tilde x_2}\Psi(x_1,\tilde x_2)&= \int_0^{x_1} \partial_2 A\big(\xi,\varphi(\xi)+ \tilde x_2\big) \varphi'(\xi)\df\xi +A(0,\tilde x_2)\\
        &= \int_0^{x_1} \left(\frac{\df}{\df \xi} A(\xi,\varphi(\xi)+\tilde x_2) - A_1(\xi,\varphi(\xi)+\tilde x_2)\right)\df\xi + A(0,\tilde x_2)\\
        &= A(x_1,\varphi(x_1)+\tilde x_2) - \int_0^{x_1} A_1(\xi,\varphi(\xi)+\tilde x_2)\df\xi.
\end{align}
Since $\df x_2=\varphi'(x_1)\df x_1+\df\tilde x_2$, we get
\begin{align}
    A(x_1,x_2)\df x_2 &= A(x_1,\varphi(x_1)+\tilde x_2)\varphi'(x_1)\df x_1 + A(x_1,\varphi(x_1)+\tilde x_2)\df\tilde x_2\\
    &= \df\Psi(x_1,\tilde x_2) + \left(\int_0^{x_1} A_1(\xi,\varphi(\xi)+\tilde x_2)\df\xi\right)\df \tilde x_2. \label{eq:one-form}
\end{align}
We denote by $i\pi\g(t)\ceq \pi\g|_{[t_-,t_+]}(t_+-t)$ the reverse parameterization of $\pi\g|_{[t_-,t_+]}$. We integrate \eqref{eq:one-form} along the closed curve obtained by concatenating $\pi\w$ with $i\pi\g$ (we denote the concatenation $\pi\w*i\pi\g$). Since $\df \Psi$ is an exact form with $\Psi\in C^1(\R^2)$, its integral along $\pi\w\ast i\pi\gamma$ vanishes, and we get
\begin{equation}
\label{eq:ho-integrato-le-forme}
  \int_{\pi\w\ast i\pi\gamma}A\,\df x_2  = \int_{\pi\w\ast i\pi\gamma} \Big(\int_0^{x_1}A_1^\varphi(\xi,\tilde x_2)\df\xi\Big)\df \tilde x_2.
\end{equation}
On the one hand, by \eqref{eq:third}, the left hand side of \eqref{eq:ho-integrato-le-forme} is $\End_3(\tilde u)-\End_3(u)$.
On the other hand, $\int_{i\pi\gamma} \Big(\int_0^{x_1}A_1^\varphi(\xi,\tilde x_2)\df\xi\Big)\df \tilde x_2=0$
 because $\pi\g$ is contained in $\{\tilde x_2=0\}$, and therefore  $\df\tilde x_2 (i\pi\g)'=0$ along $\pi\g$ vanishes. Consequently, by $(x_1,\tilde x_2)\circ \pi\w=(\w_1,\ww_2)$, we get
\begin{align}
    \int_{\pi\w\ast i\pi\gamma} \Big(\int_0^{x_1}A_1^\varphi(\xi,\tilde x_2)\df\xi\Big)\df \tilde x_2 &= \int_{\pi\w} \left(\int_0^{x_1}A_1^\varphi(\xi,\tilde x_2)\df\xi\right)\df \tilde x_2\\
    &= \int_0^\ell\Big(\int_0^{\w_1(\tau)}A_1^\varphi\big(\xi,\ww_2(\tau)\big)\df\xi\Big)\dot \ww_2(\tau)\df\tau
    \\
    &= -\mathcal J[A_1^\varphi].
\end{align}

(iii) Assume $\beta=\int_0^\ell(1-\<\pi\dot \w,\ee\>)\df\tau=0$. Since $1-\<\pi\dot \w,\ee\>\geq0$, then $\< \pi\dot \w,\ee \>\equiv 1$, hence $\< \pi\dot \w,\ee^\perp\>=\cos\Theta(\w_1)\dot\ww_2=0$ a.e., which implies $\dot\ww_2=0$ a.e., and thus $\ww_2$ is constant. Since $\ww_2(0)=0$, we have $\ww_2\equiv0$, from which we deduce $\pi\w=(\w_1,\varphi(\w_1))$. Thus, $\w$ is a reparameterization of $\g_\rho$ and $\ell=L_0$.
\end{proof}

\begin{remark}[Legendre coefficient and variation of $\End$]
  The functional $\mathcal J[A_1^\varphi]$ is related to the Legendre coefficient via the Taylor expansion of the primitive of $A_1^\varphi$:
\begin{eqnarray*}
    \int_0^yA_1^\varphi(\xi,\zeta)\,\df\zeta= A_1^\varphi(\xi,0)\,y+\tfrac{1}2\,\partial_2A_1(\xi,\varphi(\xi))\,y^2+O(y^3).
\end{eqnarray*}
The term $A_1^\varphi(\xi,0)$ equals $0$ by Goh conditions, and the coefficient $\partial_2A_1(\xi,\varphi(\xi))$ of the first non-zero term in the Taylor expansion is, up to its sign and to a constant, the Legendre coefficient, see Proposition \ref{lem:conto-c}.
  This is the heuristic reason why (under suitable assumptions on the polynomial $A_1$), the comparison of the variation of length and the variation of the end-points boils down to a comparison between the curvature and the Legendre coefficient.
\end{remark}
\begin{remark}[Liu-Sussmann cost and cone condition from Agrachev-Sarychev]
    In this article, the starting point to prove minimality is the same as in \cite{AgrachevSarychev1995}: imposing that the competitor is shorter we get the condition $\mathcal J[\kappa]\geq \beta$ (In \cite[Section 7]{AgrachevSarychev1995}, having shorter length is $(\dot v,\dot w)\in U$ and $\mathcal J[\kappa]\geq \beta$ rewrites $\dot v=0$).
    Then, instead of following the strategy of \cite{AgrachevSarychev1995}, we take inspiration from \cite{LS95}.
    We cannot rectify the candidate minimal curve with a smooth diffeomorphism as in \cite{LS95}, but, as in \cite{LS95}, we still parametrize the competitor with respect to its first coordinate and  integrate the quantity $1-\langle\pi\dot\w ,\mathbf e\rangle$ to use the estimate on the length (this is $1-u_1$ in the proof of Liu and Sussmann, see the simplified proof of the minimality of nice abnormals in \cite[Section 3.4]{Mon02}). For this reason, we call $\beta$ the Liu-Sussmann cost.

\end{remark}

\begin{definition}
\label{def:Lambda}
For $\xi\in \w_1([0,\ell])$, we define
\begin{itemize}
    \item[(i)] $\tau^-(\xi)\ceq \min\{\tau \mid \w_1(\tau)=\xi\}$ and $\tau^+(\xi)\ceq \max\{\tau \mid \w_1(\tau)=\xi\}$;
    \item[(ii)] $Y(\xi)\ceq \ww_2(\tau^-(\xi))$;
    \item[(iii)] $\Lambda(\xi)\ceq \tau^+(\xi) - \tau^-(\xi)$;
    \item[(iv)] $\displaystyle V(\xi)\ceq \int_{\tau^-(\xi)}^{\tau^+(\xi)} |\dot\ww_2(t)|\df t$;
    \item[(v)] $I_\xi\ceq \ww_2([\tau^-(\xi),\tau^+(\xi)])$;
    \item[(vi)] $\displaystyle Z(\xi)\ceq \max_{\eta\in I_\xi }|\eta|$.
\end{itemize}
For $\xi\notin \w_1([0,\ell])$ we define $Y(\xi)\ceq\Lambda(\xi)\ceq V(\xi)\ceq Z(\xi)\ceq0$ and $I_\xi \ceq\{0\}$.
\end{definition}

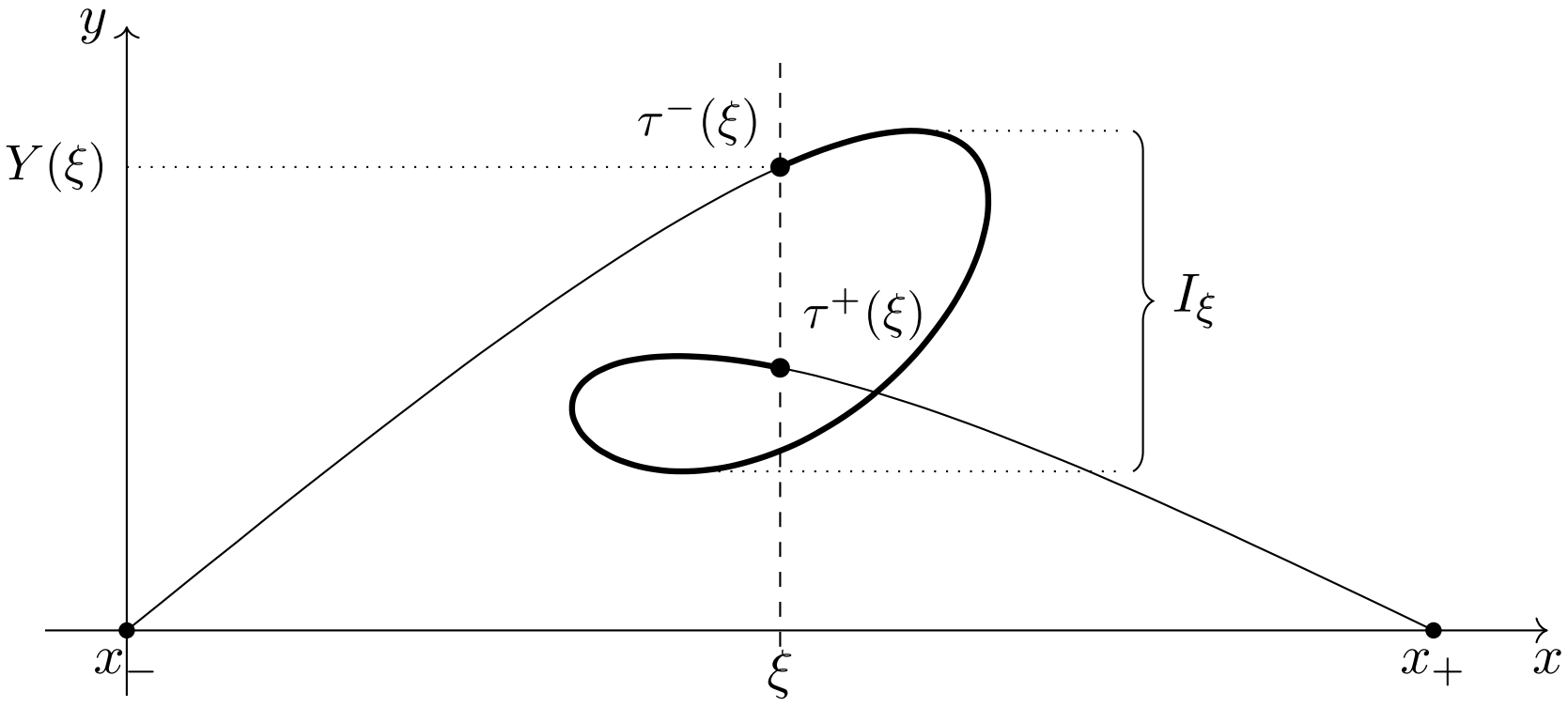
\begin{figure}[ht]
\centering
\begin{tikzpicture}[scale=2.3]
\draw[->] (-0.25,0) -- (4.35,0) node[below] {$x$};
\draw[->] (0,-0.2) -- (0,1.85) node[left] {$y$};
\draw[thin] plot[smooth] coordinates {(0.000,0.000) (0.112,0.090) (0.223,0.180) (0.335,0.269) (0.445,0.358) (0.555,0.445) (0.664,0.530) (0.771,0.613) (0.877,0.694) (0.981,0.773) (1.083,0.849) (1.184,0.921) (1.282,0.991) (1.377,1.056) (1.470,1.118) (1.561,1.177) (1.648,1.231) (1.732,1.280) (1.814,1.326) (1.891,1.367) (1.966,1.403) (2.037,1.435) (2.104,1.462) (2.167,1.485) (2.227,1.503) (2.282,1.516) (2.334,1.525) (2.382,1.529) (2.425,1.529) (2.465,1.525) (2.500,1.517) (2.531,1.505) (2.558,1.489) (2.582,1.470) (2.601,1.447) (2.616,1.421) (2.627,1.393) (2.634,1.362) (2.637,1.328) (2.637,1.293) (2.632,1.256) (2.625,1.217) (2.614,1.177) (2.599,1.136) (2.581,1.095) (2.561,1.053) (2.537,1.011) (2.511,0.970) (2.482,0.929) (2.450,0.888) (2.417,0.849) (2.381,0.810) (2.343,0.773) (2.304,0.738) (2.264,0.705) (2.222,0.673) (2.179,0.644) (2.135,0.617) (2.090,0.592) (2.045,0.570) (2.000,0.550) (1.955,0.533) (1.910,0.519) (1.865,0.507) (1.821,0.498) (1.778,0.492) (1.736,0.488) (1.696,0.487) (1.657,0.489) (1.619,0.492) (1.583,0.499) (1.550,0.507) (1.518,0.517) (1.489,0.529) (1.463,0.543) (1.439,0.558) (1.419,0.575) (1.401,0.592) (1.386,0.611) (1.375,0.630) (1.368,0.650) (1.363,0.669) (1.363,0.689) (1.366,0.708) (1.373,0.727) (1.384,0.745) (1.399,0.762) (1.418,0.778) (1.442,0.793) (1.469,0.806) (1.500,0.817) (1.535,0.826) (1.575,0.833) (1.618,0.838) (1.666,0.840) (1.718,0.840) (1.773,0.837) (1.833,0.831) (1.896,0.823) (1.963,0.811) (2.034,0.797) (2.109,0.780) (2.186,0.759) (2.268,0.736) (2.352,0.710) (2.439,0.682) (2.530,0.650) (2.623,0.616) (2.718,0.579) (2.816,0.540) (2.917,0.499) (3.019,0.455) (3.123,0.410) (3.229,0.362) (3.336,0.314) (3.445,0.263) (3.555,0.212) (3.665,0.160) (3.777,0.107) (3.888,0.054) (4.000,0.000)};
\draw[very thick] plot[smooth] coordinates {(2.000,1.419) (2.068,1.448) (2.133,1.473) (2.194,1.493) (2.251,1.509) (2.304,1.520) (2.354,1.527) (2.399,1.530) (2.441,1.528) (2.478,1.522) (2.512,1.513) (2.541,1.500) (2.567,1.483) (2.588,1.463) (2.606,1.439) (2.619,1.413) (2.629,1.384) (2.635,1.353) (2.637,1.319) (2.636,1.284) (2.631,1.247) (2.622,1.208) (2.611,1.169) (2.596,1.128) (2.578,1.087) (2.557,1.046) (2.533,1.004) (2.506,0.963) (2.477,0.923) (2.446,0.883) (2.413,0.844) (2.377,0.806) (2.340,0.770) (2.301,0.735) (2.261,0.702) (2.219,0.671) (2.176,0.642) (2.133,0.616) (2.089,0.591) (2.045,0.569) (2.000,0.550) (1.955,0.533) (1.911,0.519) (1.867,0.507) (1.824,0.498) (1.781,0.492) (1.739,0.488) (1.699,0.487) (1.660,0.488) (1.623,0.492) (1.587,0.498) (1.554,0.506) (1.523,0.516) (1.494,0.527) (1.467,0.541) (1.443,0.555) (1.422,0.572) (1.404,0.589) (1.389,0.607) (1.378,0.626) (1.369,0.645) (1.364,0.664) (1.363,0.684) (1.365,0.703) (1.371,0.722) (1.381,0.740) (1.394,0.757) (1.412,0.773) (1.433,0.788) (1.459,0.801) (1.488,0.813) (1.522,0.823) (1.559,0.830) (1.601,0.836) (1.646,0.839) (1.696,0.840) (1.749,0.838) (1.806,0.834) (1.867,0.827) (1.932,0.817) (2.000,0.804)};
\draw[dashed] (2,-0.05) -- (2,1.75);
\node[below] at (2,0) {$\xi$};
\node[below] at (0,0) {$x_-$};
\node[below] at (4,0) {$x_+$};
\fill (0,0) circle (0.025);
\fill (4,0) circle (0.025);
\fill (2,1.419) circle (0.03);
\fill (2,0.804) circle (0.03);
\node[above left] at (2,1.419) {\small$\tau^-(\xi)$};
\node[above right] at (2.01,0.83) {\small$\tau^+(\xi)$};
\draw[dotted] (0,1.419) -- (2,1.419);
\node[left] at (0,1.419) {\small$Y(\xi)$};
\draw[dotted] (1.701,0.487) -- (3.05,0.487);
\draw[dotted] (2.404,1.530) -- (3.05,1.530);
\draw[decorate,decoration={brace,amplitude=4pt}] (3.08,1.530) -- (3.08,0.487) node[midway,right=4pt] {$I_\xi $};
\end{tikzpicture}
\caption{A competitor $\tau\mapsto(x(\tau),y(\tau))$ in the coordinates $(x,y)$. The points marked $\tau^-(\xi)$ and $\tau^+(\xi)$ are $(x,y)(\tau^-(\xi))$ and $(x,y)(\tau^+(\xi))$, the first and the last crossing of the line $\{x=\xi\}$. The sub-arc between them is drawn thick: $\Lambda(\xi)$ is its length, $V(\xi)$ is the total variation of $y$ along it, and $I_\xi $ is the set of values of $y$ along it. $Y(\xi)$ is the value of $y$ at the first crossing.}
\label{fig:Lambda}
\end{figure}

The interval $I_\xi $ is compact and contains $Y(\xi)$, with $|\eta-Y(\xi)|\le V(\xi)$ for $\eta\in I_\xi $. Instead, $\Lambda$ measures the length of the sub-arc of the competitor that goes back and forth across the line $\{x_1=\xi\}$, see Figure~\ref{fig:Lambda}. Also, the fact that $\w$ is unit speed and shorter than $\gamma$ implies $I_\xi\subset [-3\rho,3\rho]$.

In the next lemma we write $\mathcal J$ as a sum of two components: the contribution given by a sub-arc of the competitor which can be parametrized in a monotone way with respect to the first coordinate, and the contribution given by sub-arcs of the competitor starting and arriving at the same vertical line $\{x=\xi\}$.

\begin{lemma}
\label{lem:slicing}
For every $\rho>0$ and $a\in L^1([-3\rho,3\rho]\times[-1,1],\R)$ continuous in the second variable, there is $E_a\in L^1(-3\rho,3\rho)$ such that
\begin{equation}
\mathcal J[a]=\int_{x_-}^{x_+}\int_0^{Y(\xi)} a(\xi,\zeta)\df\zeta\df\xi+\int_{-3\rho}^{3\rho}E_a(\xi)\df\xi,\quad |E_a(\xi)|\le V(\xi)\max_{\eta\in I_\xi }|a(\xi,\eta)| .
\end{equation}
\end{lemma}

\begin{proof}
For $|x|\le 3\rho$ and $\eta\in\R$ we write
\begin{equation}
\label{eq:boh}
\int_0^{x}a(\xi,\eta)\df\xi=\int_{-3\rho}^{3\rho}a(\xi,\eta)\big(\mathbf 1_{\{\xi<x\}}-\mathbf 1_{\{\xi<0\}}\big)\df\xi .
\end{equation}
For $\xi\in[-3\rho,3\rho]$ and $\tau\in[0,\ell]$, we define
$g_\xi(\tau)\ceq a\big(\xi,\ww_2(\tau)\big)\dot \ww_2(\tau)$,
so that, applying Fubini's theorem and using \eqref{eq:boh} with $x=\w_1$, we get
\begin{equation}
\mathcal J[a]=-\int_{-3\rho}^{3\rho}\Big(\int_0^\ell g_\xi(\tau)\mathbf 1_{\{\xi<\w_1(\tau)\}}\df\tau-\mathbf 1_{\{\xi<0\}}\int_0^\ell g_\xi(\tau)\df\tau\Big)\df\xi .
\end{equation}
Define $\mathcal A(\xi,\eta)\ceq\int_0^\eta a(\xi,\zeta)\df\zeta$.
Note that $\frac{\df}{\df\tau}\mathcal A\big(\xi,\ww_2(\tau)\big)=g_\xi(\tau)$ for a.e. $\tau\in[0,\ell]$. Hence, for $0\le\tau'\le\tau''\le\ell$, 
\begin{equation}\label{eq:change-of-variables}
\begin{split}
\int_{\tau'}^{\tau''}g_\xi(\tau)\df\tau
=\mathcal A\big(\xi,\ww_2(\tau'')\big)-\mathcal A\big(\xi,\ww_2(\tau')\big).
\end{split}
\end{equation}
In particular, since $\ww_2(0)=\ww_2(\ell)=0$, we have
\begin{equation}
    \label{eq:intgxi=0}
    \int_0^\ell g_\xi(\tau)\df\tau=\mathcal A(\xi,0)-\mathcal A(\xi,0)=0,
\end{equation}
and thus
\begin{equation}
\label{eq:slice-Fubini}
\mathcal J[a]=-\int_{-3\rho}^{3\rho}\int_0^\ell g_\xi(\tau)\mathbf 1_{\{\xi<\w_1(\tau)\}}\df\tau\df\xi .
\end{equation}

If the map $\tau \mapsto \omega_1(\tau)$ were injective, using that $\mathcal A(\xi,\bar\omega_2(\ell))=0$, we would get exactly
\begin{equation*}
   \mathcal J[a]=-\int_{x_-}^{x_+}\int_{\w_1^{-1}(\xi)}^{\ell} g_\xi(\tau)\df\tau\df\xi=
   \int_{x_-}^{x_+} \mathcal A(\xi,Y(\xi)) \df\xi =\int_{x_-}^{x_+}\int_0^{Y(\xi)} a(\xi,\zeta)\df\zeta\df\xi.
\end{equation*}
However, for an arbitrary competitor, the function $\tau\mapsto\w_1(\tau)$ is not monotone, thus we estimate the error made by this approximation.

We define the function $E_a:[-3\rho,3\rho]\to\R$ as
\begin{equation}
    \label{eq:Ea}
    E_a(\xi):= -\int_0^\ell g_\xi(\tau)\mathbf 1_{\{\xi<\w_1(\tau)\}}\df\tau - \mathcal{A}(\xi,Y(\xi))\mathbf 1_{\{x_-<\xi<x_+\}},
\end{equation}
so that, by \eqref{eq:slice-Fubini}, the identity in the statement holds.
It remains to prove the bound on $|E_a(\xi)|$. We divide the proof in the three cases $\xi\notin \w_1([0,\ell])$, $\xi\in \w_1([0,\ell])\setminus(x_-,x_+)$, and $\xi\in (x_-,x_+)$.

If $\xi\notin \w_1([0,\ell])$, then $\w_1-\xi$ has constant sign on $[0,\ell]$, so that the set $\{\xi<\w_1\}$ is either empty or the whole interval $[0,\ell]$, and $\xi\notin(x_-,x_+)$; hence $E_a(\xi)=0$ by \eqref{eq:Ea} and \eqref{eq:intgxi=0}.

If $\xi \in \w_1([0,\ell])\setminus(x_-,x_+)$, then by \eqref{eq:Ea} we have
\begin{eqnarray*}
    E_a(\xi)= -\int_0^\ell g_\xi(\tau)\mathbf 1_{\{\xi<\w_1\}}(\tau)\df\tau.
\end{eqnarray*}
Here there are two cases: either $\xi\leq x_-$ or $\xi\geq x_+$. In the first case, we have $\w_1>\xi$ on $[0,\ell]\setminus[\tau^-(\xi),\tau^+(\xi)]$ and we use \eqref{eq:intgxi=0} to write
\begin{equation}
    E_a(\xi)= \int_0^\ell g_\xi(\tau)\mathbf 1_{\{\xi \geq \w_1\}}(\tau)\df\tau\\
    =
    \int_{\tau^-(\xi)}^{\tau^+(\xi)} g_\xi(\tau)\mathbf 1_{\{\xi \geq \w_1\}}(\tau)\df\tau,
\end{equation}
while for $\xi\geq x_+$, we have $\w_1<\xi$ on $[0,\ell]\setminus[\tau^-(\xi),\tau^+(\xi)]$ and
\begin{eqnarray*}
    E_a(\xi)= -\int_{\tau^-(\xi)}^{\tau^+(\xi)} g_\xi(\tau)\mathbf 1_{\{\xi<\w_1\}}(\tau)\df\tau .
\end{eqnarray*}
In both cases, since $g_\xi(\tau)= a\big(\xi,\ww_2(\tau)\big)\dot \ww_2(\tau)$ and $\ww_2(\tau)\in I_\xi $ for $\tau\in[\tau^-(\xi),\tau^+(\xi)]$, the estimate follows.

If $\xi \in (x_-,x_+)$, then we have
\begin{equation*}
     E_a(\xi)= -\int_0^\ell g_\xi(\tau)\mathbf 1_{\{\xi<\omega_1\}}(\tau)\df\tau - \mathcal{A}(\xi,Y(\xi)).
\end{equation*}
Since $Y(\xi)=\ww_2(\tau^-(\xi))$, then by \eqref{eq:change-of-variables} we have
\begin{equation}
    \mathcal A(\xi,Y(\xi))= -\int_{\tau^{-}(\xi)}^{\ell}g_\xi(\tau)\df\tau.
\end{equation}
Moreover, since $\xi\in(x_-,x_+)$, by definition of $\tau^\pm({\xi})$ we have that $\mathbf 1_{\{\xi<\w_1\}}(\tau)=0$ for all $\tau\leq \tau^{-}(\xi)$ and $\mathbf 1_{\{\xi<\w_1\}}(\tau)=1$ for all $\tau> \tau^{+}(\xi)$. Hence
\begin{equation*}
    \int_0^\ell g_\xi(\tau)\mathbf 1_{\{\xi<\w_1\}}(\tau)\df\tau=\int_{\tau^{+}(\xi)}^{\ell} g_\xi(\tau)\df\tau+\int_{ \tau^{-}(\xi)}^{\tau^{+}(\xi)} g_\xi(\tau)\mathbf 1_{\{\xi<\w_1\}}(\tau)\df\tau,
\end{equation*}
and therefore
\begin{equation}
   E_a(\xi)=\int_{ \tau^{-}(\xi)}^{\tau^{+}(\xi)} g_\xi(\tau)\mathbf 1_{\{\xi\geq \w_1\}}(\tau)\df\tau
   =
   \int_{ \tau^{-}(\xi)}^{\tau^{+}(\xi)} a\big(\xi,\ww_2(\tau)\big)\dot \ww_2(\tau) \mathbf 1_{\{\xi\geq \w_1\}}(\tau)\df\tau,
\end{equation}
and the estimate on $|E_a(\xi)|$ follows trivially.

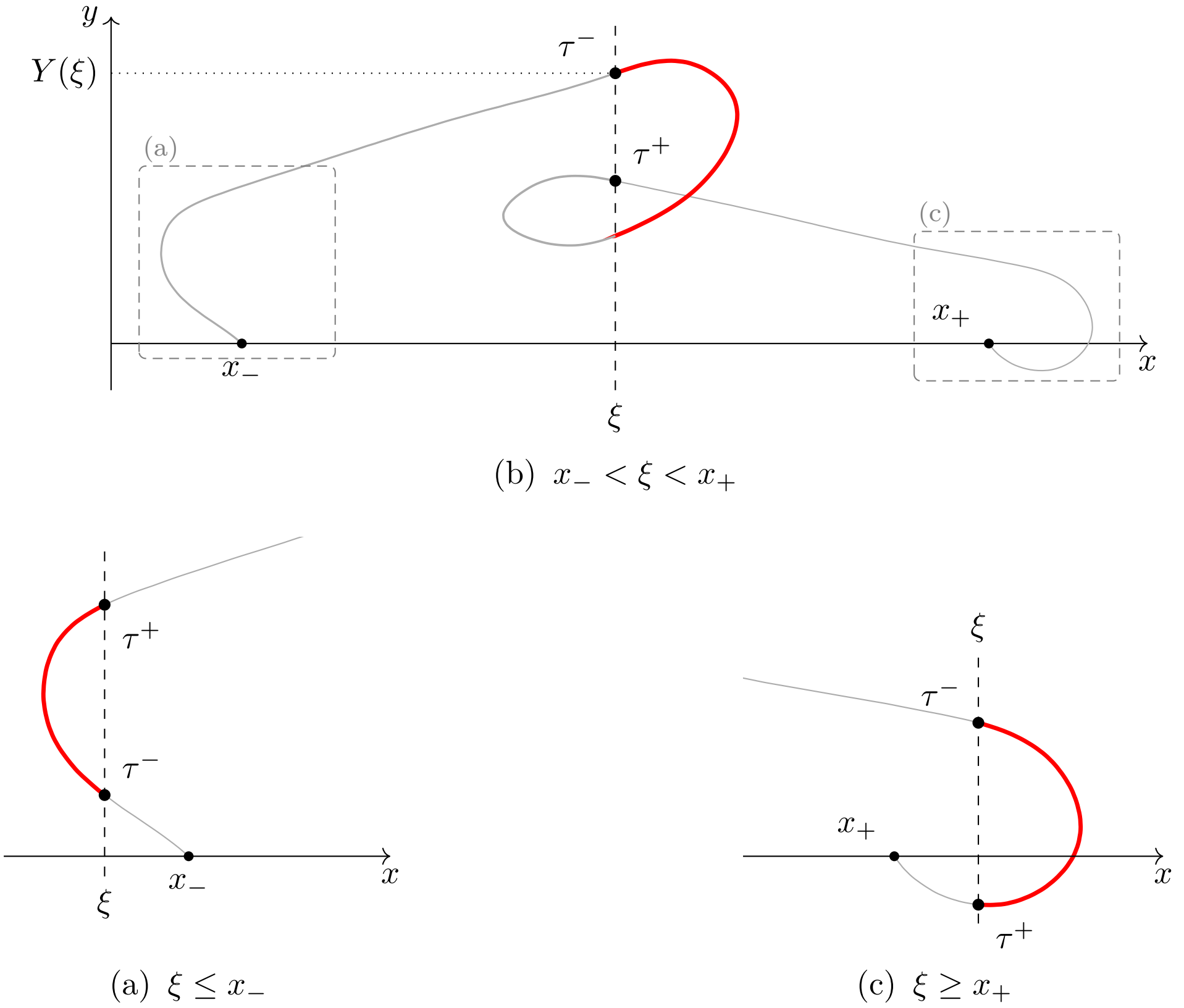
\begin{figure}[h!]
\centering
\tikzset{crossdot/.style={circle,fill,inner sep=0pt,minimum size=3.6pt},
         enddot/.style={circle,fill,inner sep=0pt,minimum size=3pt}}
\def\SlicingCurve{(0.000,0.000) (-0.028,0.024) (-0.059,0.048) (-0.092,0.072) (-0.127,0.096) (-0.162,0.120) (-0.198,0.144) (-0.233,0.170) (-0.268,0.196) (-0.300,0.224) (-0.331,0.253) (-0.358,0.285) (-0.382,0.318) (-0.402,0.353) (-0.417,0.391) (-0.427,0.432) (-0.432,0.474) (-0.430,0.517) (-0.423,0.559) (-0.410,0.598) (-0.392,0.634) (-0.368,0.665) (-0.339,0.693) (-0.305,0.717) (-0.269,0.738) (-0.230,0.757) (-0.190,0.774) (-0.149,0.790) (-0.108,0.804) (-0.067,0.819) (-0.027,0.833) (0.013,0.846) (0.053,0.859) (0.092,0.872) (0.131,0.885) (0.169,0.897) (0.208,0.909) (0.246,0.921) (0.284,0.933) (0.323,0.946) (0.361,0.958) (0.399,0.970) (0.438,0.982) (0.477,0.995) (0.515,1.007) (0.554,1.020) (0.593,1.032) (0.632,1.045) (0.671,1.058) (0.711,1.070) (0.750,1.083) (0.789,1.095) (0.828,1.108) (0.868,1.121) (0.907,1.133) (0.947,1.145) (0.986,1.157) (1.026,1.169) (1.065,1.181) (1.105,1.193) (1.144,1.204) (1.184,1.215) (1.223,1.226) (1.263,1.237) (1.302,1.248) (1.341,1.258) (1.381,1.268) (1.420,1.279) (1.459,1.289) (1.499,1.299) (1.538,1.309) (1.578,1.320) (1.617,1.330) (1.657,1.341) (1.696,1.352) (1.736,1.363) (1.775,1.375) (1.815,1.387) (1.855,1.399) (1.895,1.412) (1.935,1.425) (1.975,1.439) (2.016,1.453) (2.056,1.466) (2.097,1.479) (2.137,1.491) (2.178,1.500) (2.219,1.508) (2.259,1.512) (2.300,1.514) (2.341,1.511) (2.382,1.505) (2.422,1.493) (2.463,1.477) (2.501,1.456) (2.538,1.431) (2.571,1.403) (2.599,1.372) (2.622,1.338) (2.639,1.302) (2.649,1.264) (2.653,1.225) (2.650,1.185) (2.642,1.144) (2.629,1.103) (2.611,1.062) (2.591,1.022) (2.567,0.984) (2.541,0.947) (2.513,0.912) (2.484,0.879) (2.454,0.848) (2.423,0.819) (2.391,0.792) (2.358,0.767) (2.324,0.743) (2.290,0.721) (2.255,0.700) (2.220,0.680) (2.184,0.661) (2.148,0.643) (2.111,0.625) (2.075,0.608) (2.038,0.592) (2.001,0.577) (1.964,0.563) (1.926,0.551) (1.887,0.541) (1.847,0.533) (1.806,0.527) (1.764,0.525) (1.720,0.526) (1.675,0.530) (1.628,0.538) (1.579,0.551) (1.531,0.567) (1.486,0.587) (1.448,0.610) (1.419,0.636) (1.403,0.665) (1.401,0.696) (1.415,0.728) (1.440,0.760) (1.475,0.791) (1.515,0.819) (1.557,0.844) (1.599,0.863) (1.641,0.877) (1.683,0.888) (1.724,0.894) (1.765,0.897) (1.806,0.897) (1.847,0.895) (1.888,0.891) (1.928,0.884) (1.969,0.877) (2.009,0.869) (2.049,0.860) (2.090,0.852) (2.130,0.843) (2.170,0.835) (2.210,0.826) (2.251,0.818) (2.291,0.809) (2.331,0.801) (2.371,0.793) (2.411,0.784) (2.451,0.776) (2.492,0.767) (2.532,0.759) (2.572,0.750) (2.612,0.742) (2.652,0.733) (2.692,0.724) (2.732,0.715) (2.773,0.706) (2.813,0.697) (2.853,0.688) (2.893,0.679) (2.933,0.669) (2.973,0.660) (3.014,0.650) (3.054,0.641) (3.094,0.631) (3.134,0.622) (3.174,0.612) (3.214,0.603) (3.254,0.594) (3.294,0.585) (3.334,0.576) (3.375,0.567) (3.415,0.558) (3.455,0.549) (3.495,0.541) (3.535,0.533) (3.575,0.525) (3.614,0.517) (3.654,0.510) (3.694,0.503) (3.734,0.496) (3.774,0.489) (3.814,0.482) (3.854,0.475) (3.895,0.468) (3.935,0.461) (3.976,0.454) (4.016,0.446) (4.057,0.438) (4.098,0.430) (4.140,0.422) (4.182,0.413) (4.223,0.404) (4.264,0.393) (4.305,0.380) (4.344,0.365) (4.381,0.347) (4.416,0.326) (4.449,0.301) (4.478,0.272) (4.504,0.238) (4.526,0.201) (4.542,0.161) (4.552,0.119) (4.554,0.078) (4.547,0.037) (4.532,-0.001) (4.509,-0.036) (4.479,-0.068) (4.445,-0.095) (4.408,-0.116) (4.368,-0.132) (4.327,-0.142) (4.285,-0.145) (4.243,-0.143) (4.202,-0.136) (4.161,-0.124) (4.123,-0.108) (4.087,-0.086) (4.053,-0.061) (4.024,-0.032) (4.000,0.000)}
\begin{tikzpicture}[scale=2.0,font=\small]
\draw[->] (-0.7,0) -- (4.85,0) node[below] {$x$};
\draw[->] (-0.7,-0.25) -- (-0.7,1.75) node[left] {$y$};
\draw[gray!65] plot[smooth] coordinates {\SlicingCurve};
\draw[gray!65,line width=0.6pt] plot[smooth] coordinates {(0.000,0.000) (-0.028,0.024) (-0.059,0.048) (-0.092,0.072) (-0.127,0.096) (-0.162,0.120) (-0.198,0.144) (-0.233,0.170) (-0.268,0.196) (-0.300,0.224) (-0.331,0.253) (-0.358,0.285) (-0.382,0.318) (-0.402,0.353) (-0.417,0.391) (-0.427,0.432) (-0.432,0.474) (-0.430,0.517) (-0.423,0.559) (-0.410,0.598) (-0.392,0.634) (-0.368,0.665) (-0.339,0.693) (-0.305,0.717) (-0.269,0.738) (-0.230,0.757) (-0.190,0.774) (-0.149,0.790) (-0.108,0.804) (-0.067,0.819) (-0.027,0.833) (0.013,0.846) (0.053,0.859) (0.092,0.872) (0.131,0.885) (0.169,0.897) (0.208,0.909) (0.246,0.921) (0.284,0.933) (0.323,0.946) (0.361,0.958) (0.399,0.970) (0.438,0.982) (0.477,0.995) (0.515,1.007) (0.554,1.020) (0.593,1.032) (0.632,1.045) (0.671,1.058) (0.711,1.070) (0.750,1.083) (0.789,1.095) (0.828,1.108) (0.868,1.121) (0.907,1.133) (0.947,1.145) (0.986,1.157) (1.026,1.169) (1.065,1.181) (1.105,1.193) (1.144,1.204) (1.184,1.215) (1.223,1.226) (1.263,1.237) (1.302,1.248) (1.341,1.258) (1.381,1.268) (1.420,1.279) (1.459,1.289) (1.499,1.299) (1.538,1.309) (1.578,1.320) (1.617,1.330) (1.657,1.341) (1.696,1.352) (1.736,1.363) (1.775,1.375) (1.815,1.387) (1.855,1.399) (1.895,1.412) (1.935,1.425) (1.975,1.439) (2.000,1.447)};
\draw[red,line width=1.3pt] plot[smooth] coordinates {(2.000,1.447) (2.016,1.453) (2.056,1.466) (2.097,1.479) (2.137,1.491) (2.178,1.500) (2.219,1.508) (2.259,1.512) (2.300,1.514) (2.341,1.511) (2.382,1.505) (2.422,1.493) (2.463,1.477) (2.501,1.456) (2.538,1.431) (2.571,1.403) (2.599,1.372) (2.622,1.338) (2.639,1.302) (2.649,1.264) (2.653,1.225) (2.650,1.185) (2.642,1.144) (2.629,1.103) (2.611,1.062) (2.591,1.022) (2.567,0.984) (2.541,0.947) (2.513,0.912) (2.484,0.879) (2.454,0.848) (2.423,0.819) (2.391,0.792) (2.358,0.767) (2.324,0.743) (2.290,0.721) (2.255,0.700) (2.220,0.680) (2.184,0.661) (2.148,0.643) (2.111,0.625) (2.075,0.608) (2.038,0.592) (2.001,0.577) (2.000,0.576)};
\draw[gray!65,line width=0.7pt] plot[smooth] coordinates {(2.000,0.576) (1.964,0.563) (1.926,0.551) (1.887,0.541) (1.847,0.533) (1.806,0.527) (1.764,0.525) (1.720,0.526) (1.675,0.530) (1.628,0.538) (1.579,0.551) (1.531,0.567) (1.486,0.587) (1.448,0.610) (1.419,0.636) (1.403,0.665) (1.401,0.696) (1.415,0.728) (1.440,0.760) (1.475,0.791) (1.515,0.819) (1.557,0.844) (1.599,0.863) (1.641,0.877) (1.683,0.888) (1.724,0.894) (1.765,0.897) (1.806,0.897) (1.847,0.895) (1.888,0.891) (1.928,0.884) (1.969,0.877) (2.000,0.871)};
\draw[dashed] (2.0,-0.25) -- (2.0,1.72);
\node[below] at (2.0,-0.25) {$\xi$};
\node[enddot,label=below:{$x_-$}] at (0,0) {};
\node[enddot,label=above left:{$x_+$}] at (4,0) {};
\node[crossdot,label=above left:{$\tau^-$}] at (2.0,1.447) {};
\node[crossdot,label=above right:{$\tau^+$}] at (2.0,0.871) {};
\draw[dotted] (-0.7,1.447) -- (2.0,1.447);
\node[left] at (-0.7,1.447) {$Y(\xi)$};
\draw[gray,densely dashed,rounded corners=2pt] (-0.55,-0.08) rectangle (0.5,0.95);
\node[gray,above right,inner sep=1pt] at (-0.55,0.95) {\scriptsize(a)};
\draw[gray,densely dashed,rounded corners=2pt] (3.6,-0.2) rectangle (4.7,0.6);
\node[gray,above right,inner sep=1pt] at (3.6,0.6) {\scriptsize(c)};
\node[anchor=north] at (2,-0.55) {(b)\enspace$x_-<\xi<x_+$};
\end{tikzpicture}

\bigskip
\begin{tikzpicture}[scale=3.6,font=\small,baseline=(bl)]
\coordinate (bl) at (0,-0.46);
\begin{scope}\clip (-0.55,-0.2) rectangle (0.5,0.95);
\draw[gray!65] plot[smooth] coordinates {\SlicingCurve};
\draw[red,line width=1.3pt] plot[smooth] coordinates {(-0.250,0.182) (-0.268,0.196) (-0.300,0.224) (-0.331,0.253) (-0.358,0.285) (-0.382,0.318) (-0.402,0.353) (-0.417,0.391) (-0.427,0.432) (-0.432,0.474) (-0.430,0.517) (-0.423,0.559) (-0.410,0.598) (-0.392,0.634) (-0.368,0.665) (-0.339,0.693) (-0.305,0.717) (-0.269,0.738) (-0.250,0.748)};
\end{scope}
\draw[->] (-0.55,0) -- (0.6,0) node[below] {$x$};
\draw[dashed] (-0.25,-0.06) -- (-0.25,0.93);
\node[below] at (-0.25,-0.06) {$\xi$};
\node[enddot,label=below:{$x_-$}] at (0,0) {};
\node[crossdot,label=above right:{$\tau^-$}] at (-0.25,0.182) {};
\node[crossdot,label=below right:{$\tau^+$}] at (-0.25,0.748) {};
\node[anchor=north] at (0,-0.3) {(a)\enspace$\xi\le x_-$};
\end{tikzpicture}\hfill
\begin{tikzpicture}[scale=3.6,font=\small,baseline=(bl)]
\coordinate (bl) at (4,-0.46);
\begin{scope}\clip (3.55,-0.2) rectangle (4.7,0.6);
\draw[gray!65] plot[smooth] coordinates {\SlicingCurve};
\draw[red,line width=1.3pt] plot[smooth] coordinates {(4.250,0.397) (4.264,0.393) (4.305,0.380) (4.344,0.365) (4.381,0.347) (4.416,0.326) (4.449,0.301) (4.478,0.272) (4.504,0.238) (4.526,0.201) (4.542,0.161) (4.552,0.119) (4.554,0.078) (4.547,0.037) (4.532,-0.001) (4.509,-0.036) (4.479,-0.068) (4.445,-0.095) (4.408,-0.116) (4.368,-0.132) (4.327,-0.142) (4.285,-0.145) (4.250,-0.144)};
\end{scope}
\draw[->] (3.55,0) -- (4.8,0) node[below] {$x$};
\draw[dashed] (4.25,-0.2) -- (4.25,0.6);
\node[above] at (4.25,0.6) {$\xi$};
\node[enddot,label=above left:{$x_+$}] at (4,0) {};
\node[crossdot,label=above left:{$\tau^-$}] at (4.25,0.397) {};
\node[crossdot,label=below right:{$\tau^+$}] at (4.25,-0.144) {};
\node[anchor=north] at (4.12,-0.3) {(c)\enspace$\xi\ge x_+$};
\end{tikzpicture}
\caption{The three cases in the proof of Lemma~\ref{lem:slicing}. Panels (a) and (c) enlarge the framed regions of (b) containing the cases $\xi<x_-$ and $\xi>x_+$.
We highlight in red the arcs that contribute to  $E_a$.}
\label{fig:slicing}
\end{figure}
\end{proof}

\begin{remark}
\label{rem:monotone-curve}
In the setting of Lemma \ref{lem:slicing}, if $\w_1:[0,\ell]\to \R$ is invertible, then $\ww_2(t)=Y(\w_1(t))$, $V\equiv 0$ and therefore $E\equiv 0$. In this case, Proposition \ref{lem:variations} and Lemma \ref{lem:slicing} give
   \begin{equation}
       L(u)-L(\tilde u)= \int_{x_-}^{x_+} \kappa(\xi)Y(\xi)\df \xi -\beta
   \end{equation}
\begin{equation}
\label{eq:end-point-monotone-curves}
 \End(\tilde u)-\End(u)=\left(0,0,
   -\int_{x_-}^{x_+} \Aprimz{\xi}{Y(\xi)}\df\xi \right).
\end{equation}
\end{remark}

We define the maximum slope of the curve $\pi\g$ over $[-3\rho,3\rho]$ by setting
\begin{equation}
    \label{eq:def-theta}
    \theta=\theta_\rho\ceq \max\{|\varphi'(\xi)| \mid \xi\in [-3\rho,3\rho]\}= qc_*(3\rho)^{q-1},
\end{equation}
so that $|\varphi'|\le\theta$, $1\le1/\cos\Theta\le1+\theta$, and $|K|\le|\tan\Theta|\le\theta$. Since $K$ is monotone on each half-arc of $\pi\gamma$, then we have
\begin{equation}
\label{eq:stima-normL1-kappa}
    \int_{-3\rho}^{3\rho}|\kappa(t)|\df t=|K(3\rho)|+|K(-3\rho)|\le2\theta.
\end{equation}

In the next lemma we use the fact that competitors have shorter length than $\gamma$ to bound the values of the displacement $Y$ and $V$ from $\gamma$. We also provide a bound for $\beta$ in terms of $\rho$.

\begin{lemma}
\label{lem:cost}
    There exist $\rho_0,C_0>0$ such that for every $\rho\in \big(0,\rho_0)$ and every competitor $\w$ for $\gamma_\rho$, the following hold
\begin{enumerate}[label=\textup{(\roman*)}]

\item we have $\w_1([0,\ell])\subset[x_--\beta,x_++\beta]$;
\item  we have $\|V\|_\infty\le2\beta$, $\displaystyle\int_\R V(\xi)\df\xi\le4\beta^2$ and $\displaystyle\int_\R V(\xi)^2\df\xi\le8\beta^3$;
\item  $\beta\le C_0\rho^{2q-1}$ and $\|\ww_2\|_\infty\le C_0\rho^q$;
\item if $\tau\in[0,\ell]$ and either $\max_{[0,\tau]}\w_1\ge x_+$ or $\min_{[\tau,\ell]}\w_1\le x_-$, then $|\ww_2(\tau)|\le3\beta$;
\item If $t_-=0$, then denoting $h(\rho)\ceq\frac{(1+\theta)^3}{1-\theta}$ (see \eqref{eq:def-theta}) we have
\begin{align}
   |\ww_2(\tau)|^2&\le2h(\rho)(\xi+2\beta)\beta,\quad \text{for all $\xi\in(0,x_+)$, $\tau\in [0,\tau^+(\xi)]$}.
 \end{align}
\end{enumerate}
\end{lemma}

\begin{proof}
We start proving some auxiliary estimates. We introduce the short notation
\begin{align}
    &\Pi=\<\pi\dot\w,\mathbf e\>=\frac{\dot \w_1}{\cos\Theta(\w_1)}+K(\w_1)\dot\ww_2,
    \label{eq:Pii}\\
    &b=\<\pi\dot\w,\mathbf e^\perp\>=\cos\Theta(\w_1)\,\dot\ww_2, \label{eq:b}\\
    &\delta=1-\Pi.
\end{align}
We have $b^2=1-\Pi^2=(1-\Pi)(1+\Pi)=\delta(1+\Pi)\le2\delta$. Since $|\w_1|\le 3\rho$, we have $\frac{1}{\cos\Theta(\w_1)}\le1+\theta$ and $|\tan\Theta(\w_1)|\le\theta$. Thus by \eqref{eq:b} we get
\begin{align}
    &\dot\ww_2^2 =\frac{b^2}{\cos^2\Theta(\omega_1)}\le2\delta(1+\theta)^2, \label{eq:cost-pointwisea}
    \\
    &|\dot\ww_2| \le(1+\theta)|b|\le1+\theta, \label{eq:cost-pointwiseb}
    \\
    \label{eq:cost-pointwisec}
    &|K(\omega_1)\dot \ww_2| =| \tan\Theta(\w_1)\,b|\le\theta.
\end{align}

Since $\ww_2(0)=\ww_2(\ell)=0$, by \eqref{eq:cost-pointwisea} and Jensen inequality it follows that, for $\tau\in[0,\ell]$, there holds
\begin{equation}\label{eq:cost-y}
|\ww_2(\tau)|^2\le2(1+\theta)^2\,\tau\int_0^\tau\delta(s)\df s,\qquad|\ww_2(\tau)|^2\le2(1+\theta)^2(\ell-\tau)\int_\tau^\ell\delta(s)\df s .
\end{equation}
Moreover, since $\varphi'=\tan(\Theta)$, we have $\frac{\df}{\df\tau}\int_0^{\w_1(\tau)}(1+\varphi'^2)^{{\frac{1}{2}}}\df s=\frac{\dot\w_1}{\cos\Theta(\w_1)}$ a.e., which implies
$$1=\delta+\frac{\df}{\df\tau}\int_0^{\w_1(\tau)}(1+\varphi'(s)^2)^{{\frac{1}{2}}}\df s + K(\w_1)\dot \ww_2 \quad \text{a.e.}$$
Integrating the last identity over $[\tau',\tau'']$ and using  \eqref{eq:cost-pointwisec}, we get
\begin{equation*}
    \tau''-\tau'\le\int_{\tau'}^{\tau''}\delta(s)\df s+\int_{\w_1(\tau')}^{\w_1(\tau'')}(1+\varphi'(s)^2)^{{\frac{1}{2}}}\df s+\theta(\tau''-\tau'),
\end{equation*}
which rewrites
\begin{equation}\label{eq:cost-time}
(1-\theta)(\tau''-\tau')\le\int_{\tau'}^{\tau''}\delta(s)\df s+\int_{\w_1(\tau')}^{\w_1(\tau'')}(1+\varphi'(s)^2)^{{\frac{1}{2}}}\df s.
\end{equation}
We also observe that \eqref{eq:Pii} and \eqref{eq:cost-pointwisec} implies $\delta\ge-\dot\w_1$ whenever $\dot\w_1<0$, indeed
\begin{equation}
    \label{eq:stima-dot-x-se-negativo}
    \delta=1-\frac{\dot \w_1}{\cos\Theta(\w_1)}-K(\w_1)\dot \ww_2\ge1-\dot \w_1-\theta\ge-\dot \w_1.
\end{equation}
Since $\delta\ge0$, for $0\leq\tau'\leq\tau''\leq\ell$ this gives
\begin{align}
  \w_1(\tau')-\w_1(\tau'')=-\int_{\tau'}^{\tau''}\dot \w_1\df s \leq \int_0^\ell\max\{-\dot \w_1,0\}\df s \le\int_0^\ell\delta\df s=\beta .\label{eq:stima-difference-of-x-above}
\end{align}

We now pass to the proof of items (i)-(v). Set
\begin{equation}
    \label{eq:rho0}
    \rho_0\ceq (12qc_*3^{q-1})^{-\frac{1}{q-1}},
\end{equation}
so that $\theta\leq\frac{1}{12}$.

(i) The claim (i) follows by \eqref{eq:stima-difference-of-x-above} either choosing $\tau'=0$ and letting $\tau''$ free or choosing $\tau''=\ell$ and letting $\tau'$ free.

(ii) Fix $\xi\in\w_1([0,\ell])$.
Integrating \eqref{eq:cost-pointwiseb} over $[\tau^-(\xi),\tau^+(\xi)]$ we get (see Definition \ref{def:Lambda})
\begin{equation}
    \label{eq:V-stimato-con-Lambda}
    V(\xi)\le(1+\theta)\Lambda(\xi).
\end{equation}
We estimate $\Lambda$ and its integral in order to prove (ii). By \eqref{eq:cost-time} with $\tau'=\tau^-(\xi)$ and $\tau''=\tau^+(\xi)$ (recall that  $\w_1(\tau^\pm(\xi))=\xi$) we get
\begin{equation}
    \label{eq:stimo-lambda-con-D}
    (1-\theta)\Lambda(\xi)\le\int_{\tau^-(\xi)}^{\tau^+(\xi)}\delta\df s\le\beta.
\end{equation}
For $\tau>0$, let $I^\tau\ceq \{\xi' \mid \tau\in[\tau^-(\xi'),\tau^+(\xi')]\}$. If $\xi\in I^\tau$, we use \eqref{eq:stima-difference-of-x-above} two times: with $\tau'=\tau^-(\xi)$ and $\tau''=\tau$ we obtain $\w_1(\tau^-(\xi))-\w_1(\tau)\leq\beta$, while with $\tau'=\tau$ and $\tau''=\tau^+(\xi)$ we get $\w_1(\tau)-\w_1(\tau^+(\xi))\le\beta$. This implies $I^\tau\subseteq [\w_1(\tau)-\beta,\w_1(\tau)+\beta]$ and $|I^\tau|\leq 2\beta$. Thus we have
\begin{equation}
    \label{eq:stima-integrale-lambda}
    (1-\theta) \int_\R\Lambda(\xi)\df\xi \stackrel{\eqref{eq:stimo-lambda-con-D}}{\le}\int_\R\left(\int_{\tau^-(\xi)}^{\tau^+(\xi)}\delta(\tau)\df\tau\right)\df\xi=\int_0^\ell\delta(\tau)\,|I^\tau|\df\tau \leq2   \beta^2.
\end{equation}
Item (ii) follows by \eqref{eq:V-stimato-con-Lambda}, \eqref{eq:stimo-lambda-con-D}, and \eqref{eq:stima-integrale-lambda}.

(iii) Since $\ell\le L_0\leq 2\rho$, by \eqref{eq:cost-y} and Proposition~\ref{lem:variations}(i) we get
\begin{equation}
    \label{eq:first-estimate-norm-infty-y}
    \|\ww_2\|_\infty^2 \le5\rho\beta \quad \text{and} \quad \beta\leq \mathcal J[\kappa].
\end{equation}
We next estimate $\mathcal J[\kappa]$ applying Lemma~\ref{lem:slicing} with $a(\xi,\eta)=\kappa(\xi)$ and we get
\begin{align}
    \mathcal J[\kappa] &= \int_{x_-}^{x_+} Y(\xi)\kappa(\xi)\df\xi + \int_{-3\rho}^{3\rho} E_{\kappa}(\xi)\df\xi
    \\
    &\le\int_{-3\rho}^{3\rho}|\kappa|\big(\|\ww_2\|_\infty+\|V\|_\infty\big)\df\xi,
\end{align}
where in the last inequality we also used $x_-\geq-3\rho$ and $x_+\leq 3\rho$. Using  \eqref{eq:stima-normL1-kappa}, Item (ii), and \eqref{eq:first-estimate-norm-infty-y}, we get
\begin{equation}
\beta\le 2\theta(5\rho\beta)^{{\frac{1}{2}}}+4\theta\beta.
\end{equation}
Since $\theta\le\frac{1}{12}$, we deduce $\beta\le 3\theta(5\rho\beta)^{{\frac{1}{2}}}$, hence $\beta\le45\theta^2\rho$. Since $\theta=qc_*(3\rho)^{q-1}$, we get $\beta\leq 3^{2q}5q^2c_*^2\rho^{2q-1}$. Combining this last estimate with the first inequality in \eqref{eq:first-estimate-norm-infty-y}, we get $\|\ww_2\|_\infty\le5\cdot3^{q}qc_*\rho^q$. Thus Item (iii) holds with $C_0\ceq\max\{5\cdot 3^{2q}q^2c_*^2,\,5\cdot3^{q}qc_*\}$.

(iv) Let $\tau\in[0,\ell]$ and let $\bar\tau \le\tau$ with $\w_1(\bar\tau )=\max_{[0,\tau]}\w_1\ge x_+$. Using \eqref{eq:cost-time} and \eqref{eq:stima-difference-of-x-above} with $\tau'=\bar \tau$ and $\tau''=\tau$, together with $|\varphi'|=|\tan\Theta|\leq \theta$, we get
\begin{align}
    (1-\theta)(\tau-\bar\tau)&\le\int_{\bar\tau}^{\tau}\delta\df s+\int_{\w_1(\bar\tau)}^{\w_1(\tau)}(1+\varphi'^2)^{{\frac{1}{2}}}\df s
    \\
    &\leq \beta + (1+\theta)\beta= (2+\theta) \beta,
\end{align}
which implies $(1-\theta)(\ell-\bar\tau)\leq(2+\theta)\beta$. Now from the second inequality in \eqref{eq:cost-y} we deduce
\begin{align}
    |\ww_2(\tau)|^2& \leq 2(1+\theta)^2(\ell-\tau)\int_\tau^\ell\delta(s)\df s
    \leq \frac{2(1+\theta)^2}{(1-\theta)}(1-\theta)(\ell-\bar\tau)\beta
    \\
    &\leq \frac{2(1+\theta)^2(2+\theta)}{1-\theta}\beta^2\le9\beta^2,
\end{align}
which proves (iv) in the first case. The second case is analogous.

(v) Here $t_-=x_-=0$. Let $\xi\in(0,x_+)$ and $\tau\in[0,\gamma_1^{-1}(\xi)]$. We estimate
\begin{equation}\label{eq:arc-length-positive-part}
L(\gamma|_{[0,\tau^+(\xi)]})= \int_0^{\xi}(1+\varphi'^2)^{{\frac{1}{2}}}\df s \le(1+\theta)\xi.
\end{equation}
Using \eqref{eq:cost-time} with $\tau'=0$ and $\tau''=\tau^-(\xi)$, and also using \eqref{eq:arc-length-positive-part}, we have
\begin{align}
(1-\theta)\tau^-(\xi)&\le\int_0^{\tau^-(\xi)}\delta\df s+\int_0^{\xi}(1+\varphi'^2)^{{\frac{1}{2}}}\df s\le\beta+(1+\theta)\,\xi .\label{eq:first-crossing-time}
\end{align}
Using $\tau^+(\xi)=\tau^-(\xi)+\Lambda(\xi)$, \eqref{eq:stimo-lambda-con-D}, and \eqref{eq:first-crossing-time}, we get
\begin{equation}
\label{eq:last-crossing-time}
\tau^+(\xi)\le\frac{2\beta+(1+\theta)\,\xi}{1-\theta}\le\frac{1+\theta}{1-\theta}\big(\xi+2\beta\big).
\end{equation}
Using now \eqref{eq:cost-y} (with the previously fixed $\tau$) and \eqref{eq:last-crossing-time}, we get
\begin{equation}
|\ww_2(\tau)|^2\le2(1+\theta)^2\,\tau^+(\xi)\,\beta\leq 2h(\rho)\big(\xi+2\beta\big)\beta.
\end{equation}
\end{proof}

\begin{remark} \label{rem:cost-interpretation} Lemma~\ref{lem:cost} translates the Liu--Sussmann cost $\beta$ into geometric bounds on the competitor. Item~(i) bounds the negative variation of its $x_1$-coordinate and hence its $x_1$-range. Item~(ii) bounds the transverse variation associated with non-monotonicity in $x_1$. Item~(iii) gives the global scales $\beta=O(\rho^{2q-1})$ and $\|\ww_2\|_\infty=O(\rho^q)$. Items~(iv)-(v) sharpen the transverse control near the endpoints and, in the one-sided case, near the degenerate point. In this sense, having shorter length than $\gamma$ quantitatively confines the competitor to the reference curve. \end{remark}

As an immediate consequence of Lemma \ref{lem:cost}, we have that the variation of length coincides with  $\int_{x_-}^{x_+}\k Y\df\xi-\beta$ (which is the length-variation of a monotone curve, see Remark~\ref{rem:monotone-curve}) up to an error of the order of $o(1)\beta$.

\begin{corollary}
\label{cor:variation-length-coincides-monotone-part}
Let $\rho_0$ be as in Lemma \ref{lem:cost}. For all $\rho\in(0,\rho_0)$ and every competitor $\w$ for $\g_\rho$, we have
    \begin{equation}
        \label{eq:variation-length-is-monotone-part}
        L(\g_\rho)-L(\w)\leq \int_{x_-}^{x_+}\k(\xi)Y(\xi)\df\xi- (1-4\theta)\beta.
    \end{equation}
\end{corollary}

\begin{proof}
   Using Lemma \ref{lem:slicing} with $a(\xi,\eta)=\k(\xi)$, \eqref{eq:stima-normL1-kappa}, and $\|V\|_\infty\leq 2\beta$ provided by Lemma \ref{lem:cost}(ii), we get
\begin{equation}
\label{eq:estimate-Jk}
    \mathcal J[\kappa] \leq \int_{x_-}^{x_+}\k(\xi)Y(\xi)\df\xi + \|V\|_{\infty}\int_{-3\rho}^{3\rho}|\kappa(\xi)|\df\xi \leq \int_{x_-}^{x_+}\k(\xi)Y(\xi)\df\xi + 4\theta\beta.
\end{equation}
Inequality \eqref{eq:variation-length-is-monotone-part} then follows by Proposition \ref{lem:variations}(i).
\end{proof}

\subsection{Variations for strongly $C^1$-isolated curves}

In this Section we study $C^1$-isolated curves and their relation with Assumption \ref{a:C1isolata}. We introduce the notation
\begin{equation}
    \sigma_0\ceq\sgn(\partial_2 A_1(1,c)).
\end{equation}
By Assumption~\ref{a:niceabnormal} and Proposition~\ref{lem:conto-c} we have $\s_0=\sgn(\partial_2 A_1(-1,c_-))$ whenever $c_-\neq0$.

\begin{definition}[$C^1$-isolated curves]
\label{def:C1-isolated}
We say that $\g_\rho$ is \emph{$C^1$-isolated} if there exists $\epsilon>0$ such that, for every $\tilde u\in L^\infty([0,L_0],\R^2)$ with
\begin{equation}
\label{eq:C1-isolated-def}
\|\tilde u-u\|_{L^\infty(0,L_0)}\le\epsilon \qquad\text{and}\qquad\End(\tilde u)=\End(u),
\end{equation}
the curve with control $\tilde u$ is a reparameterization of $\g_\rho$.
\end{definition}

\begin{proposition}[Characterization of $C^1$-isolated curves]
\label{prop:C1-isolated}
Assume that $A_1$ satisfies Assumption~\ref{a:homogeneous}, and that $\g$ is abnormal, $c_\gamma \geq 0$ and $c_\gamma(t)=0$ if and only if $t=0$. Let $\rho>0$.
Then $\g_\rho$ is $C^1$-isolated if and only if Assumptions~\ref{a:C1isolata}(i)(ii) hold.
\end{proposition}

\begin{proof}
By Proposition \ref{lem:conto-c} we have
\begin{equation}
\label{eq:C1iso-signs}
\partial_2A_1(1,c)\partial_2A_1(-1,c_-) >0.
\end{equation}
Let $\xi\in\R\setminus\{0\}$. The function $\eta\mapsto\Aprim{\xi}{\eta}$ is a polynomial, which vanishes at $\eta=0$ together with its first derivative $\sigma_0A_1^\varphi(\xi,\eta)$ and whose second derivative at $\eta=0$ is $|\partial_2A_1^\varphi(\xi,0)|>0$. Hence, by Taylor's formula, there is $z_\xi>0$ such that
\begin{equation}
\label{eq:C1iso-positive}
\Aprim{\xi}{\eta}>0,\qquad\text{for all  }\eta\in[-z_\xi,z_\xi]\setminus\{0\};
\end{equation}

Assume first that Assumptions~\ref{a:C1isolata}(i)(ii) hold.
By the $q$-homogeneity of $A_1$, Assumptions~\ref{a:C1isolata}(i)(ii) implies
\begin{equation}
\label{eq:C1iso-S}
\Aprim{\xi}{\eta}\ge0,\qquad\text{for all }\xi\neq 0\text{ and } \eta\in\R .
\end{equation}

On every compact interval $\dot\g_1$ is bounded away from $0$, thus there exists $\epsilon>0$ such that if $\|u-\tilde u\|_{L^\infty}\leq \epsilon$ then $\w_1$ is invertible, hence by Remark~\ref{rem:monotone-curve} and \eqref{eq:C1iso-S}, if $\End(\tilde u)=\End(u)$ then
\begin{equation}
    \Aprim{\omega_1}{Y(\omega_1)}\equiv 0.
\end{equation}
If $\bar \xi\ceq \inf_{\xi\in (x_-,x_+)} \{|Y(\omega_1)|>0\} \neq +\infty$ then by \eqref{eq:C1iso-positive} there exists $s>0$ such that  $\Aprim{\omega_1(\tau^-(\bar \xi+s))}{Y(\omega_1(\tau^-(\bar \xi+s))}>0$, and this contradicts \eqref{eq:C1iso-S}. Thus, $Y(x)\equiv 0$, which means that $\gamma_{\tilde u}$ is a reparameterization of $\gamma$.

Assume now that one among Assumption~\ref{a:C1isolata}(i) and Assumption~\ref{a:C1isolata}(ii) does not hold. Then, there are $\sigma\in\{-1,1\}$ and $\bar\eta\in\R\setminus \{0\}$ such that $\Aprim{\sigma}{\bar\eta}<0$.
Fix $\delta'>0$ such that
\begin{equation}
\label{eq:choice-delta}
    2\delta' 2^{d+q}\max_{|\eta|\le|\bar\eta|}|\Aprim{\sigma}{\eta}| < (1-2\delta')|\Aprim{\sigma}{\bar\eta}|
\end{equation}

and $\chi\in C^\infty_c((1,2))$ with $0\le\chi\le1$, such that $\chi\equiv 1$ on $(1+\delta',2-\delta')$.
By \eqref{eq:choice-delta} we get
\begin{equation}
\label{eq:C1iso-chi}
\int_1^2t^{d+q}\,\Aprim{\sigma}{\bar\eta\chi(t)}\,\df t<0 .
\end{equation}
For $\lambda\in\R$, we set
\begin{equation}
\mathcal I(\lambda)\ceq\int_1^2t^{d+q}\,\Aprim{\sigma}{\lambda\chi(t)}\,\df t .
\end{equation}
The function $\mathcal I$ is continuous, $\mathcal I(\bar\eta)<0$ by \eqref{eq:C1iso-chi}, and $\mathcal I(\eta)>0$ for $|\eta|\leq z_\sigma$ by  \eqref{eq:C1iso-positive}.
By the intermediate value theorem, there is $\eta_*$ between $0$ and $\bar \eta$ such that $\mathcal I(\eta_*)=0$. For $s>0$, we define $Y_s\in C^\infty_c(\R)$ by setting
$$Y_s(\xi)\ceq\eta_*|\xi|^q\chi(\sigma\xi/s).$$
which is non-zero and supported in $\{\xi:\ \sigma\xi\in(s,2s)\}$.
Since $Y_s(\xi)=s^qY_1(\xi/s)$, by \ref{H1}, the change of variables $\zeta=s^q\zeta'$ gives
\begin{equation}
\label{eq:C1iso-homog}
\Aprim{\xi}{Y_s(\xi)}=s^{d+q}\,\Aprim{\frac{\xi}{s}}{Y_1(\xi/s)},\qquad s>0,\ \eta\in\R .
\end{equation}
Hence, setting $\xi=\sigma st$, we get
\begin{equation}
\label{eq:C1iso-Ys-endpoint}
\begin{split}
\int_{x_-}^{x_+}\Aprim{\xi}{Y_s(\xi)}\,\df\xi&=s^{d+q+1}\int_1^2t^{d+q}\,\Aprim{\sigma}{\eta_*\chi(t)}\,\df t\\
&=s^{d+q+1}\,\mathcal I(\eta_*)=0 .
\end{split}
\end{equation}
Let $\tilde u_s(t)\ceq u(t)+\big(0,\frac{\df}{\df t}Y_s(\g_1(t_-+t))\big)$. On the one hand, $\|\tilde u_s-u\|_{L^\infty(0,L_0)}\le\|Y_s'\|_{L^\infty(\R)}=s^{q-1}\|Y_1'\|_{L^\infty(\R)}\stackrel{s\to0}{\to} 0$. On the other hand, by Remark~\ref{rem:monotone-curve}, with $Y=Y_s$, and \eqref{eq:C1iso-Ys-endpoint}, we get $\End(\tilde u_s)=\End(u)$. Hence $\gamma_\rho$ is not $C^1$-isolated.
\end{proof}

The next Proposition expresses the fact that a competitor with the same end-point as $\g$ must compensate the contribution of its end-point displacement, produced by its sub arc $\xi\mapsto (\xi,Y(\xi))$ monotone in the first coordinate, with the contribution of subarcs that visit the same abscissa twice.
Using the fact that a competitor has length shorter than the one of $\gamma$, we estimate the contribution of the latter subarcs with an error of the order $o(1)\beta^3$. In the next lemma, we assume that the curve is $C^1$-isolated, see Assumptions \ref{a:C1isolata}. Before stating and proving the proposition, we need a preliminary lemma.

\begin{lemma}
\label{lem:glaeser}
Let $g\in C^2(J)$ on an interval $J$, with $g\ge0$ and $|g''|\le M$ on $J$, $M>0$. If $\eta\in J$ and $[\eta-|g'(\eta)|/M,\ \eta+|g'(\eta)|/M]\subset J$, then $g'(\eta)^2\le2M\,g(\eta)$.
\end{lemma}

\begin{proof}
With $h\ceq-g'(\eta)/M$, Taylor's formula gives $0\le g(\eta+h)\le g(\eta)+g'(\eta)h+\frac M2h^2=g(\eta)-\frac{g'(\eta)^2}{2M}$.
\end{proof}

\begin{proposition}[The end-point constraint for $C^1$-isolated curves]
\label{prop:endpoint}
There exist $\rho_1>0$ and $C_3\geq1$ such that for every $\rho\in(0,\rho_1)$ and every competitor $\tilde u$ for $\g_\rho$ satisfying $\End(\tilde u)=\End(u)$ and
\begin{equation}
    \label{eq:ipotesi-Omega}
    \Aprim{\xi}{\eta} \geq 0, \quad \text{for all } \xi\in(x_-,x_+)\setminus\{0\}, \, |\eta|\leq 2Z(\xi),
\end{equation}
we have
\begin{equation}
\label{eq:endpoint-senza-nome}
    \int_{x_-}^{x_+}\Aprim{\xi}{Y(\xi)}\,\df\xi\le C_3\rho^{d-q}\beta^3 .
\end{equation}
\end{proposition}

\begin{proof}
Let $\rho_0,C_0>0$ be given by Lemma \ref{lem:cost}. Set
\begin{equation}
    \label{eq:rho1}
    \rho_1\ceq\min\{C_0^{-\frac1{2q-1}}, 3^{-\frac1{q-1}}, (16qc_*3^{q-1})^{-\frac1{q-1}}\}<\rho_0
\end{equation}
and fix $\rho<\rho_1$, so that
\begin{equation}
    C_0\rho^{2q-1}\leq1, \quad 3\rho^{q-1}\leq1, \quad \theta\leq \frac{1}{16}<\frac1{12}.
\end{equation}
In particular, Lemma~\ref{lem:cost} applies and we have
\begin{equation}
    \label{eq:stime-D}
    \beta\le C_0\rho^{2q-1}\le1, \quad 3\beta\le3C_0\rho^{2q-1}\le C_0\rho^q, \quad \beta\leq C_0\rho^q.
\end{equation}
Set also $C_2\ceq C_A\big(3+(3^qc_*+2C_0)^{1/q}\big)^{d-q}$, where $C_A$ is the constant from Remark \ref{lem:g}, and
\begin{equation}
    \label{eq:def-C3}
    C_3\ceq\max\Big\{ 56C_2+8\max\big\{3C_2 , C_A(1+(3+c_*)^{\frac1q})^dC_0^{\frac{d-q}q}\big\} \, , \,1 \Big\}.
\end{equation}

By Proposition~\ref{lem:variations}(ii) and $\End(\tilde u)=\End(u)$, we have $\mathcal J[A_1^\varphi]=0$, hence $\mathcal J[\sigma_0A_1^\varphi]=0$. We apply Lemma \ref{lem:slicing} to the function $a=\sigma_0 A_1^\varphi$, thus there exists $E\in L^\infty([-3\rho,3\rho])$ such that
\begin{equation}
\label{eq:endpoint-E}
\int_{x_-}^{x_+}\Aprim{\xi}{Y(\xi)}\,\df\xi=-\int_{-3\rho}^{3\rho}E(\xi)\df\xi\le\int_{-3\rho}^{3\rho}|E(\xi)|\df\xi
\end{equation}
and
\begin{equation}
    \label{eq:endpoint-boundE}
|E(\xi)|\le V(\xi)\max_{\eta\in I_\xi }\big|A_1^\varphi(\xi,\eta)\big| .
\end{equation}

The rest of the proof consists in bounding $\int_{-3\rho}^{3\rho}|E(\xi)|\df\xi$ from above.
By Lemma~\ref{lem:cost}(i) and \eqref{eq:endpoint-boundE}, we have that $E(\xi)=0$ for all $\xi\in[-3\rho,3\rho]\setminus[x_--\beta,x_++\beta]$. Thus, it is enough to bound $\int_{x_--\beta}^{x_++\beta}|E(\xi)|\df\xi$ from above, and we split it as
\begin{align}
    \int_{-3\rho}^{3\rho}|E(\xi)|\df\xi&=
    \int_{x_--\beta}^{x_++\beta}|E(\xi)|\df\xi
    \\
    &= \int_{x_- - \beta}^{x_-}|E(\xi)|\df\xi + \int_{x_-}^{x_+}|E(\xi)|\df\xi + \int_{x_+}^{x_+ + \beta}|E(\xi)|\df\xi. \label{eq:splitting_int_E}
\end{align}
So we need to estimate $|E(\xi)|$ in the three cases $\xi\in[x_--\beta,x_-]$, $\xi\in (x_-,x_+)\setminus\{0\}$ (here we remove the origin as it is a zero-measure set), and $\xi\in[x_+,x_++\beta]$. To do so, we will estimate from above $|A_1^\varphi(\xi,\eta)|$, for $\eta\in I_\xi $, and then use \eqref{eq:endpoint-boundE}. We set
$$M_\rho\ceq \max\{|\partial_2 A_1^\varphi(\xi,\eta)| \mid |\xi|\leq 3\rho, \, |\eta|\leq 2C_0\rho^q\}.$$
Note that $M_\rho>0$, since $\partial_2A_1\neq0$ is a polynomial. We also recall that by Lemma~\ref{lem:cost}(iii)  $I_\xi \subset[-C_0\rho^q,C_0\rho^q]$. In particular $|Y(\xi)|
\le C_0\rho^q$. We use the short notation $Y,V,Z=Y(\xi),V(\xi),Z(\xi)$ (see Definition \ref{def:Lambda}) and $g(\eta)=g_\xi(\eta)\ceq \Aprim{\xi}{\eta}$.

Assume $\xi\in (x_-,x_+)\setminus\{0\}$. If $V=0$, then $E(\xi)=0$ by \eqref{eq:endpoint-boundE}. Otherwise, let $J\ceq [-2Z,2Z]\subset[-2C_0\rho^q,2C_0\rho^q]$. Then, we have
\begin{equation}
    \label{eq:endpoint-second-derivative}
    |g''(\eta)|=|\partial_2 A_1^\varphi(\xi,\eta)|\leq M_\rho, \quad \text{for } \eta\in J,
\end{equation}
and, by \eqref{eq:ipotesi-Omega}, $g\ge0$ on $J$. Finally, since $g'(0)=\sigma_0A_1(\xi,\varphi(\xi))=0$ by Goh conditions (recall that either $\xi>0$, or $\xi<0$ and $\g_{\rho}$ is abnormal, see Section~\ref{sec:the-curve}), then we have $|g'(Y)|\leq M_\rho|Y|$, so that
\begin{equation}
    \left[Y-\frac{|g'(Y)|}{M_\rho},Y+\frac{|g'(Y)|}{M_\rho}\right] \subset [Y-|Y|,Y+|Y|]\subset J.
\end{equation}
Applying Lemma \ref{lem:glaeser} we get $|g'(Y)|\leq (2M_\rho g(Y))^{{\frac{1}{2}}}$. For $\eta\in I_\xi \subset J$, we have $|\eta-Y|\le V$, so that
\begin{equation}
|g'(\eta)|\le|g'(Y)|+M_\rho|\eta-Y|\le(2M_\rho g(Y))^{{\frac{1}{2}}}+M_\rho V .
\end{equation}
Since $|g'|=|A_1^\varphi(\xi,\cdot)|$, the bound on $|E|$ in \eqref{eq:endpoint-boundE}, together with Young's inequality $xy\leq\frac12x^2+\frac12y^2$ for $x,y\geq0$, give
\begin{align}
\label{eq:stima-E-primocaso}
|E(\xi)|&\le (2M_\rho V^2)^{\frac12} g(Y)^{{\frac{1}{2}}}+M_\rho V^2
\\
&\le\frac12 g(Y)+M_\rho V^2+M_\rho V^2\\
&\le\frac12 \Aprim{\xi}{Y}+2 M_\rho V^2,
\quad \xi\in(x_-,x_+)\setminus\{0\}.
\end{align}

Assume now that $\xi\in[x_+,x_++\beta]$. Let $\eta\in I_\xi $. Then, $\eta=\ww_2(\tau)$, for some $\tau\in[\tau^-(\xi),\tau^+(\xi)]$. Thus, $\max_{[0,\tau]}\w_1\ge \w_1(\tau^-(\xi))=\xi\ge x_+$, and therefore $|\eta|\le3\beta$ by Lemma~\ref{lem:cost}(iv). Since $A_1^\varphi(\xi,0)=0$ and $3\beta\le C_0\rho^q$ (cf. \eqref{eq:stime-D}), the mean value theorem and the definition of $M_\rho$ give $|A_1^\varphi(\xi,\eta)|\le M_\rho|\eta|\le3M_\rho\beta$ for $\eta\in I_\xi $. This implies
\begin{equation}
    \label{eq:stima-E-secondocaso}
    |E(\xi)|\le3M_\rho\beta V, \quad \xi\in[x_+,x_++\beta].
\end{equation}

Assume $\xi\in[x_--\beta, x_-]$. Let $\eta\in I_\xi $.
Here the estimate is different depending on $\I_\rho$. If $\I_\rho=[-\rho,\rho]$, since $\g_\rho$ is abnormal we have $A_1^\varphi(\xi,0)=0$ for all $\xi\in\R$ (see Section~\ref{sec:the-curve}). Moreover, if $\eta\in I_\xi $, then $\eta=\ww_2(\tau)$ for some $\tau\le\tau^+(\xi)$, so that $\min_{[\tau,\ell]}\w_1\le \w_1(\tau^+(\xi))=\xi\le x_-$, and $|\eta|\le3\beta$ by Lemma~\ref{lem:cost}(iv). Arguing as in the previous case, we get
\begin{equation}
    \label{eq:final-estimate-for-xi-smaller-x-conGoh1}
    |E(\xi)|\le3M_\rho\beta V, \quad \xi\in [x_--\beta, x_-], \I_\rho=[-\rho,\rho].
\end{equation}
If $\I_\rho=[0,\rho]$, we have $A_1^\varphi(\xi,0)=0$ only for
$\xi>0$ and we make a different estimate.
We have $x_-=0$, thus $-\beta\le\xi\le0$, and Lemma~\ref{lem:cost}(iv) imply  $|\eta|\le3\beta$.
Since $\beta\le1$ (cf. \eqref{eq:stime-D}), we also have $|\varphi(\xi)+\eta|\le c_*\beta^q+3\beta\le(3+c_*)\beta$ and $\beta\le\beta^{1/q}$, so Equation \eqref{eq:lem:g:item-iii} gives
\begin{align}
|A_1^\varphi(\xi,\eta)|\leq C_A(|\xi|+|\varphi(\xi)+\eta|^{\frac1q})^d
\le C_A\big(1+(c_*+3)^{1/q}\big)^d\beta^{\frac dq}.
\end{align}
Thus, we deduce
\begin{equation}
    \label{eq:final-estimate-for-xi-smaller-x-noGoh1}
    |E(\xi)|\le C_A(1+(3+c_*)^{1/q})^d\beta^{\frac dq}V, \quad \xi\in [x_--\beta, x_-], \I_\rho=[0,\rho].
\end{equation}
Denoting
\begin{equation}
    \chi\ceq
    \begin{cases}
        3M_\rho\beta, \quad &\text{if } \I_\rho=[-\rho,\rho],\\
        C_A(1+(3+c_*)^{1/q})^d\beta^{\frac dq}, \quad &\text{if } \I_\rho=[0,\rho],
    \end{cases}
\end{equation}
by \eqref{eq:final-estimate-for-xi-smaller-x-conGoh1} and \eqref{eq:final-estimate-for-xi-smaller-x-noGoh1} we get
\begin{equation}
    \label{eq:stima-E-terzocaso}
    |E(\xi)|\leq \chi V, \quad \xi\in[x_--\beta,x_-].
\end{equation}

We now combine \eqref{eq:splitting_int_E}, \eqref{eq:stima-E-primocaso}, \eqref{eq:stima-E-secondocaso}, and \eqref{eq:stima-E-terzocaso}. We obtain
\begin{align}
    \int_{-3\rho}^{3\rho}|E(\xi)|\df\xi \leq &\chi\int_{x_- - \beta}^{x_-}V\df\xi + \int_{x_-}^{x_+}\left(\frac12 g(Y)+2M_\rho V^2\right)\df\xi\\
    &+ 3M_\rho\beta\int_{x_+}^{x_+ + \beta}V\df\xi
    \\
    \leq & 4\chi\beta^2 + 28M_\rho\beta^3+ \frac12\int_{x_-}^{x_+}\Aprim{\xi}{Y},
    \label{eq:pluto}
\end{align}
where in the last inequality we used $\int _{x_- - \beta}^{x_-}V\df\xi\leq 4\beta^2$ and $\int V^2\leq 8 \beta^3$ provided by Lemma \ref{lem:cost}(ii), and the definition of $g$. From \eqref{eq:pluto} and \eqref{eq:endpoint-E} we get
\begin{equation}
\label{eq:stima-finale-Aprim}
    \int_{x_-}^{x_+}\Aprim{\xi}{Y} \leq 8\chi\beta^2 + 56M_\rho\beta^3.
\end{equation}

We are left to estimate $\chi$ and $M_\rho$. For $M_\rho$, we observe that $\|(\xi,\varphi(\xi)+\eta)\|_q\le(3+(3^qc_*+2C_0)^{1/q})\rho$ for $|\xi|\le 3\rho$ and $|\eta|\le2C_0\rho^q$, so \eqref{eq:lem:g:item-iii} implies
\begin{equation}
\label{eq:bound-M-rho1}
M_\rho\le C_2\rho^{{d-q}}.
\end{equation}
For $\chi$, if $\I_\rho=[-\rho,\rho]$, then by \eqref{eq:bound-M-rho1} we have $\chi\leq 3C_2\rho^{d-q}\beta$. If $\I_\rho=[0,\rho]$, we have $\beta^{\frac dq}=\beta^{\frac{d-q}{q}} \beta\leq C_0^{\frac{d-q}{q}}\rho^{d-q}\beta$ (here we used $\beta\leq C_0\rho^q$ given by \eqref{eq:stime-D} and $d\geq q$). Thus
\begin{equation}
\label{eq:stima-chi}
    \chi\leq \max\Big\{3C_2,C_A(1+(3+c_*)^{\frac1q})^dC_0^{\frac{d-q}{q}}\Big\}\rho^{d-q}\beta.
\end{equation}
Combining \eqref{eq:stima-finale-Aprim}, \eqref{eq:bound-M-rho1}, and \eqref{eq:stima-chi} with the definition of $C_3$in \eqref{eq:def-C3}, the proof is complete.
\end{proof}

In the next proposition we show that the integrand appearing in the vertical variation of monotone curves, see Remark \ref{rem:monotone-curve}, if the curve is $C^1$-isolated, is bounded below by the Legendre-coefficient times the square of the displacement in the second coordinate (up to a constant). We recall that $\cc$ is the Legendre coefficient of $\gamma$ parameterized with respect to the $x_1$-coordinate defined in \eqref{eq:legendre-ascissa}.

\begin{proposition}
\label{prop:legendre-coeff-appare-in-aprim}
Assume that
\begin{itemize}
    \item[(i)] $\g$ is abnormal and $c_-\neq 0$;
    \item[(ii)] Assumptions \ref{a:homogeneous}, \ref{a:niceabnormal}, and \ref{a:C1isolata}(iii)(iv) hold;
    \item[(iii)] $\cc(\xi)=0$ if and only if $\xi=0$ (see \eqref{eq:legendre-ascissa} for the definition of $\cc$).
\end{itemize}
Then, there exists $m>0$ such that
    \begin{equation}
    \label{eq:inequality-kY-when-Ygeq0}
\Aprim{\xi}{\eta}\geq m \cc(\xi) \eta^2, \quad \text{for all }\xi\in (-1,1)\setminus \{0\} \text{ with } \kappa(\xi)\eta>0,
\end{equation}
see \eqref{eq:legendre-ascissa} for the definition of $\cc$.
\end{proposition}

\begin{proposition}
\label{prop:legendre-coeff-appare-in-aprim-1branch}
Assume that
\begin{itemize}
    \item[(i)] $\g|_{[0,+\infty)}$ is abnormal;
    \item[(ii)] Assumptions \ref{a:homogeneous}, \ref{a:niceabnormal}, and \ref{a:C1isolata}(iii) hold;
\end{itemize}
Then, there exists $m>0$ such that
    \begin{equation}
    \label{eq:inequality-kY-when-Ygeq0-1branch}
\Aprim{\xi}{\eta}\geq m \cc(\xi) \eta^2, \quad \text{for all }\xi\in(0,1),\eta>0,
\end{equation}
see \eqref{eq:legendre-ascissa} for the definition of $\cc$.
\end{proposition}

We prove only Proposition \ref{prop:legendre-coeff-appare-in-aprim}. The proof of Proposition \ref{prop:legendre-coeff-appare-in-aprim-1branch} is the same but restricted to the case $\xi>0$.

\begin{proof}[Proof of Proposition \ref{prop:legendre-coeff-appare-in-aprim}]
    Since $c_-\neq0$, we have $\kappa(\pm1)\neq0$.
    For $\xi,\eta\in\R$, denote $g(\xi,\eta)\ceq\Aprim{\xi}{\eta}$. Set
    \begin{equation}
        m_\pm \ceq \inf\left\{ \eta^{-2}g(\pm1,\eta) \mid \eta\in\R, \, \sgn(\eta)=\sgn(\k(\pm1))
        \right\} \in \bar\R,
    \end{equation}
    $m_1\ceq \inf\{m_+,m_-\}$, and $m\ceq m_1/C'$, where $C'$ is the constant given by~\eqref{eq:ordine-Gamma}.

    Since $\g$ is abnormal we have $\frac{\partial}{\partial\eta}g(\xi,\eta)|_{\eta=0}=\sigma_0A_1(\xi,\varphi(\xi))=0$, while Proposition \ref{lem:conto-c} implies $\frac{\partial^2}{\partial\eta^2}g(\xi,\eta)|_{\eta=0}=|\partial_2A_1(\xi,\varphi(\xi))|>0$ whenever $\xi\neq0$. Therefore, $g$ is a polynomial of the form
\begin{equation}
    g(\xi,\eta)=\frac12 \sigma_0\partial_2A_1(\xi,\varphi(\xi))\eta^2 + R(\xi,\eta), \quad R(\xi,\eta)=O(\eta^3).
\end{equation}
Moreover, since $\sgn(\k(\xi))=\sgn(c_{\sgn(\xi)})$ (cf, \eqref{eq:phi} and \eqref{eq:kappapiccolo}), Assumptions \ref{a:C1isolata}(iii)(iv) read $g(\xi,\eta)>0$ whenever $\sgn(\eta)=\sgn(\k(\xi))$ (i.e., $\k(\xi)\eta>0$). This implies $m_\pm>0$, and thus $m_1>0$. Using that $A_1$ is $q$-homogeneous of degree $d$ we have, for $\xi\neq0$ and $\k(\xi)\eta>0$,
\begin{align}
    g(\xi,\eta)&= \sigma_0\,|\xi|^{d}\int_0^{\eta} A_1\Big(\sgn(\xi),\varphi(\sgn(\xi))+\frac{\zeta}{|\xi|^q}\Big)\df \zeta
    \\
    &= |\xi|^{d+q}g\Big(\sgn(\xi),\frac\eta{|\xi|^q}\Big)= |\xi|^{d-q}\eta^2 \left(\frac{\eta}{|\xi|^q}\right)^{-2} g\Big(\sgn(\xi),\frac\eta{|\xi|^q}\Big)
    \\
    &\geq m_1|\xi|^{d-q}\eta^2 \stackrel{\eqref{eq:ordine-Gamma}}{\geq} m|\cc(\xi)|\eta^2.
\end{align}
\end{proof}

\begin{remark}
\label{rem:monotone-curve2}
In the setting of Propositions \ref{prop:legendre-coeff-appare-in-aprim}-\ref{prop:legendre-coeff-appare-in-aprim-1branch}, for all competitors such that $\w_1:[0,\ell]\to \R$ is invertible, we have $\ww_2(t)=Y(\w_1(t))$. If $\kappa Y>0$, then by Remark \ref{rem:monotone-curve} we get
\begin{equation}
\label{eq:vertical-displacement-monotone-curve}
-\sigma_0(     \End_3(\tilde u)-\End_3(u))=\int_{x_-}^{x_+} \Aprim{\xi}{Y(\xi)} \df\xi \geq m\int_{x_-}^{x_+} \cc(\xi) Y(\xi)^2\df\xi.
\end{equation}
When $\cc(0)=0$, the estimate in Proposition \ref{prop:legendre-coeff-appare-in-aprim} becomes worse as $\xi\to0$ 
and we need a different estimate that uses Assumption \ref{a:C1isolata}(v), which describes the behavior of $\Aprim{\xi}{Y(\xi)}$ for $\xi$ in a neighborhood of $0$.
\end{remark}

\begin{proposition}
\label{prop:legendre-coeff-appare-in-aprim-nbh}
Assume that $\gamma$ is abnormal and that Assumptions \ref{a:homogeneous}, \ref{a:niceabnormal}, and \ref{a:C1isolata}(iii)(iv)(v) hold. Then there exists $m>0$ such that
    \begin{equation}
    \label{eq:inequality-kY-when-Ygeq0-nbh}
\Aprim{\xi}{\eta}\geq m |\eta|^{\frac{d+q}{q}}, \quad \text{for all }\xi\in (-1,1)\setminus \{0\} \text{ with } \kappa(\xi)\eta>0.
\end{equation}
\end{proposition}

\begin{proof}
    Define $g(\xi,\eta)\ceq \Aprim{\xi}{\eta}$. Since $A_1(0,1)\neq0$, we have
    \begin{equation}
        A_1(x_1,x_2)=A_1(0,1)x_2^{d/q} + R(x_1,x_2),
        \quad R(0,1)=0, \ \deg_{x_2}R<\frac dq,
    \end{equation}
    and so
    \begin{equation}
        g(\xi,\eta)=\s_0\frac{qA_1(0,1)}{d+q}(\varphi(\xi)+\eta)^{1+\frac dq} +\tilde R(\xi,\eta), 
        \ \deg_{\eta}\tilde R<\frac dq+1.
    \end{equation}
    Observe that in particular $\frac{d}{q}\in \N$.
    Fix $\sigma\in\{1,-1\}$ if $c_-\neq0$ and $\sigma=1$ if $c_-=0$.
    By Assumption \ref{a:C1isolata}(iii)(iv) we have $g(\sigma,\eta)>0$ whenever $\k(\sigma)\eta>0$. Therefore, we have
    \begin{align}
        &\lim_{\eta\to \sgn(\kappa(\sigma))\infty} |\eta|^{-1-\frac dq} g(\sigma,\eta) = \sgn(\eta)^{1+\frac{d}{q}}\frac{q}{d+q}\s_0A_1(0,1)>0,
        \\
        &\lim_{\eta\to0} \eta^{-1-\frac dq}g(\sigma,\eta) \in \left\{\frac{q}{d+q}\s_0A_1(0,1),+\infty\right\}>0.
    \end{align}
    Thus the following quantities are strictly positive,
    \begin{equation}
        m_\sigma\ceq \inf\{|\eta|^{-1-\frac dq}g(\sigma,\eta) \mid \eta\in\R, \; \sgn(\eta)=\sgn(\k(\sigma))\}>0,
    \end{equation}
    and $m\ceq \min\{m_{\sigma}\}_{\sigma\in\{1,-1\}}>0$ if $c_-\neq0$ or $m\ceq m_\sigma$ if $c_-=0$. We conclude the proof with the following computation that uses that $A_1$ is $q$-homogeneous of degree $d$: whenever $\kappa(\xi)\eta>0$, we have
    \begin{align}
    g(\xi,\eta)&= \sigma_0\,|\xi|^{d}\int_0^{\eta} A_1\Big(\sgn(\xi),\varphi(\sgn(\xi))+\frac{\zeta}{|\xi|^q}\Big)\df \zeta
    \\
    &= |\xi|^{d+q}g\Big(\sgn(\xi),\frac\eta{|\xi|^q}\Big)= |\eta|^{1+\frac dq} \left(\frac{|\eta|}{|\xi|^q}\right)^{-1-\frac dq} g\Big(\sgn(\xi),\frac\eta{|\xi|^q}\Big)
    \\
    &\geq m|\eta|^{1+\frac dq}.
\end{align}
\end{proof}

We next bound the dominant part $\int_{(x_-,x_+)\setminus(-\xi_s,\xi_s)} (\kappa Y)_+(\xi)\df\xi$  of the variation of length by using the estimates that we obtained assuming that the curve was strongly $C^1$-isolated. The idea in the three following corollaries is the following: being strongly $C^1$ isolated gives a bound of $|Y(\xi)|$ in terms of $\Aprim{\xi}{Y(\xi)}$ whenever $\kappa(\xi)Y(\xi)>0$ (Propositions \ref{prop:legendre-coeff-appare-in-aprim}-\ref{prop:legendre-coeff-appare-in-aprim-1branch}-\ref{prop:legendre-coeff-appare-in-aprim-nbh}).
We substitute this bound into $\int_{(x_-,x_+)\setminus(-\xi_s,\xi_s)} (\kappa Y)_+(\xi)\df\xi$, then use H\"older inequality to isolate the integral $\int_{x_-}^{x_+}\Aprim{\xi}{Y(\xi)}$ and estimate it using the end-point condition with Proposition \ref{prop:endpoint}.

\begin{corollary}
\label{cor:estimate-length-out-singularity}
Assume that $\gamma$ is abnormal. Assume that Assumptions \ref{a:homogeneous}, \ref{a:niceabnormal}, and \ref{a:C1isolata}(i)(ii)(iii)(iv) hold. Assume that \eqref{C} holds.
Let $\rho_1>0$ be given by Proposition \ref{prop:endpoint}.
Then there exists $C>0$ such that, for all $\rho\in(0,\rho_1)$, for every competitor $\tilde u$ with $\End(\tilde u)=\End(u)$, for all $\xi_0>0$, we have
    \begin{equation}
        \int_{(x_-,x_+)\setminus(-\xi_0,\xi_0)} (\kappa Y)_+(\xi)\df\xi \leq C\left(\int_{\big((x_-,x_+)\setminus(-\xi_0,\xi_0)\big)\cap \{\kappa\neq0\}}\frac{\kappa(\xi)^2}{\cc(\xi)}\df \xi \right)^{\frac12} \rho^{\frac{d-q}{2}}\beta^{\frac32},
    \end{equation}
where $(\kappa Y)_+:=\max\{\kappa Y,0\}$ and $\cc$ is defined in \eqref{eq:legendre-ascissa}.
\end{corollary}

\begin{proof}
We study separately the cases $c_-=0$ and $c_-\neq0$.

Assume first that $c_-\neq 0$. Let $m>0$ be as in Proposition \ref{prop:legendre-coeff-appare-in-aprim}, let $C_3$ be the constant given by Proposition \ref{prop:endpoint}, and set $C\ceq C_3^{\frac12}m^{-\frac12}$. Fix $\rho<\rho_1$ and a competitor $\tilde u$ such that $\End(\tilde u)=\End(u)$. Fix $\xi_0\in(0,\rho)$. Since $c_-\neq0$, we have $\kappa(\xi)=0$ if and only if $\xi=0$, and thus \eqref{C} and Assumption \ref{a:niceabnormal} imply $\cc(\xi)>0$ for all $\xi\neq 0$. Using Proposition \ref{prop:legendre-coeff-appare-in-aprim} with $\eta=Y(\xi)$ we get
\begin{equation}
    \Aprim{\xi}{Y(\xi)}\geq m\cc(\xi)Y(\xi)^2, \quad \text{for } \k(\xi)Y(\xi)>0.
\end{equation}
This implies
\begin{equation}
    (\k(\xi) Y(\xi))^2 \leq \frac{\k(\xi)^2}{m\cc(\xi)}\Aprim{\xi}{Y(\xi)}, \quad \text{for } \k(\xi)Y(\xi)>0.
\end{equation}
Using $|\k Y|\geq (\k Y)_+$ and $\Aprim{\xi}{Y(\xi)}\geq0$ over $\{\k(\xi)Y(\xi)\leq 0\}$ (by Assumption \ref{a:C1isolata}(i)(ii)), we get
\begin{equation}
    (\k Y)_+(\xi) \leq \frac{|\k(\xi)|}{(m\cc(\xi))^{\frac12}} \left(\Aprim{\xi}{Y(\xi)}\right)^{\frac12}, \quad \text{for } \xi\neq0.
\end{equation}
We next integrate over the set $\Omega\ceq(x_-,x_+)\setminus (-\xi_0,\xi_0)$ and we use the Cauchy-Schwarz inequality, obtaining
\begin{equation}
    \int_\Omega (\kappa Y)_+(\xi)\df\xi \leq m^{-\frac12}  \left(  \int_\Omega \frac{\kappa (\xi)^2}{\cc(\xi)}\df \xi \right)  ^{\frac12}\left(\int_\Omega\Aprim{\xi}{Y(\xi)}\df\xi\right)^{\frac12}.
\end{equation}
To complete the proof it is enough to apply Proposition \ref{prop:endpoint}.

If $c_-=0$ then $\kappa(\xi)=0$ for all $\xi<0$. We therefore estimate $\int_{(0,x_+)\setminus(0,\xi_0)} (\kappa Y)_+(\xi)\df\xi$ applying Proposition \ref{prop:legendre-coeff-appare-in-aprim-1branch} instead of Proposition \ref{prop:legendre-coeff-appare-in-aprim} and then repeat exactly the same argument.
\end{proof}

Analogously as in Corollary \ref{cor:estimate-length-out-singularity}, we prove the two following corollaries, once only assuming \ref{a:C1isolata}(i)(iii) to estimate the gain of length for only one branch of the curve, and once we use \ref{a:C1isolata} to estimate the gain of length in a neighborhood of the singularity (we use here the quantitative condition in \ref{a:C1isolata}(v)).

%

\begin{corollary}
\label{cor:estimate-length-out-singularity-one-branch}
Assume that $t_-=0$. Assume that Assumptions \ref{a:homogeneous}, \ref{a:niceabnormal} and \ref{a:C1isolata}(i)(iii) hold. Let $\rho_1>0$ be given by Proposition \ref{prop:endpoint}. Then, there exists $C>0$ such that, for all $\rho\in(0,\rho_1)$, for every competitor $\tilde u$ with $\End(\tilde u)=\End(u)$, and for all $\xi_0\in(0,x_+)$, we have
    \begin{equation}
    \label{eq:cor-one-branch}
        \int_{\xi_0}^{x_+} (\kappa Y)_+(\xi)\df\xi \leq
        C\left(\int_{\xi_0}^{x_+} \frac{\kappa(\xi)^2}{\cc(\xi)}\df \xi \right)^{\frac12} \rho^{\frac{d-q}{2}}\beta^{\frac32},
    \end{equation}
where $(\kappa Y)_+:=\max\{\kappa Y,0\}$ and $\cc$ is defined in \eqref{eq:legendre-ascissa}.
\end{corollary}

\begin{proof}
Let $C_3\geq1$ be given by Proposition \ref{prop:endpoint}. Let $m>0$ be given by Proposition \ref{prop:legendre-coeff-appare-in-aprim-1branch}. Set $C\ceq (m^{-1}C_3)^{\frac12}$. Fix $\rho<\rho_1$ and a competitor $\tilde u$ such that $\End(u)=\End(\tilde u)$.

By Assumption \ref{a:niceabnormal}, we have $\cc(\xi)>0$ for all $\xi>0$. Also, we recall $\k(\xi)>0$ for all $\xi>0$. By Assumption \ref{a:C1isolata}(iii), we have $\Aprim{\xi}{Y(\xi)}>0$ whenever $Y(\xi)>0$. Using Proposition \ref{prop:legendre-coeff-appare-in-aprim-1branch}, we get
\begin{equation}
    Y(\xi)\leq (m\cc(\xi))^{-\frac12}\left(\Aprim{\xi}{Y(\xi)}\right)^{\frac12}, \quad \text{whenever } Y(\xi)>0.
\end{equation}
By Assumption \ref{a:C1isolata}(i) $\Aprim{\xi}{Y(\xi)}\geq0$ over $\{\k(\xi)Y(\xi)\leq 0\}$, thus from the latter estimate we deduce
\begin{equation}
    \label{eq:stima-kY+-1branch}
    (\k Y)_+(\xi)\leq \k(\xi)(m\cc(\xi))^{-\frac12}\left(\Aprim{\xi}{Y(\xi)}\right)^{\frac12}, \quad \xi>0
\end{equation}
Fix $\xi_0\in(0,x_+)$. Integrating \eqref{eq:stima-kY+-1branch} over $(\xi_0,x_+)$ and using the Cauchy-Schwarz inequality, we get
\begin{equation}
    \int_{\xi_0}^{x_+} (\kappa Y)_+(\xi)\df\xi \leq\left(  \int_{\xi_0}^{x_+} \frac{\kappa (\xi)^2}{m\cc(\xi)}\df \xi \right)  ^{\frac12}\left(\int_{0}^{x_+}\Aprim{\xi}{Y(\xi)}\df\xi\right)^{\frac12}.
\end{equation}
We finish the proof by applying Proposition \ref{prop:endpoint}.
\end{proof}

\begin{corollary}
\label{cor:estimate-length-nbh-singularity}
Assume that $\gamma$ is abnormal. Assume that Assumptions \ref{a:homogeneous}, \ref{a:niceabnormal} and \ref{a:C1isolata} hold. Let $\rho_1>0$ be given by Proposition \ref{prop:endpoint}. Then, there exists $C>0$ such that, for all $\rho\in(0,\rho_1)$, for every competitor $\tilde u$ with $\End(\tilde u)=\End(u)$, and for all $\xi_0>0$, we have
    \begin{equation}
    \label{eq:cor-nbh-singularity}
        \int_{(x_-,x_+)\cap(-\xi_0,\xi_0)} (\kappa Y)_+(\xi)\df\xi
        \leq
        C\left(\int_{-\xi_0}^{\xi_0}|\kappa(\xi)|^{\frac{d+q}{d}}\df\xi\right)^{\frac{d}{d+q}} \rho^{\frac{q(d-q)}{d+q}}\,\beta^{\frac{3q}{d+q}},
    \end{equation}
where $(\kappa Y)_+:=\max\{\kappa Y,0\}$.
\end{corollary}

\begin{proof}
Let $\rho_1>0$ and $C_3\geq1$ be given by Proposition \ref{prop:endpoint}. Let $m>0$ be given by Proposition \ref{prop:legendre-coeff-appare-in-aprim-nbh}. Set $p\ceq\frac{d+q}{q}$ and $p'\ceq\frac{d+q}{d}$, so that $\frac1p+\frac1{p'}=1$. Set $C\ceq (m^{-1}C_3)^{\frac1p}$. Fix $\rho<\rho_1$ and a competitor $\tilde u$ such that $\End(u)=\End(\tilde u)$. Fix also $\xi_0>0$. By Proposition \ref{prop:legendre-coeff-appare-in-aprim-nbh} we have
\begin{equation}
    |\k(\xi)Y(\xi)|\leq |\k(\xi)|m^{-\frac1p} \left(\Aprim{\xi}{Y(\xi)}\right)^{\frac1p}, \quad \text{for } \k(\xi)Y(\xi)>0.
\end{equation}
Using Assumption \ref{a:C1isolata}(i)(ii) we have that the right-hand side of the latter equation is nonnegative for all $\xi\neq0$, in particular on the set $\{\k(\xi) Y(\xi)\leq 0\}$. We deduce
\begin{equation}
    (\k Y)_+(\xi)\leq |\k(\xi)|m^{-\frac1p} \left(\Aprim{\xi}{Y(\xi)}\right)^{\frac1p}, \quad \text{for } \xi\neq 0.
\end{equation}
Integrating over $\Omega\ceq(x_-,x_+)\cap(-\xi_0,\xi_0)$ we get
\begin{equation}
    \int_\Omega(\k Y)_+(\xi)\df\xi \leq
    m^{-\frac1p}\int_\Omega|\k(\xi)| \left(\Aprim{\xi}{Y(\xi)}\right)^{\frac1p}\df\xi.
\end{equation}
We next apply the H\"older inequality with exponents $p$ and $p'$, obtaining
\begin{equation}
\label{eq:holder-nbh}
    \int_\Omega (\kappa Y)_+(\xi)\df\xi \leq
    m^{-\frac1p}\left(  \int_{-\xi_0}^{\xi_0} |\kappa(\xi)|^{p'}\df \xi \right)  ^{\frac1{p'}}\left(\int_{x_-}^{x_+}\Aprim{\xi}{Y(\xi)}\df\xi\right)^{\frac1p}.
\end{equation}
We finish the proof applying Proposition \ref{prop:endpoint}.
\end{proof}

When we prove the minimality of only one branch of parabola, we can estimate directly  $\int_{0}^{\xi_s} (\kappa Y)_+(\xi)\df\xi$ using the fact that the competitor starts at the degeneracy point. Indeed, in this case $Y(0)=0$ and therefore we get an estimate of $|Y(\xi)|$ without using the end-point condition, but only that the competitor has shorter length, see Lemma \ref{lem:cost}.

\begin{lemma}
\label{lem:length-near-degpoint-1branch}
Assume $t_-=0$. Let $\rho_0>0$ be given by Lemma \ref{lem:cost}. Then, there exists $\Xi>0$ such that for all $\rho\in(0,\rho_0)$, for every competitor $\tilde u$, and every $\xi_0\in(0,\min\{\Xi,x_+\})$, we have
\begin{equation}
\label{eq:length-near-degpoint-1branch}
   \int_0^{\xi_0}\kappa(\xi)|Y(\xi)|\df\xi\le \frac{2}{q-1}\,(2h(\rho)\beta)^{\frac12}\kappa(\xi_0)\xi_0^{\frac32}(1+2\xi_0^{-1}\beta)^{\frac12},
\end{equation}
where $h(\rho)\ceq \frac{(1+\theta)^3}{1-\theta}$ (see \eqref{eq:def-theta}).
\end{lemma}

\begin{proof} Set $\Xi\ceq (12qc_*)^{-\frac1{q-1}}$ and $\rho_0\ceq (12qc_*3^{q-1})^{-\frac{1}{q-1}}$, so that $\theta\leq\frac{1}{12}$ (see \eqref{eq:def-theta} and \eqref{eq:rho0}). Fix $\rho<\rho_0$, a competitor $\tilde u$ for $\g_\rho$, and $\xi_0<\Xi$.

By Lemma~\ref{lem:cost}(v) we have
\begin{align}
\int_0^{\xi_0}\kappa\,|Y|\df\xi &\le (2h(\rho)\beta)^{\frac12}\int_0^{\xi_0}\kappa(\xi)(\xi+2\beta)^{\frac12}\df\xi \\
&\leq (2h(\rho)\beta)^{\frac12}\xi_0^{\frac12}(1+2\xi_0^{-1}\beta)^{\frac12}\int_0^{\xi_0}\k(\xi)\df\xi.
\label{eq:stima-k|Y|-1branch}
\end{align}
We are left to estimate $\int_0^{\xi_0}\k(\xi)\df\xi$.

For $\xi>0$, by \eqref{eq:kappapiccolo}, we have $0<\kappa(\xi)\le\varphi''(1)\xi^{q-2}$.
Moreover, since $\xi_0\le \Xi$, we have $\varphi'(\xi_0)=qc\xi_0^{q-1}\le qc_*\Xi^{q-1}=\frac1{12}$, so that
$(1+\varphi'(\xi_0)^2)^{-\frac32}\ge(1+\frac1{144})^{-\frac32}\ge\frac12$, which implies $2\k(\xi_0)\geq \varphi''(1)\xi_0^{q-2}$. Therefore, we have
\begin{equation}
\kappa(\xi)\le\varphi''(1)\xi_0^{q-2}\Big(\frac{\xi}{\xi_0}\Big)^{q-2}\le2\kappa(\xi_0)\xi_0^{2-q}\xi^{q-2}, \quad \text{for all $\xi\in(0,\xi_0]$}.
\end{equation}
Plugging the latter inequality into \eqref{eq:stima-k|Y|-1branch} we get \eqref{eq:length-near-degpoint-1branch}.
\end{proof}

\section{Non-minimality}
\label{sec:notmin}
\label{sec:taglia}

In this section we prove the non-minimality part of Theorem \ref{thm:MAIN}, i.e., we prove that $\gamma_\rho$ is not of minimal length as soon as Condition \eqref{C} does not hold. To do this, we use the following consequence of the ball--box theorem, see  \cite{libro_Enrico}. If $s$ is the step at $p\in\R^3$, see \eqref{eq:def-step}, then there exist $C_{bb}>0$ and a neighborhood $U$ of $p$ such that $d(x,p)\le C_{bb}|x-p|^{1/s}$ for all $x\in U$, where $d$ is the sub-Riemannian distance defined in Section 2. By definition of $d$ and being the manifold complete, every $x\in U$ is then joined to $p$ by a horizontal curve of length at most $C_{bb}|x-p|^{1/s}$. Recall that we denote with $L(u)$ the $L^1$ norm of a control $u$, i.e., the length of horizontal curves with control $u$.

\begin{lemma}[Cut-and-paste criterion]
\label{lem:taglia-cuci}
Let $u\in L^1([0,T],\R^2)$, let $p\ceq\End(u)$, let $s$ be the step at $p$, and let $C_{bb}$, $U$ be as above. Assume that there is $\tilde u\in L^1([0,\tilde T],\R^k)$ with $\End(\tilde u)\in U$ and
\begin{equation}
\label{eq:main-thm}
C_{bb}\big|\End(\tilde u)-\End(u)\big|^{\frac1s}<\big(\LL(u)-\LL(\tilde u)\big).
\end{equation}
Then, a horizontal curve with control $u$ is not length-minimizing.
\end{lemma}

\begin{proof}
Let $\eta,\tilde\eta:[0,T]\to\R^3$ be horizontal curves with control, respectively, $u$ and $\tilde u$, and with $\eta(0)=\tilde\eta(0)$, $\eta(1)=\End(u)$, and $\tilde\eta(1)=\End(\tilde u)$. If \eqref{eq:main-thm} holds, let $\sigma$ be a horizontal curve from $\End(\tilde u)$ to $p$ of length at most ${C_{bb}}|\End(\tilde u)-p|^{1/s}$. The concatenation $\tilde\eta*\sigma$ joins $\eta(0)$ to $p$ and has length at most $\LL(\tilde u)+{C_{bb}}|\End(\tilde u)-\End(u)|^{1/s}<\LL(u)$.
\end{proof}

In the next theorem we show that the condition \eqref{C} is necessary for local length-minimality in a neighborhood of the degeneracy point $\gamma(0)$. We point out that in the following theorem we do not assume that the curve that we consider is $C^1$-isolated.
\begin{theorem}[Non-minimality if \eqref{C} is not satisfied]
\label{thm:notmin}
In the setting of Section \ref{sec:setting}, assume that $A_1$ is $q$-homogeneous of degree $d$ with $d-q>4q-4$. Then, for every $T>0$, the arc $\g|_{[0,T]}$ in Definition \ref{def:gamma} is not length-minimizing.
\end{theorem}

\begin{proof}
Fix $T>0$, let $u$ be the control of $\g|_{[0,T]}$ and $p\ceq\g(T)=\End(u)$. Since $\gamma$ is abnormal and non-constant we have $A_1(\pi p)=0$. Moreover, by Assumption \ref{a:niceabnormal-equiv} we have $\partial_2A_1(\pi p)\ne0$. Since, $[X_1,X_2](p)=0$ and $[[X_1,X_2],X_2](p)=-\partial_2A_1(\pi p)\partial_3\ne0$, the step at $p$ is $3$. Let $C_{bb}$ and $U$ be as in Lemma~\ref{lem:taglia-cuci} with $s=3$.

For $\rho\in(0,T)$ let us define
\begin{equation}
    v_\rho:[0,T]\to\R^2, \qquad v_\rho(t)\ceq\big(\frac{\pi\g(\rho)}\rho-u(t)\big)\mathbf 1_{[0,\rho]}(t).
\end{equation}
For $x,y\in\R^2$, denote by $[x,y]$ the segment joining the two points. Denote by $\eta$ the curve with control ${u+v_\rho}$. Then, $\pi\eta$ is exactly the concatenation $[\pi\g(0),\pi\g(\rho)]*\pi\g|_{[\rho,T]}$.

We start computing the variation of length. Since $1+\frac t2-\frac{t^2}8\leq (1+t)^{{\frac{1}{2}}}\le1+\frac t2$ for $t\ge0$, and being $\varphi(x)=cx^q$, we have
\begin{equation}
\begin{split}
\LL(u)-\LL(u+v_\rho)&=\int_0^{\g_1(\rho)}\!\big(1+\varphi'^2\big)^{\frac12}\df x-\|\pi\eta(\rho)\|\\
&=\int_0^{\g_1(\rho)}\big(1+\varphi'^2\big)^{\frac12}\df x-\Big(\g_1(\rho)^2+\varphi(\g_1(\rho))^2\Big)^{\frac12}\\
&\ge\frac12\int_0^{\g_1(\rho)}\varphi'^2\df x-\frac{\varphi(\g_1(\rho))^2}{2\g_1(\rho)}-\frac18\int_0^{\g_1(\rho)}\varphi'^4\df x\\
&=\frac{(q-1)^2c^2}{2(2q-1)}\g_1(\rho)^{2q-1}-\frac{q^4c^4}{8(4q-3)}\g_1(\rho)^{4q-3}.
\end{split}
\end{equation}
Since $\gamma_1(\rho)=\rho+o(\rho) $ there exist $\rho_1>0,C>0$ such that
\begin{equation}
    \label{eq:nonmin-l-estimate}
    \text{$\LL(u)-\LL(u+v_\rho)\ge C\rho^{2q-1}$ for all $\rho\le\rho_1$.}
\end{equation}

We next compute the end-point variation. Since $\pi\eta|_{[\rho,T]}=\pi\g|_{[\rho,T]}$ and vertical translations are isometries, we have $\End(u+v_\rho)-\End(u)=(0,0,\Delta_\rho)$, where $\Delta_\rho$ is the variation of the third component between $\pi\g|_{[0,\rho]}$ and the segment $[\pi\g(0),\pi\g(\rho)]$. We apply Proposition~\ref{lem:variations}(ii), with $[t_-,t_+]=[0,\rho]$, to the segment parameterized by arc-length, which is a competitor. Its first coordinate is injective, so $V\equiv0$, and Remark \ref{rem:monotone-curve} gives
\begin{align}
&\Delta_\rho=-\int_0^{\g_1(\rho)}\!\!\int_0^{Y(\xi)}A_1\big(\xi,\varphi(\xi)+\zeta\big)\df\zeta\df\xi,\\
&Y(\xi)=\frac{\varphi(\g_1(\rho))}{\g_1(\rho)}\,\xi-\varphi(\xi).
\end{align}
We point out that
\begin{equation}
\label{eq:estimate-Y-rhovariation}
    0\leq Y(\xi) \leq c\g_1(\rho)^q.
\end{equation}
Hence, for all $\zeta\in [0,Y(\xi)]$, using \eqref{eq:lem:g:item-iii}, we get $|A_1(\xi,\varphi(\xi)+\zeta)|\le C_A(\g_1(\rho)+(2c\,\g_1(\rho)^q)^{1/q})^d=C_A(1+(2c)^{1/q})^d\g_1(\rho)^d \leq C'\rho^d $, with $C'\ceq \,C_A(1+(2c)^{1/q})^d$. The latter estimate together with \eqref{eq:estimate-Y-rhovariation} implies
\begin{equation}
    \label{eq:nonmin-endpoint-estimate}
    |\Delta_\rho|\le cC'\rho^{d+q+1} .
\end{equation}

We now combine \eqref{eq:nonmin-l-estimate} and \eqref{eq:nonmin-endpoint-estimate} to get
\begin{equation}
\frac{|\End(u+v_\rho)-\End(u)|^{{\frac{1}{3}}}}{\LL(u)-\LL(u+v_\rho)}\le\frac{(cC')^{{\frac{1}{3}}}}{C}\rho^{\frac{d+q+1}3-(2q-1)}=\frac{(cC')^{{\frac{1}{3}}}}{C}\rho^{\frac{{d-q}-(4q-4)}3}\to0 .
\end{equation}
Thus there exists $\rho_2>0$ such that \eqref{eq:main-thm} holds for all $\rho\leq \rho_2$. Since $\End(u+v_\rho)\to p$ as $\rho\to0^+$, there exists $\rho\in(0,\rho_2)$ such that $\End(u+v_\rho)\in U$, hence $\g|_{[0,T]}$ is not length-minimizing by Lemma~\ref{lem:taglia-cuci}.
\end{proof}

\section{Minimality}
\label{sec:main}

In this section we finish the proof Theorem \ref{thm:MAIN}. We also prove a more general statement in the case where the Legendre coefficient becomes zero at a boundary point. The main idea is the following: we start using that competitors have shorter length to prove that $\beta \leq \frac{4}{3}\int_{x_-}^{x_+} \kappa Y$, see Corollary~\ref{cor:variation-length-coincides-monotone-part}. We then use that the curve is strongly $C^1$-isolated (Assumption \ref{a:C1isolata}) to estimate separately, for $\xi_0\in(0,x_+)$, the two integrals  $\int_{(x_-,x_+)\cap(-\xi_0,\xi_0)}(\kappa Y)_+\df\xi$ and $\int_{(x_-,x_+)\setminus(-\xi_0,\xi_0)}(\kappa Y)_+\df\xi $ in terms of $\beta$ (Corollaries \ref{cor:estimate-length-out-singularity}-\ref{cor:estimate-length-nbh-singularity}). The rest of the proof consists in showing that, if condition \eqref{C} holds, we can find a suitable $\xi_0$ for which both integrals are smaller than $\frac{1}{4}\beta$.

We state before a technical lemma.

\begin{lemma}
\label{lem:kappa-integrals}
For all $a,b\in\R$, there exists $\alpha>0$, such that for every $0<\xi_0\le \xi_1\le (12qc_*)^{-\frac1{q-1}}$ there hold
\begin{enumerate}[label=\textup{(\roman*)}]
\item If $(q-2)a+b>-1$,
\begin{equation}
\label{eq:kappa-integrals-near}
\int_{[-\xi_0,\xi_0]\cap\{\kappa\neq0\}}|\kappa(\xi)|^a|\xi|^b\df\xi\le\alpha\kappa(\xi_0)^a \xi_0^{b+1}.
\end{equation}
\item If $(q-2)a+b<-1$,
\begin{equation}
\label{eq:kappa-integrals-far}
\int_{\{\xi_0\le|\xi|\le \xi_1,\ \kappa(\xi)\neq0\}}|\kappa(\xi)|^a|\xi|^b\df\xi \le\alpha\kappa(\xi_0)^a \xi_0^{b+1}.
\end{equation}
\end{enumerate}
\end{lemma}

\begin{proof}
Set $R\ceq(12qc_*)^{-\frac1{q-1}}$, so that we have $qc_*R^{q-1}=\frac1{12}$.

Fix $a,b\in\R$ such that $\lambda\ceq (q-2)a+b\neq -1$. Define
\begin{equation}
\label{eq:kappa-integrals-alpha}
\sigma_a\ceq
\begin{cases}
\big(\frac{2\kappa_*}{\varphi''(1)}\big)^{a}, & a\ge0,\\
\big(\frac{2\varphi''(1)}{\kappa_\flat}\big)^{-a}, & a<0,
\end{cases}
\qquad
\alpha\ceq\frac{2\sigma_a}{|\lambda+1|},
\end{equation}
where $\k_*$ and $\k_\flat$ are defined in \eqref{eq:k*}-\eqref{eq:kbemolle}. Fix $0<\xi_0\leq\xi_1\leq R$.

First, we observe the following pointwise estimates for $\kappa$
    \begin{align}
        &|\kappa(\xi)|\le\kappa_*|\xi|^{q-2}, \quad \text{for all } \xi\in[-R,R]\setminus\{0\}, \label{eq:kappa-integrals-pointwise-bound1}
        \\
        &|\kappa(\xi)|\ge\frac{\kappa_\flat}{2}|\xi|^{q-2}, \quad \text{for all $\xi\in[-R,R]\setminus\{0\}$ with $\kappa(\xi)\neq0$},
        \label{eq:kappa-integrals-pointwise-bound2}
        \\
        & \frac{\varphi''(1)}{2}\xi^{q-2}\le\kappa(\xi)\le\varphi''(1)\xi^{q-2}, \quad \text{for all $\xi\in(0,R]$}.
        \label{eq:kappa-integrals-pointwise-bound3}
\end{align}
These estimates directly follows by $\varphi'(\xi)=qc_{\sgn(\xi)}|\xi|^{q-1}\sgn(\xi)$, $\k(\xi)=\varphi''(\sgn(\xi))(1+\varphi'(\xi)^2)^{-\frac32}|\xi|^{q-2}$, and also from the fact that $|\varphi'(\xi)|\leq \frac1{12}$ and $\frac12\leq(1+\varphi'(\xi)^2)^{-\frac32}\leq1$ for $\xi\in(-R,R)$.

Secondly, we estimate $|\kappa|^a|\xi|^b$ pointwisely. We claim that
\begin{equation}
\label{eq:kappa-integrals-sandwich}
|\kappa(\xi)|^a|\xi|^b\le\sigma_a\,\kappa(\xi_0)^a\xi_0^{-(q-2)a}|\xi|^{\lambda}, \quad \text{for all $\xi\in(-R,R)$ with $\k(\xi)\neq0$} .
\end{equation}
If $a\ge0$, then by \eqref{eq:kappa-integrals-pointwise-bound1} we have $|\kappa(\xi)|^a\le\kappa_*^a|\xi|^{(q-2)a}$, while \eqref{eq:kappa-integrals-pointwise-bound3} implies $\xi_0^{(q-2)a}\leq (\frac2{\varphi''(1)})^a\k(\xi_0)^a$. Hence
\begin{align}
|\kappa(\xi)|^a &\le
\kappa_*^a\xi_0^{(q-2)a}\xi_0^{-(q-2)a}|\xi|^{(q-2)a}
\le\left(\frac{2\kappa_*}{\varphi''(1)}\right)^a\kappa(\xi_0)^a\xi_0^{-(q-2)a}|\xi|^{(q-2)a}.
\end{align}
If $a<0$, the map $\tau\mapsto\tau^a$ is decreasing on $(0,+\infty)$. Then, by \eqref{eq:kappa-integrals-pointwise-bound2} we have $|\kappa(\xi)|^a\le\big(\frac{\kappa_\flat}2\big)^a|\xi|^{(q-2)a}$, while \eqref{eq:kappa-integrals-pointwise-bound3} gives $\xi_0^{(q-2)a}\le\varphi''(1)^{-a}\kappa(\xi_0)^a$.
Hence
\begin{equation}
|\kappa(\xi)|^a\le\Big(\frac{\kappa_\flat}{2}\Big)^a \xi_0^{(q-2)a}\xi_0^{-(q-2)a}|\xi|^{(q-2)a}\le\Big(\frac{2\varphi''(1)}{\kappa_\flat}\Big)^{-a}\kappa(\xi_0)^a\xi_0^{-(q-2)a}|\xi|^{(q-2)a}.
\end{equation}
In both cases, multiplying by $|\xi|^b$ and using $\lambda=(q-2)a+b$, we get \eqref{eq:kappa-integrals-sandwich}.

The last step is to integrate $|\k|^a|\xi|^b$. When $\lambda>-1$, we integrate \eqref{eq:kappa-integrals-sandwich} over $[-\xi_0,\xi_0]\cap\{\xi\mid\k(\xi)\neq0\}$, which gives \eqref{eq:kappa-integrals-near}. When $\lambda<-1$, it is enough to integrate \eqref{eq:kappa-integrals-sandwich} over $\{\xi_0\leq|\xi|\leq\xi_1, \, \k(\xi)\neq0\}$ and we get \eqref{eq:kappa-integrals-far}.
\end{proof}

\begin{theorem}[Minimality with degeneracy point in the interior]
\label{thm:mainB}
Assume that $\g$ is abnormal. Assume that $A_1$ satisfies Assumptions~\ref{a:homogeneous}, \ref{a:niceabnormal}, and~\ref{a:C1isolata}. Assume that condition~\eqref{C} holds. Then, there exists $\rho>0$ such that the curve $\gamma|_{[-\rho,\rho]}$ is the unique length-minimizing curve between $\g(-\rho)$ and $\g(\rho)$, up to reparameterization.
\end{theorem}

\begin{proof}
If $d=q$, \eqref{eq:ordine-c-gamma} and the continuity of $c_\gamma$ give that $c_\gamma(0)\neq0$, thus $\gamma$ is locally length-minimizing at $0$ being nice-abnormal in a neighborhood of $0$ (see \cite{LS95}).
Therefore in the following we assume $d>q$.

For $a,b\in\R$, denote by $\a(a,b)$ the constant given by Lemma \ref{lem:kappa-integrals}. Let $C_0, C, \bar C>0$ be the constants given, respectively, by Lemma \ref{lem:cost}, Corollary \ref{cor:estimate-length-out-singularity}, and Corollary \ref{cor:estimate-length-nbh-singularity}. Let $\rho_1>0$ be given by Proposition \ref{prop:endpoint}, see \eqref{eq:rho1}. Fix $\bar C_0$ such that (such a $\bar C_0$ exists by Condition \eqref{C})
\begin{equation}
\label{eq:Crivista}
    \frac{1}{\cc(\xi)}\leq \frac{\bar C_0}{\k(\xi)^4\xi^4}, \quad \text{for a.e. } \xi\in\left[\gamma_1(-1),\gamma_1(1)\right].
\end{equation}
Fix $\rho_2>0$ such that $\rho\in(0,\rho_2]$ we have
\begin{equation}
\label{eq:rho2-2branches}
    \bar C
    \k_*\a\Big(\frac{d+q}{d},0\Big)^{\frac d{d+q}}
    \rho^{\frac{q(d-q)}{d+q}}
    +2C\bar C_0^{\frac12} \k_\flat^{-1}\a(-2,-4)^{\frac12}\rho^{\frac{d-q}{2}} \leq \frac12.
\end{equation}

We now fix
\begin{equation}
    \label{eq:rhofinale}
    \rho<\min\Big\{\frac{1}{12},\rho_1,\rho_2, C_0^{-\frac{1}{2q-1}},(12qc_*)^{-1/(q-1)}C_0^{\frac{-1}{(2q-1)}}\Big\}
\end{equation}
In particular,
by definition of $\rho_1$, we have $\theta\leq\frac1{16}$ (see \eqref{eq:rho1}). We claim that $\g|_{[-\rho,\rho]}$ is length-minimizing.

Fix a competitor $\w$ with control $\tilde u$ for $\gamma_\rho$ such that $\End(\tilde u)=\End(u)$. Recall that $\beta\geq0$. Since $\theta\leq \frac1{16}$, by Corollary~\ref{cor:variation-length-coincides-monotone-part} we have
\begin{equation}
    \label{eq:verystart}
    0\leq L(\g)-L(\w)\leq \int_{x_-}^{x_+}\k(\xi)Y(\xi)\df\xi-\frac34 \beta.
\end{equation}
For $\xi_0>0$, denote
\begin{align}
    &\Omega_1=\Omega_{1,\xi_0}\ceq (x_-,x_+)\cap(-\xi_0,\xi_0),\\
    &\Omega_2=\Omega_{2,\xi_0}\ceq \Big((x_-,x_+)\setminus(-\xi_0,\xi_0)\Big)\cap\{\xi\in\R\mid\k(\xi)\neq0\}.
\end{align}
From \eqref{eq:verystart} we have, for all $\xi_0>0$,
\begin{equation}
    \frac34 \beta \leq \int_{\Omega_1}(\kappa Y)_+(\xi)\df\xi+\int_{\Omega_2}(\kappa Y)_+(\xi)\df\xi.
\end{equation}
We then apply Corollary \ref{cor:estimate-length-out-singularity} and \eqref{eq:Crivista} to get  (note that  $[x_-,x_+]\subseteq \gamma_1([-1,1])$)
\begin{align}
    \int_{\Omega_2}(\kappa Y)_+(\xi)\df\xi &\leq C\left(\int_{\Omega_2}\frac{\kappa(\xi)^2}{\cc(\xi)}\df\xi\right)^{\frac12}\rho^{\frac{d-q}2}\beta^{\frac32}
    \leq
    C\bar C_0^\frac{1}{2}\left(\int_{\Omega_2}\frac{1}{\kappa(\xi)^2\xi^4}\df\xi\right)^{\frac12}\rho^{\frac{d-q}2}\beta^{\frac32}.
\end{align}
Hence, for all $\xi_0>0$, we have,
\begin{equation}
    \label{eq:fondamentale}
    \frac34\beta \leq \int_{\Omega_1}(\k Y)_+(\xi)\df\xi + C\bar C_0^{\frac12}\left(\int_{\Omega_2}\frac{1}{\kappa(\xi)^2\xi^4}\df\xi\right)^{\frac12}\rho^{\frac{d-q}2}\beta^{\frac32}.
\end{equation}


By Assumption \ref{a:C1isolata}(v), we have $A_1(0,1)\neq0$ and that $|\k|^{\frac{d+q}{d}}$ is integrable in a neighborhood of the origin.

We apply Corollary \ref{cor:estimate-length-nbh-singularity} to \eqref{eq:fondamentale}
\begin{align}
    \label{eq:stimaD-caso-brutto}
    \frac34\beta\le  \bar C\left(\int_{-\xi_0}^{\xi_0}|\kappa|^{\frac{d+q}{d}}\df\xi\right)^{\frac{d}{d+q}}\rho^{\frac{q(d-q)}{d+q}}\beta^{\frac{3q}{d+q}} +
    C\bar C_0^\frac{1}{2}\left(\int_{\Omega_2}\frac{1}{\kappa(\xi)^2\xi^4}\df\xi\right)^{\frac12}\rho^{\frac{d-q}2}\beta^{\frac32}.
\end{align}
Since $\k(\xi)=\varphi''(\sgn(\xi))(1+\varphi'(\xi)^2)^{-\frac32}|\xi|^{q-2}$ and $|\k|^{\frac{d+q}{d}}$ is integrable, we have
\begin{equation}
    \label{eq:svii-dq}
    \frac{(q-2)(d+q)}{d}>-1
\end{equation}
We now apply Lemma \ref{lem:kappa-integrals} to estimate the two integrals appearing in the right hand side of \eqref{eq:stimaD-caso-brutto}. For $\int_{-\xi_0}^{\xi_0}|\k|^{\frac{d+q}d}\df\xi$, we use the Lemma with $a=\frac{d+q}{d}$ and $b=0$. By \eqref{eq:svii-dq} we have $(q-2)a+b>-1$, so that Lemma \ref{lem:kappa-integrals}(i) implies
\begin{equation}
\label{eq:stima-primo-int}
    \int_{-\xi_0}^{\xi_0}|\k(\xi)|^{\frac{d+q}{d}}\df\xi \leq \a\Big(\frac{d+q}{d},0\Big) \k(\xi_0)^{\frac{d+q}{d}}\xi_0\leq \k_*^{\frac{d+q}{d}}\a\Big(\frac{d+q}{d},0\Big)\xi_0^{1+\frac{(q-2)(d+q)}{d}}.
\end{equation}
For the second integral, we note that by the arc-length parameterization of $\g$, we have $x_-,x_+\leq\rho$, and that by $q>1$, we have $-2(q-2)-4<-1$. Thus, by Lemma \ref{lem:kappa-integrals}(ii) we get
\begin{equation}
\label{eq:stima-secondo-int}
    \int_{\Omega_2}\frac{1}{\k(\xi)^2\xi^4}\df\xi \leq \a(-2,-4)\k(\xi_0)^{-2}\xi_0^{-3}\leq 4\k_\flat^{-2}\a(-2,-4)\xi_0^{-2(q-2)-3}
\end{equation}
Combining \eqref{eq:stimaD-caso-brutto}, \eqref{eq:stima-primo-int}, \eqref{eq:stima-secondo-int}, and $\beta^{\frac{3q}{d+q}}=\beta^{1+\frac{2q-d}{d+q}}$, we get
\begin{equation}
    \begin{split}
        \frac34\beta \leq & \ \bar C
    \k_*\a\Big(\frac{d+q}{d},0\Big)^{\frac d{d+q}} \xi_0^{\frac{d}{d+q}\big(1+\frac{(q-2)(d+q)}{d}\big)}
    \rho^{\frac{q(d-q)}{d+q}}\beta^{1+\frac{2q-d}{d+q}}
    \\
    &+ 2C\bar C_0^{\frac12} \k_\flat^{-1}\a(-2,-4)^{\frac12}\xi_0^{2-q-\frac32}\rho^{\frac{d-q}{2}}\beta^{\frac32}.
    \end{split}
\end{equation}
If $\beta=0$ we conclude by Proposition~\ref{lem:variations}(iii). Assume now $\beta>0$
We now choose $\xi_0$ such that $\xi_0^{2-q-\frac32}\beta^{\frac32}=\beta$, i.e., we choose $\xi_0=\beta^{\frac1{2q-1}}$. Plugging this $\xi_0$ in the latter estimate we get
\begin{equation}
\label{eq:stimaD-quasi-finale}
    \begin{split}
        \frac34\beta \leq & \ \bar C
    \k_*\a\Big(\frac{d+q}{d},0\Big)^{\frac d{d+q}}
    \rho^{\frac{q(d-q)}{d+q}}\beta^{1+\frac{2q-d}{d+q}+\frac{d+(q-2)(d+q)}{(d+q)(2q-1)}}
    \\
    &+ 2C\bar C_0^{\frac12} \k_\flat^{-1}\a(-2,-4)^{\frac12}\rho^{\frac{d-q}{2}}\beta.
    \end{split}
\end{equation}
We next observe that
\begin{equation}
    \frac{2q-d}{d+q}+\frac{d+(q-2)(d+q)}{(d+q)(2q-1)} = \frac{q(5q-4-d)}{(d+q)(2q-1)}\geq0,
\end{equation}
where the inequality is provided by Condition \eqref{C} (i.e., $d\leq5q-4$ by the equivalent form in \eqref{eq:C-coi-numeri}). Since $\beta<1$ (provided by Lemma \ref{lem:cost}(iii) and \eqref{eq:rhofinale}), from \eqref{eq:stimaD-quasi-finale} we have
\begin{equation}
\label{eq:stimaD-finale}
    \frac34 \beta \leq
    \left( \bar C
    \k_*\a\Big(\frac{d+q}{d},0\Big)^{\frac d{d+q}}
    \rho^{\frac{q(d-q)}{d+q}}
    +2C\bar C_0^{\frac12} \k_\flat^{-1}\a(-2,-4)^{\frac12}\rho^{\frac{d-q}{2}} \right)\beta
\end{equation}
By \eqref{eq:rhofinale} and \eqref{eq:rho2-2branches} the right hand side in \eqref{eq:stimaD-finale} is smaller than $\frac12\beta$, i.e., we have $\frac34\beta\leq \frac12 \beta$, which implies $\beta=0$. We conclude the proof using Proposition~\ref{lem:variations}(iii).
\end{proof}

We next state and prove the minimality theorem for the case where there is a unique isolated degeneracy point at the boundary. In this case, since competitors start at the degeneracy point, we can estimate the length gain in a neighborhood of the degeneracy point directly with Lemma \ref{lem:length-near-degpoint-1branch}, and we need the end-point condition only for the estimate away from the degeneracy point. This is the reason why Assumption \ref{a:C1isolata}(v) is dropped when the degeneracy point is isolated and at the boundary.

\begin{theorem}
    \label{thm:one-arc-facile}
    Assume that $t_-=0$. Assume that Assumptions \ref{a:homogeneous}, \ref{a:niceabnormal} and \ref{a:C1isolata}(i)(iii) hold. Assume that \eqref{C} holds. Then there is $\rho>0$ such that $\gamma|_{[0,\rho]}$ is the unique length-minimizing curve between $\gamma(0)$ and $\gamma(\rho)$, up to reparameterization.
\end{theorem}

\begin{proof}
If $d=q$, \eqref{eq:ordine-c-gamma} and the continuity of $c_\gamma$ give that $c_\gamma(0)\neq0$, thus $\gamma$ is locally length-minimizing at $0$ being nice-abnormal in a neighborhood of $0$ (see \cite{LS95}).
Therefore in the following we assume $d>q$.

Let $C_0$ be as in Lemma \ref{lem:cost}. For $\rho>0$, let $h(\rho)=\frac{(1+\theta)^3}{1-\theta}$ be as in Lemma \ref{lem:cost}(v), see also \eqref{eq:def-theta}, and note that $h(\rho)\to1$ as $\rho\to0$. Let $\a=\a(-2,-4)$ be given by Lemma \ref{lem:kappa-integrals}. Let $C>0$ be given by Corollary \ref{cor:estimate-length-out-singularity-one-branch}. Fix $\bar C_0$ such that (such a $\bar C_0$ exists by Condition \eqref{C})
\begin{equation}
\label{eq:Crivista2}
    \frac{1}{\cc(\xi)}\leq \frac{\bar C_0}{\k(\xi)^4\xi^4}, \quad \text{for a.e. } \xi\in\gamma_1([0,1]).
\end{equation}
Fix $\mu\in\big(0,\min\{\frac{(q-1)^2}{128\varphi''(1)^2},\frac1{C_0}\}\big)$ and define $\nu_\rho\ceq (\mu^{-1}C_0^{2q-2})^{\frac{1}{2q-1}}\rho^{2q-2}$.

Let $\rho_1>0$ be given by Proposition \ref{prop:endpoint}, see \eqref{eq:rho1}. In particular, we have $\theta\leq\frac{1}{16}$. Define
\begin{equation}
    \label{eq:rho2}
    \rho_2\ceq \sup\left\{\rho>0 \ \Big| \
    \frac{2\varphi''(1)}{q-1}\sqrt{2\mu h(\rho)(1+2\nu_\rho)}\leq \frac14
    \right\}.
\end{equation}
Set $\rho_3\ceq \Big(\frac{\varphi''(1)\mu^{\frac12}}{8C(\a \bar C_0)^{\frac12}}\Big)^{\frac{2}{d-q}}$. Fix $\rho<\min\{\frac1{12},\rho_1,\rho_2,\rho_3\}$. We claim that $\gamma|_{[0,\rho]}$ is length-minimizing.

Let $\tilde u$ be a competitor for $\g|_{[0,\rho]}$ with $\End(\tilde u)=\End(u)$. Assume by contradiction that $\beta>0$. By Corollary~\ref{cor:variation-length-coincides-monotone-part} and $\theta\leq\frac1{16}$, we have
\begin{equation}
    \label{eq:stima-D-above}
   \frac34 \beta
   \leq
   \int_0^{\xi_0}\kappa(\xi)|Y(\xi)|\df\xi + \int_{\xi_0}^{x_+}(\kappa Y)_+(\xi)\df\xi, \quad \text{for all } \xi_0>0.
\end{equation}
We estimate the two integrals on the right hand side in \eqref{eq:stima-D-above} using Lemma \ref{lem:length-near-degpoint-1branch} and Corollary \ref{cor:estimate-length-out-singularity-one-branch}. We get
\begin{equation}
 \label{eq:stima-D-above2}
\begin{split}
    \frac34 \beta \leq & \
    \frac{2}{q-1}\,(2h(\rho)\beta)^{\frac12}\kappa(\xi_0)\xi_0^{\frac32}(1+2\xi_0^{-1}\beta)^{\frac12}
    \\&
    + C\left(\int_{\xi_0}^{x_+} \frac{\kappa(\xi)^2}{\cc(\xi)}\df \xi \right)^{\frac12} \rho^{\frac{d-q}{2}}\beta^{\frac32}.
\end{split}
\end{equation}
Since $x_+\leq\rho$ (by the arc-length parameterization of $\g|_{[0,\rho]}$), we use \eqref{eq:Crivista2} to estimate the second term in the right hand side of \eqref{eq:stima-D-above2} and we get
\begin{equation}
 \label{eq:stima-D-above3}
    \begin{split}
        \frac34 \beta \leq & \
    \frac{2}{q-1}\,(2h(\rho)\beta)^{\frac12}\kappa(\xi_0)\xi_0^{\frac32}(1+2\xi_0^{-1}\beta)^{\frac12}
    \\&
    + C\bar C_0^{\frac12}\left(\int_{\xi_0}^{x_+} \frac1{\kappa(\xi)^2\xi^4}\df \xi \right)^{\frac12} \rho^{\frac{d-q}{2}}\beta^{\frac32}.
    \end{split}
\end{equation}
Now we apply Lemma \ref{lem:kappa-integrals}(ii) with $a=-2$, $b=-4$, and $\xi_1=x_+$. Note that $x_+\leq\rho\leq\rho_1\leq(12qc_*)^{-\frac1{q-1}}$ (the first inequality holding by the arc-length parameterization of $\gamma$) and $-2(q-2)-4<-1$ since $q>1$. Then, from \eqref{eq:stima-D-above3} we get
\begin{equation}
 \label{eq:stima-D-above4}
    \begin{split}
        \frac34 \beta \leq & \
    \frac{2}{q-1}\,(2h(\rho)\beta)^{\frac12}\kappa(\xi_0)\xi_0^{\frac32}(1+2\xi_0^{-1}\beta)^{\frac12}
    \\&
    + C(\a\bar C_0)^{\frac12}\k(\xi_0)^{-1}\xi_0^{-\frac32} \rho^{\frac{d-q}{2}}\beta^{\frac32}
    \end{split}
\end{equation}
We use the estimate $\frac12\varphi''(1)\xi_0^{q-2}\leq \k(\xi_0)\leq \varphi''(1)\xi_0^{q-2}$ in \eqref{eq:stima-D-above4} and we get
\begin{equation}
     \label{eq:stima-D-above5}
    \begin{split}
        \frac34 \beta \leq & \
    \frac{2\varphi''(1)}{q-1}\,(2h(\rho)\beta)^{\frac12}\xi_0^{q-2+\frac32}(1+2\xi_0^{-1}\beta)^{\frac12}
    \\&
    + \frac{2C(\a\bar C_0)^{\frac12}}{\varphi''(1)}\xi_0^{2-q-\frac32} \rho^{\frac{d-q}{2}}\beta^{\frac32}.
    \end{split}
\end{equation}
We now choose $\xi_0$ so that both $\frac{2\varphi''(1)}{q-1}\,(2h(\rho)\beta)^{\frac12}\xi_0^{q-2+\frac32}(1+2\xi_0^{-1}\beta)^{\frac12}<\frac14 \beta$ and $\frac{2C(\a\bar C_0)^{\frac12}}{\varphi''(1)}\xi_0^{2-q-\frac32} \rho^{\frac{d-q}{2}}\beta^{\frac32}\leq\frac14\beta$, i.e., we choose $\xi_0=(\mu\beta)^{\frac{1}{2q-1}}>0$. Indeed, by this choice of $\xi_0$ and $\beta\leq C_0\rho^{2q-1}$ (cf. Lemma \ref{lem:cost}(iii)), we have $\xi_0^{-1}\beta\leq \nu_\rho$. Then, from $\rho\leq\rho_2$, \eqref{eq:rho2}, and \eqref{eq:stima-D-above5}, we deduce
\begin{equation}
     \label{eq:stima-D-above6}
    \begin{split}
        \frac34 \beta \leq & \
    \frac{2\varphi''(1)}{q-1}\,(2h(\rho)(1+2\nu_\rho))^{\frac12}\xi_0^{\frac{2q-1}2}\beta^{\frac12}
    + \frac{2C(\a\bar C_0)^{\frac12}}{\varphi''(1)}\xi_0^{\frac{1-2q}2} \rho^{\frac{d-q}{2}}\beta^{\frac32}.
    \end{split}
\end{equation}
We then substitute $\xi_0=(\mu\beta)^{\frac1{2q-1}}$ into \eqref{eq:stima-D-above6}, and we obtain
\begin{equation}
    \frac34\beta\leq \left(\frac{2\varphi''(1)}{q-1}\,(2\mu h(\rho)(1+2\nu_\rho))^{\frac12} + \frac{2C(\a\bar C_0)^{\frac12}}{\mu^{\frac12}\varphi''(1)} \rho^{\frac{d-q}{2}}\right)\beta.
\end{equation}
Since $\rho\leq\rho_2$ and $\rho\leq\rho_3$, the latter inequality implies $\frac34\beta\leq(\frac14+\frac14)\beta=\frac12\beta$, i.e., since $0\leq \beta<1$, we have $\beta=0$. This is a contradiction.
\end{proof}

We prove here the main result of this article.
\begin{proof}[Proof of Theorem \ref{thm:MAIN}]
 Assume first that \eqref{C} does not hold. Then by \eqref{eq:C-coi-numeri} $d-q>4q-4$, and we apply Theorem \ref{thm:notmin} to show that $\gamma$ is not locally length-minimizing in a neighborhood of $0$. 
 Assume now that condition \eqref{C} holds. Then $\gamma$ is locally length-minimizing in a neighborhood of $0$ by Theorem \ref{thm:mainB}.  At any other point $t\neq 0$, by \eqref{eq:ordine-c-gamma} we have that either $\gamma$ is nice abnormal and hence locally length-minimizing by \cite{LS95}, or $c_\gamma=0$ in a neighborhood of $t$, which by \eqref{C} implies that also the curvature $k_\gamma$ is $0$ on that neighborhood and therefore $\gamma$ is locally length-minimizing at $t$.
\end{proof}

\section{Metabelian Carnot groups}
In this section we give the basic definitions about Carnot groups and we prove Theorem \ref{thm:intro-metabelian}.
\begin{definition}
   A \emph{stratification} on a Lie algebra $\mathfrak{g}$ is a direct sum decomposition $\mathfrak{g}=V_1\oplus...\oplus V_s$ satisfying
\begin{equation}
   [V_1,V_j]=V_{j+1}, \ \ \forall j\in\{1,...,s\},
\end{equation}
where $V_{s+1}:=\{0\}$. The subspaces $V_i$ are called \emph{layers}. A Lie algebra equipped with a stratification is called \emph{stratified}.
A \emph{Carnot group} is a simply connected Lie group that with stratified Lie algebra, equipped with the left-invariant extension of the first layer as distribution and a left-invariant Riemannian metric. A Carnot group $G$ is \emph{metabelian} if $[G,G]$ is abelian.
\end{definition}

We denote with $\Ad$ the adjoint map of the group. We recall that
\begin{equation}
    \label{eq:derivative-adjoint}
    \frac{\df}{\df t} \Ad_{g\exp(tX)}Y\Big|_{t=0}=\Ad_g[X,Y], \quad \text{for all } g\in G, X,Y\in \Lie(G),
\end{equation}
see \cite{libro_Enrico}.

A curve $\gamma:I\to G$ is \textit{abnormal} if and only if there exists $\lambda\in \mathfrak{g}^*$ such that $\lambda\Ad_\gamma(V_1)\equiv 0$, see \cite{libro_Enrico}. The curve $\gamma$ satisfies \textit{Goh conditions} if and only if $\lambda\Ad_\gamma(V_1\oplus V_2)\equiv 0$, see \cite{libro_Enrico}. In a Carnot group of $\mathrm{rank} 2$ and horizontal curve is abnormal if and only if it satisfies Goh conditions, see \cite{libro_Enrico}.

\begin{proof}[Proof of Theorem \ref{thm:intro-metabelian}]

Fix a left-invariant orthonormal frame $X_1,X_2$ with $X_1(\gamma(0))=\dot\gamma (0)$.
 We choose on $G$  exponential coordinates of the second type with respect to this frame, so that $G$ is diffeomorphic to $\R^n$ with orthonormal frame of the distribution
 \begin{equation}
     \label{eq:frame-group}
 X_1=\partial_1,\quad X_2=\partial_2+\sum_{i=3}^n A_i\partial_i,
 \end{equation}
  for suitable polynomial functions $A_3,...,A_n$, see \cite{BLP24}.
Since $G$ is metabelian the functions $A_i$ are functions of the first two variables $x_1,x_2$, see \cite{BLP24}.
Define
$$H\ceq \exp(\ker\lambda)<[G,G].$$
$H$ is a closed subgroup of codimension $3$ being $[G,G]$ abelian. The projection $\Pi:G\to M $ in exponential coordinate of the second type is the map
\begin{equation}
    \Pi(x_1,...x_n)=(x_1,x_2,\lambda(x_1,x_2,x_3,...,x_n)).
\end{equation}
The quotient $M\ceq G/H$, admits a unique sub-Riemannian structure that makes the map $\Pi$ a submetry, see \cite[Proposition 7.1.9]{libro_Enrico}.
Moreover, the unique frame $\bar X_1,\bar X_2$ such that
\begin{equation}
    \label{eq:frame-quotient}
\df_g\Pi(X_i(g))=\bar X_i(\Pi(g))
\end{equation}
for all $g\in G$ and $i\in\{1,2\}$, is an orthonormal frame for such a sub-Riemannian structure. Equation \eqref{eq:frame-quotient} gives
$\bar X_1=\partial_1$ and
\begin{equation}
\bar X_2(x_1,x_2)=\partial_2+ A(x_1,x_2)\partial_3,
\end{equation}
with $A(x_1,x_2)\ceq \sum_{3}^n A_i(x_1,x_2)\lambda(\partial_i)$.

We now observe that being $G$ metabelian the vector fields $\partial_i$ are right-invariant for $i\in \{3,...,n\}$, see \cite{BLP24}, thus for $g=(x_1,x_2,...,x_n)$ we have
\begin{align}
\partial_1 A &= \sum_{3}^n \partial_1 A_i(x_1,x_2)\lambda(\partial_i)\\
&= \sum_{3}^n \partial_1 A_i(x_1,x_2)\lambda( \df R_g^{-1}\partial_i)\\
&=\lambda\left(\df R_g^{-1}\sum_{3}^n \partial_1 A_i(x_1,x_2) \partial_i\right )\\
&=\lambda\left(\df R_g^{-1}[X_1,X_2](g)\right )\\
&=\lambda\left(\df R_g^{-1}\df L_g[X_1,X_2]\right )\\
&=\lambda\Ad_g[X_1,X_2]=Q_\lambda(x_1,x_2)
\end{align}
In particular, being $\gamma$ abnormal, it satisfies Goh conditions, hence we have $\lambda\Ad_\g[X_1,X_2]\equiv 0$, which implies that $\Pi \gamma$ is abnormal in $M$ with covector $\df x_3-A(\pi\gamma)\df x_2$.
Finally, by Proposition \ref{lem:conto-c} the Legendre coefficient $c_\gamma$ of $\gamma$ in $M$ satisfies
$$ c_\gamma^G  \stackrel{\eqref{eq:derivative-adjoint}} {=}-\frac{\df}{\df t}\lambda\Ad_{g\exp(tX_2)}[X_1,X_2] \Big|_{t=0}=-\partial_2Q_\lambda  \leq C c_\gamma .$$
The theorem follows by \eqref{C-groups} and Theorem \ref{thm:MAIN}.
\end{proof}

\section{Examples and applications}
\label{sec:applications}

Since in the setting of Section \ref{sec:setting} we consider curves tangent to $\partial_1$, when needed we will perform the following change of coordinates.

\begin{lemma}[Exchange of the coordinates]
\label{lem:swap}
Let $\tilde A\in\R[y_1,y_2]$ be such that $\partial_{y_1}\tilde A(y_1,y_2)=-A_1(y_2,y_1)$. Then there is $h\in\R[x_1,x_2]$ such that $\Phi(x_1,x_2,x_3)\ceq(x_2,x_1,x_3+h(x_1,x_2))$ is a polynomial diffeomorphism of $\R^3$ with $\Phi(0)=0$,
\begin{equation}
\Phi_*X_1=\partial_{y_2}+\tilde A\,\partial_z,\qquad\Phi_*X_2=\partial_{y_1} .
\end{equation}
In particular, $\Phi$ is an isometry onto the structure with orthonormal frame $\partial_{y_1}$, $\partial_{y_2}+\tilde A\,\partial_z$, whose function ``$A_1$'' is $\tilde A_1(y)=-A_1(y_2,y_1)$.
\end{lemma}

\begin{proof}
The $1$-form $\omega\ceq\tilde A(x_2,x_1)\,\df x_1-A(x_1,x_2)\,\df x_2$ on $\R^2$ is closed, because
\begin{equation}
\partial_{x_2}\big[\tilde A(x_2,x_1)\big]=-A_1(x_1,x_2)=\partial_{x_1}\big[-A(x_1,x_2)\big].
\end{equation}
By the Poincar\'e lemma, $\omega=\df h$ with $h(x)\ceq\int_0^1\omega_{tx}(x)\,\df t$, which is a polynomial with $h(0)=0$. With $z=x_3+h$, we get
\begin{equation}
\Phi_*X_1=\partial_{y_2}+(\partial_1h)\,\partial_z=\partial_{y_2}+\tilde A\,\partial_z,\qquad\Phi_*X_2=\partial_{y_1}+(A+\partial_2h)\,\partial_z=\partial_{y_1}.
\end{equation}
The inverse of $\Phi$ is the polynomial map $(y,z)\mapsto(y_2,y_1,z-h(y_2,y_1))$.
\end{proof}

\subsection{Martinet distributions}

On $\R^3$ we consider the \emph{Martinet distribution} which has an orthonormal frame given by

\begin{equation}
    X_1\ceq\partial_1,\quad X_2\ceq \partial_2+x_1x_2\partial_3.
\end{equation}
We have $A\ceq x_1x_2$ and $A_1\ceq\partial_1A=x_2$.
The curve $\gamma(t)\ceq (t,0,0)$ is abnormal with covector $-\df x_3$. With respect to such a covector, its Legendre coefficient is $-\df x_3 ([[X_1,X_2] ,X_2])(t,0,0)=\partial_2 A_1(t,0,)= 1$.
Finally,
\begin{equation}
    \int_0^\eta A_1(\xi,y) \df y= \int_0^\eta y \df y= \frac{\eta^2}{2} \geq 0.
\end{equation}

\subsection{Revisiting the first examples of non-smooth geodesics.}

Let $a,b\in\N_{\ge1}$ with $b>a$, and set $P\ceq x_1^a-x_2^b$.
Consider the sub-Riemannian structure on $\R^3$ having as orthonormal frame the one in \eqref{eq:frame} with $A\ceq P^2$. This is the structure considered in \cite{RSS25,CJMRSSS25,S25}.
For this structure we have $A_1=2a\,x_1^{a-1}P$. We write $q\ceq\frac ba$.

We use Lemma~\ref{lem:swap} to change coordinates with
\begin{equation}
\label{eq:A1-tilde}
\tilde A(y)\ceq-\int_0^{y_1}A_1(y_2,\zeta)\,\df\zeta,\qquad\tilde A_1(y)=-A_1(y_2,y_1)=-2a\,y_2^{a-1}\big(y_2^a-y_1^b\big).
\end{equation}
The polynomial $\tilde A_1$ satisfies \ref{H1} with $d=(2a-1)q$.
Moreover,
\begin{align}
    \tilde A_1(1,\eta)&=-2a\,\eta^{a-1}(\eta^a-1)\\
    \tilde A_1(-1,\eta)&=-2a\,\eta^{a-1}(\eta^a-(-1)^{b}).
\end{align}
In particular $\sigma_0=\sgn(\partial_2 \tilde A_1(1,1)) =-1$ and for all $c_-\in\R$ we have
\begin{align}
\label{eq:ab-F}
\sgn(\partial_2 \tilde A_1(1,1))\int_0^{\eta} \tilde A_1(1,1+\tau)\df \tau &=\big((1+\eta)^a-1\big)^2\geq 0,\\
\sgn(\partial_2\tilde A_1(1,1))\int_0^{\eta} \tilde A_1(-1,c_-+\tau)\df \tau&=\big((c_-+\eta)^a-(-1)^b\big)^2-\big(c_-^a-(-1)^b\big)^2 .
\end{align}

The next proposition implies all the results in \cite{RSS25, CJMRSSS25,S25} and extends them, providing also an example of a geodesic that is not $C^2$ at an interior point, see Proposition \ref{prop:ab-two-sided}(i).

\begin{proposition}
\label{prop:ab-two-sided}
Let $b>a$ and set $q\ceq\frac ba$
Then the following curves $\gamma$ are locally length-minimizing
\begin{enumerate}[label=\textup{(\roman*)}]
\item $a=2$, $b\ge4$ even, and $\g_1(t)=(|t|^q,t,0)$ or $\g_2(t)=(t|t|^{q-1},t,0)$;
\item $a=2$, $b\ge5$ odd, and $\g_3$ is the horizontal lift through $0$ of the curve $t\mapsto(\max\{0,t\}^{\,q},t)$.
\item $a=1$, $b\ge2$, and $\g_4(t)=(t^b,t,0)$.
\end{enumerate}

If $a(b+2)>3b$, the curve $[0,1)\ni t\mapsto \gamma_5(t)\ceq (t^q,t,0)$ is not locally length-minimizing.

\end{proposition}

\begin{proof}
We use the coordinates $(y_1,y_2,y_3)$ of Lemma~\ref{lem:swap}. The projection $t\mapsto(\varphi(t),t)$ of the curves $\gamma_i$, for $i\in\{1,...,4\}$ become reparameterizations of the curve $\g$ of Section~\ref{sec:the-curve}, with $c=1$ and
\begin{equation}
\label{eq:valoric-}
c_-=\begin{cases}
    1,\quad &\text{if } i=1,\\
    -1,\quad &\text{if } i=2,\\
    0, \quad &\text{if } i=3,5,\\
    (-1)^b, \quad &\text{if } i=4.\\
\end{cases}
\end{equation}

By \eqref{eq:A1-tilde}, the curve $\gamma_i$ is abnormal for all $i\in \{1,...,4\}$.

Moreover,
\begin{equation}
    \partial_2 \tilde A_1(y)=-2a^2y_2^{2a-2}-2a(a-1)y_2^{a-2}(y_2^a-y_1^b),
\end{equation}
Thus, by Proposition \ref{lem:conto-c}, there exists $C>0$ such that
\begin{align}
 \frac{1}{C} t^{\frac{b(2a-2)}{a}} &\leq c_{\gamma_i}(t) \leq C t^{\frac{b(2a-2)}{a}},\quad \text{for } i\in\{1,2,3,5\}\\
 c_{\gamma_4}(t) &= \frac{2}{u_1}.
\end{align}
In particular, Assumption \ref{a:niceabnormal} is satisfied.

By \eqref{eq:C-coi-numeri}, condition \eqref{C} is satisfied if and only if $a(b+2)\leq 3b$.
In particular $\gamma_5$ is not length-minimizing by Theorem~\ref{thm:notmin}.

Instead, for $\gamma_i$ $i\in\{1,2,3,4\}$ condition \eqref{C} is satisfied. We check that thess curves satisfy Assumption \ref{a:C1isolata}, so that the proposition follows by Theorem~\ref{thm:mainB}.

Assumptions \ref{a:C1isolata}(i)(iii) are trivially satisfied by \eqref{eq:ab-F}.
Assumption \ref{a:C1isolata}(v) is satisfied since $\tilde A_1(0,1)=-2a\neq0$ and
being
$$\int_{-1}^{1}|\kappa(\xi)|^{\frac{d+q}{d}}\df\xi \leq C'\int_{(-1,1)}\xi^{\frac{2aq}{(2a-1)q} (q-2)} \df\xi <+\infty,$$
for some $C'>0$.

Finally, by \eqref{eq:ab-F} and \eqref{eq:valoric-}, we have
\begin{equation}
\sgn(\partial_2\tilde A_1(1,1))\int_0^{\eta} \tilde A_1(-1,c_-+\tau)\df \tau= \begin{cases}
    \eta^2(\eta+2)^2,\quad &\text{if } i=1,\\
    \eta^2(\eta-2)^2,\quad &\text{if } i=2,\\
    \eta^4+2\eta^2, \quad &\text{if } i=3,\\
    \eta^2, \quad &\text{if } i=4.\\
\end{cases}
\end{equation}
so that Assumptions \ref{a:C1isolata}(ii)(iv) are satisfied.

\vspace{2mm}

\end{proof}

\subsection{A non-$C^2$ geodesic in a Carnot group}
\label{sec:Carnot}

Let $n:=30$. Let $G:=(\R^n,\cdot)$ be the Carnot group with left-invariant orthonormal frame

\begin{eqnarray*}
    X_1(x)&:=&\partial_1, \quad \forall x\in \R^n\\ X_2(x)&:=&\partial_2+x_1\sum_{\substack{i,j\in \N\\
    i+j\leq 6} } x_1^ix_2^j\partial_{ij}, \quad \forall x\in \R^n
\end{eqnarray*}

\begin{remark}
\label{rem:right-invariant-one-forms}
Fix $i,j\in \N$ with $i+j\leq 6$. For all $l\in\{1,2\}$ we have that $[X_l,\partial_{ij}]=0$. Hence, since the Lie algebra generated by $ \{X_1,X_2\}$ contains all left-invariant vector-fields, we have that $[X,\partial_{ij}]=0$ for all left-invariant vector field $X$. As a consequence, since the flow of left-invariant vector fields is given by right-translations, see \cite[Corollary 4.2.7]{libro_Enrico}, the vector field $\partial_{ij}$ is right-invariant .
\end{remark}

There holds

\begin{equation}
    [X_1,X_2](x)= \sum_{\substack{i,j\in \N\\
    i+j\leq 6} }  (i+1)x_1^ix_2^j\partial_{ij}, \quad \forall x\in \R^n
\end{equation}


\begin{equation}
\label{eq:esempio-calcolo-triplo-bracket-2}
    [[X_1,X_2],X_2]= -\sum_{\substack{i,j\in \mathbb{N}\\ i+j\leq 6\\ j\geq1} }  j(i+1) x_1^i x_2^{j-1}\partial_{ij}, \quad \forall x\in \R^n.\RFm
\end{equation}

Let $\lambda$ be the one-form
\begin{equation*}
    \lambda:=\frac{4}{5}\df x_{41}-4\df x_{03}.
\end{equation*}

Since $\lambda$ is right-invariant, see Remark \ref{rem:right-invariant-one-forms}, we have,
\begin{align}
    \lambda\Ad_x [X_1,X_2]&\stackrel{}{=}&\lambda\df L_x[X_1,X_2]=\lambda [X_1,X_2](x)\\
    &=& -4x_2^3+ 4x_1^4x_2=-4x_2(x_2^2-x_1^4).\label{eq:calcolo-goh-esempio}
\end{align}
Let $\gamma:[-1,1]\to G$ be the lift of the curve $\sigma:[-1,1]\to \R^2$, $\sigma(t):=(t,t|t|)$ satisfying $\gamma(0)=0$.

\vspace{4mm}

By \eqref{eq:calcolo-goh-esempio} we have
\begin{equation}
\label{eq:gamma-di-goh-esempio}
\lambda\Ad_{\gamma(t)}V_2=\{0\}.
\end{equation}
Since $\lambda X_i(0)=0$ for $i\in \{1,2\}$ we have
\begin{equation*}
    \frac{\df}{\df t}\lambda\Ad_{\gamma(t)}X_i\stackrel{}{=}\lambda\Ad_{\gamma(t)}[u(t),X_i]=0,
\end{equation*}
 we have that
\begin{equation}
\label{eq:gamma-abnormal-esempio}
\lambda\Ad_{\gamma(t)}V_1=\{0\}.
\end{equation}
Hence $\gamma$ is a Goh abnormal curve with covector $\lambda$.

The polynomial in \eqref{eq:calcolo-goh-esempio} is the same as in \eqref{eq:A1-tilde}  with $a=2$ and $b=4$. The same computation as in Proposition \ref{prop:ab-two-sided} shows that $\lambda\Ad_x [X_1,X_2]$ satisfies Assumptions \ref{a:homogeneous}, \ref{a:niceabnormal} and \ref{a:C1isolata}.

\vspace{4mm}

We check \eqref{C-groups}. We have $k_\gamma(t)=-2(1+4t^2)^{-\frac32}$ for $t<0$ and $k_\gamma(t)=2(1+4t^2)^{-\frac32}$ for $t>0$. In particular, $|k_\gamma|\leq 2$.
By \eqref{eq:esempio-calcolo-triplo-bracket-2} and being $\lambda$ right-invariant,  
for all $t\in[-1,1]$, we have

\begin{eqnarray*}
c_\gamma^G(t)&=&    \lambda\Ad_{\gamma(t)}[[X_1,X_2],X_2]\\
&=&\lambda([[X_1,X_2],X_2](\gamma(t)))\\
    &=&12\sigma_2(t)^2-4\sigma_1(t)^4\\
    &=&8\sigma_2(t)^2+4(\sigma_2(t)^2-\sigma_1(t)^4)\\&=&
            8t^4\geq \frac{1}{2}t^4k_\gamma(t)^4.
\end{eqnarray*}
Consequently, the curve $\gamma$ is locally length-minimizing by Theorem \ref{thm:intro-metabelian}.

\appendix
\section{Minimality of non $C^1$-isolated curves}
\label{sec:appendix}

In this appendix we consider, as in Theorem~\ref{thm:one-arc-facile}, the arc $\g|_{[0,\rho]}$, whose degeneracy point $\g(0)$ is at the boundary. We show that, at the price of the quantitative conditions in Assumption~\ref{a:Splus} below, Assumption~\ref{a:C1isolata}(i) can be weakened: the end-point functional is allowed to take negative values, provided that this happens far from $\pi\g$, in a region that shorter competitors can reach only near the degeneracy point, and that the contribution of this region to the variation of the end-point is small with respect to the gain of length. In this case Proposition~\ref{prop:endpoint} cannot be applied, and we replace it with Proposition~\ref{prop:endpoint-ap} below, in which the sign condition~\eqref{eq:ipotesi-Omega} is required only on a subset $\Omega$ of $(x_-,x_+)$. The minimality result is Theorem~\ref{thm:one-arc-difficile}, and an example to which it applies is given in Section~\ref{ex:roberto}.

Recall that $\sigma_0\ceq\sgn(\partial_2A_1(1,c))$ and, as in the proofs of Propositions~\ref{prop:legendre-coeff-appare-in-aprim} and~\ref{prop:legendre-coeff-appare-in-aprim-nbh},
\begin{equation}
\label{eq:def-g-ap}
g(\xi,\eta)\ceq\Aprim{\xi}{\eta}=\sigma_0\int_0^{\eta}A_1\big(\xi,\varphi(\xi)+\zeta\big)\,\df\zeta, \qquad \xi,\eta\in\R.
\end{equation}
With this notation, Assumption~\ref{a:C1isolata}(i) reads $g(1,\eta)\geq0$ for all $\eta\in\R$, and, since $c>0$, Assumption~\ref{a:C1isolata}(iii) reads $g(1,\eta)>0$ for all $\eta>0$. For every $\xi\in\R$, the function $\eta\mapsto g(\xi,\eta)$ is a polynomial, with
\begin{equation}
\label{eq:derivatives-g-ap}
\partial_\eta g(\xi,\eta)=\sigma_0A_1^\varphi(\xi,\eta), \qquad \partial_\eta^2 g(\xi,\eta)=\sigma_0\,\partial_2A_1\big(\xi,\varphi(\xi)+\eta\big), \qquad \xi,\eta\in\R.
\end{equation}

\begin{proposition}[The end-point constraint for curves that are not $C^1$-isolated]
\label{prop:endpoint-ap}
There exist $\rho_1>0$ and $C_3\geq1$ such that for every $\rho\in(0,\rho_1)$, every competitor $\tilde u$ for $\g_\rho$ satisfying $\End(\tilde u)=\End(u)$, every Borel set $\Omega\subset(x_-,x_+)\setminus\{0\}$ satisfying
\begin{equation}
    \label{eq:ipotesi-Omega-ap}
    g(\xi,\eta) \geq 0, \quad \text{for all } \xi\in\Omega \text{ and } |\eta|\leq 2Z(\xi),
\end{equation}
and every $\epsilon\in(0,1]$, we have
\begin{equation}
\label{eq:endpoint-ap}
\begin{split}
    \int_{x_-}^{x_+}g\big(\xi,Y(\xi)\big)\,\df\xi\le{} &\epsilon \int_\Omega g\big(\xi,Y(\xi)\big)\,\df\xi+\frac{C_3}{\epsilon}\rho^{d-q}\beta^3
    \\
    & +\int_{(x_-,x_+)\setminus\Omega}V(\xi)\max_{\eta\in I_\xi }\big|A_1^\varphi(\xi,\eta)\big|\,\df\xi.
\end{split}
\end{equation}

\end{proposition}

\begin{proof}
Let $C_0$ be the constant given by Lemma~\ref{lem:cost} and let $\rho_1>0$ be defined by~\eqref{eq:rho1}. Set $C_2\ceq C_A\big(3+(3^qc_*+2C_0)^{1/q}\big)^{d-q}$, where $C_A$ is the constant from Remark~\ref{lem:g}, and
\begin{equation}
    \label{eq:def-C3-ap}
    C_\chi\ceq\max\Big\{3C_2 , C_A\big(1+(3+c_*)^{\frac1q}\big)^dC_0^{\frac{d-q}q}\Big\}, \qquad C_3\ceq\max\{ 28C_2+4C_\chi \, , \,1 \}.
\end{equation}
Fix $\rho\in(0,\rho_1)$, a competitor $\tilde u$ for $\g_\rho$ such that $\End(\tilde u)=\End(u)$, a Borel set $\Omega\subset(x_-,x_+)\setminus\{0\}$ satisfying~\eqref{eq:ipotesi-Omega-ap}, and $\epsilon\in(0,1]$. As in the proof of Proposition~\ref{prop:endpoint}, Lemma~\ref{lem:cost} applies and~\eqref{eq:stime-D} holds.

By Proposition~\ref{lem:variations}(ii) and $\End(\tilde u)=\End(u)$, we have $\mathcal J[A_1^\varphi]=0$, hence $\mathcal J[\sigma_0A_1^\varphi]=0$. We apply Lemma~\ref{lem:slicing} to the function $a=\sigma_0A_1^\varphi$, for which $\mathcal A(\xi,\eta)=g(\xi,\eta)$. Thus there exists $E\in L^1(-3\rho,3\rho)$ such that
\begin{equation}
\label{eq:endpoint-E-ap}
\int_{x_-}^{x_+}g\big(\xi,Y(\xi)\big)\,\df\xi=-\int_{-3\rho}^{3\rho}E(\xi)\df\xi\le\int_{-3\rho}^{3\rho}|E(\xi)|\df\xi
\end{equation}
and
\begin{equation}
    \label{eq:endpoint-boundE-ap}
|E(\xi)|\le V(\xi)\max_{\eta\in I_\xi }\big|\sigma_0A_1^\varphi(\xi,\eta)\big|\leq V(\xi)\max_{\eta\in I_\xi }\big|A_1^\varphi(\xi,\eta)\big|, \quad \xi\in[-3\rho,3\rho].
\end{equation}

The rest of the proof consists in bounding $\int_{-3\rho}^{3\rho}|E(\xi)|\df\xi$ from above. We extend $E$ by $0$ outside $[-3\rho,3\rho]$; then~\eqref{eq:endpoint-boundE-ap} holds for all $\xi\in\R$, because $V(\xi)=0$ for $\xi\notin\w_1([0,\ell])$ and $\w_1([0,\ell])\subset[-3\rho,3\rho]$ (recall that $|x_-|\leq\rho$, $|\dot\w_1|\leq1$ and $\ell\leq L_0\leq2\rho$). By Lemma~\ref{lem:cost}(i) and~\eqref{eq:endpoint-boundE-ap}, we have $E(\xi)=0$ for all $\xi\in\R\setminus[x_--\beta,x_++\beta]$. Thus, we split
\begin{equation}
\label{eq:splitting-int-E-ap}
\begin{split}
    \int_{-3\rho}^{3\rho}|E(\xi)|\df\xi=\int_{\R}|E(\xi)|\df\xi={}& \int_{x_- - \beta}^{x_-}|E(\xi)|\df\xi + \int_{\Omega}|E(\xi)|\df\xi
    \\
    &+ \int_{(x_-,x_+)\setminus\Omega}|E(\xi)|\df\xi+ \int_{x_+}^{x_+ + \beta}|E(\xi)|\df\xi,
\end{split}
\end{equation}
and we estimate $|E(\xi)|$ separately in the four cases. As in the proof of Proposition~\ref{prop:endpoint}, we set
\begin{equation}
    M_\rho\ceq \max\{|\partial_2 A_1^\varphi(\xi,\eta)| \mid |\xi|\leq 3\rho, \, |\eta|\leq 2C_0\rho^q\},
\end{equation}
we recall that $M_\rho>0$ and that $M_\rho\le C_2\rho^{d-q}$ by~\eqref{eq:bound-M-rho1}, and we recall that $I_\xi \subset[-C_0\rho^q,C_0\rho^q]$ for all $\xi\in\R$, by Lemma~\ref{lem:cost}(iii). We use the short notation $Y,V,Z=Y(\xi),V(\xi),Z(\xi)$ (see Definition~\ref{def:Lambda}).

Assume first that $\xi\in[x_+,x_++\beta]$ or $\xi\in[x_--\beta,x_-]$. The estimates of $|E(\xi)|$ obtained in the proof of Proposition~\ref{prop:endpoint} for these values of $\xi$ do not use the assumption~\eqref{eq:ipotesi-Omega}: they are based on Lemma~\ref{lem:cost}(iv), on the Goh conditions $A_1^\varphi(\xi,0)=0$ (for $\xi>0$, and also for $\xi<0$ if $\I_\rho=[-\rho,\rho]$), and, if $\I_\rho=[0,\rho]$, on the bound~\eqref{eq:lem:g:item-iii}. Therefore, by~\eqref{eq:stima-E-secondocaso} and~\eqref{eq:stima-E-terzocaso}, we have
\begin{equation}
    \label{eq:stima-E-fuori-ap}
    |E(\xi)|\le3M_\rho\beta V, \quad \xi\in[x_+,x_++\beta], \qquad\quad |E(\xi)|\leq \chi V, \quad \xi\in[x_--\beta,x_-],
\end{equation}
where $\chi$ is the quantity defined in the proof of Proposition~\ref{prop:endpoint}, which satisfies, by~\eqref{eq:stima-chi},
\begin{equation}
\label{eq:stima-chi-ap}
    \chi\leq C_\chi\,\rho^{d-q}\beta.
\end{equation}

Assume now that $\xi\in\Omega$. If $V=0$, then $E(\xi)=0$ by~\eqref{eq:endpoint-boundE-ap}. Otherwise, let $J\ceq [-2Z,2Z]\subset[-2C_0\rho^q,2C_0\rho^q]$. By~\eqref{eq:derivatives-g-ap}, we have
\begin{equation}
    \label{eq:second-derivative-ap}
    |\partial^2_\eta g(\xi,\eta)|\leq|\partial_2 A_1^\varphi(\xi,\eta)|\leq M_\rho, \quad \text{for } \eta\in J,
\end{equation}
and, by~\eqref{eq:ipotesi-Omega-ap}, $g(\xi,\cdot)\ge0$ on $J$. Moreover, $\partial_\eta g(\xi,0)=\sigma_0A_1(\xi,\varphi(\xi))=0$ by Goh conditions (recall that $\xi\neq0$, and that if $\xi<0$, then $x_-<0$, so that $\I_\rho=[-\rho,\rho]$ and $\g_\rho$ is abnormal, see Section~\ref{sec:the-curve}). Since $|Y|\leq Z$, by~\eqref{eq:second-derivative-ap} and the mean value theorem we have $|\partial_\eta g(\xi,Y)|\leq M_\rho|Y|$, so that
\begin{equation}
    \left[Y-\frac{|\partial_\eta g(\xi,Y)|}{M_\rho},Y+\frac{|\partial_\eta g(\xi,Y)|}{M_\rho}\right] \subset [Y-|Y|,Y+|Y|]\subset J.
\end{equation}
Applying Lemma~\ref{lem:glaeser} to the function $g(\xi,\cdot)$ on $J$, with $M=M_\rho$ and at the point $Y$, we get $|\partial_\eta g(\xi,Y)|\leq (2M_\rho g(\xi,Y))^{\frac12}$. For $\eta\in I_\xi \subset J$, we have $|\eta-Y|\le V$, so that
\begin{equation}
|\partial_\eta g(\xi,\eta)|\le|\partial_\eta g(\xi,Y)|+M_\rho|\eta-Y|\le(2M_\rho g(\xi,Y))^{\frac12}+M_\rho V .
\end{equation}
Since $|\partial_\eta g(\xi,\cdot)|=|\sigma_0A_1^\varphi(\xi,\cdot)|$ by~\eqref{eq:derivatives-g-ap}, the first inequality in~\eqref{eq:endpoint-boundE-ap}, together with Young's inequality $xy\leq\epsilon x^2+\frac1{4\epsilon}y^2$ for $x,y\geq0$, gives
\begin{align}
|E(\xi)|&\le (2M_\rho V^2)^{\frac12} g(\xi,Y)^{\frac12}+M_\rho V^2
\\
&\le \epsilon g(\xi,Y)+\frac1{2\epsilon}M_\rho V^2+M_\rho V^2
\\
&\le \epsilon g(\xi,Y)+\frac2\epsilon M_\rho V^2,
\quad \xi\in\Omega,
\label{eq:stima-E-Omega-ap}
\end{align}
where in the last inequality we used $\epsilon\leq1$.

Finally, if $\xi\in(x_-,x_+)\setminus\Omega$, we use directly the bound~\eqref{eq:endpoint-boundE-ap}.

We now combine~\eqref{eq:splitting-int-E-ap}, \eqref{eq:stima-E-fuori-ap}, \eqref{eq:stima-E-Omega-ap}, and~\eqref{eq:endpoint-boundE-ap}. We obtain
\begin{align}
    \int_{-3\rho}^{3\rho}|E(\xi)|\df\xi \leq{} &\chi\int_{x_- - \beta}^{x_-}V\df\xi + \int_{\Omega}\Big(\epsilon g(\xi,Y)+\frac2\epsilon M_\rho V^2\Big)\df\xi
    \\
    &+\int_{(x_-,x_+)\setminus\Omega}V(\xi)\max_{\eta\in I_\xi }\big|A_1^\varphi(\xi,\eta)\big|\df\xi + 3M_\rho\beta\int_{x_+}^{x_+ + \beta}V\df\xi
    \\
    \leq{} & \epsilon\int_\Omega g(\xi,Y)\df\xi + 4\chi\beta^2 + \Big(\frac{16}\epsilon+12\Big)M_\rho\beta^3
    \\
    &+\int_{(x_-,x_+)\setminus\Omega}V(\xi)\max_{\eta\in I_\xi }\big|A_1^\varphi(\xi,\eta)\big|\df\xi,
    \label{eq:pluto-ap}
\end{align}
where in the last inequality we used $\int_\R V\df\xi\leq 4\beta^2$ and $\int_\R V^2\df\xi\leq 8 \beta^3$ provided by Lemma~\ref{lem:cost}(ii). By $M_\rho\le C_2\rho^{d-q}$, \eqref{eq:stima-chi-ap}, $\epsilon\leq1$ and the definition of $C_3$ in~\eqref{eq:def-C3-ap}, we have
\begin{equation}
    4\chi\beta^2 + \Big(\frac{16}\epsilon+12\Big)M_\rho\beta^3\leq \frac{4C_\chi+28C_2}\epsilon\,\rho^{d-q}\beta^3\leq \frac{C_3}\epsilon\,\rho^{d-q}\beta^3.
\end{equation}
Combining the latter inequality with~\eqref{eq:endpoint-E-ap} and~\eqref{eq:pluto-ap}, we get~\eqref{eq:endpoint-ap}.
\end{proof}

\begin{remark}
\label{rem:endpoint-ap}
Proposition~\ref{prop:endpoint-ap} contains Proposition~\ref{prop:endpoint}, up to the value of the constant. Indeed, under the assumption~\eqref{eq:ipotesi-Omega} of Proposition~\ref{prop:endpoint}, the set $\Omega\ceq(x_-,x_+)\setminus\{0\}$ satisfies~\eqref{eq:ipotesi-Omega-ap}, the last term in~\eqref{eq:endpoint-ap} vanishes, and~\eqref{eq:endpoint-ap} with $\epsilon=\frac12$ gives~\eqref{eq:endpoint-senza-nome} with $C_3$ replaced by $4C_3$.

The point of Proposition~\ref{prop:endpoint-ap} is that the sign condition~\eqref{eq:ipotesi-Omega-ap} is required only on $\Omega$. In the proof of Theorem~\ref{thm:one-arc-difficile}, $\Omega$ is the set of points $\xi$ far enough from the degeneracy point (with respect to $\beta$), where~\eqref{eq:ipotesi-Omega-ap} follows from the fact that the competitor is shorter than $\g_\rho$, via Lemma~\ref{lem:cost}(v); the last term in~\eqref{eq:endpoint-ap} is then estimated directly, since $(x_-,x_+)\setminus\Omega$ is a small neighborhood of the degeneracy point, see~\eqref{eq:terzo-ap}.
\end{remark}

We now introduce the assumption that replaces Assumptions~\ref{a:C1isolata}(i)(iii) in Theorem~\ref{thm:one-arc-facile}.

{
\addtocounter{theorem}{-1}
\renewcommand{\thetheorem}{S$_+$}
\begin{asmpt}[Positivity of the end-point functional near the curve]
    \label{a:Splus}
    We assume that there exist $\eta_0>0$, $p>0$, and $M_g>0$ such that
    \begin{itemize}
        \item[(i)] $d>3q-3$;
        \item[(ii)] $g(1,\eta)>0$, for all $\eta\in[-\eta_0,+\infty)\setminus\{0\}$;
        \item[(iii)] $d+q(1-p)>-1$ and $g(1,\eta)\geq -M_g|\eta|^p$, for all $\eta<-\eta_0$;
        \item[(iv)] denoting $m\ceq \inf\{\eta^{-2}g(1,\eta)\mid \eta>0\}$, $\vartheta\ceq d-3q+3$, and $e\ceq d+q(1-p)+\frac p2+1$, there holds
        \begin{equation}
        \label{eq:def-Upsilon-star}
            \Upsilon_*\ceq\frac{4\varphi''(1)}{(2q-1)\,\eta_0}+2\varphi''(1)\Big(\frac{M_g}{m\,\vartheta\, e}\Big)^{\frac12}\eta_0^{\frac p2-2}<1.
        \end{equation}
    \end{itemize}
\end{asmpt}
}

The quantities in~\eqref{eq:def-Upsilon-star} are well defined and positive: $0<m<+\infty$ by Lemma~\ref{lem:g-ap}(ii) below, $\vartheta>0$ by Assumption~\ref{a:Splus}(i), and $e=\big(d+q(1-p)+1\big)+\frac p2>\frac p2>0$ by Assumption~\ref{a:Splus}(iii).

\begin{remark}
\label{rem:Splus}
By Lemma~\ref{lem:g-ap}(i) below, $g(\xi,\eta)=\xi^{d+q}g(1,\xi^{-q}\eta)$ for $\xi>0$. Hence Assumption~\ref{a:Splus}(ii) means that $g(\xi,\eta)\geq0$ in the region $\{(\xi,\eta)\mid \xi>0,\ |\eta|\leq\eta_0\xi^q\}$, while Assumption~\ref{a:Splus}(iii) bounds from below the negative part of $g$ in the complementary region. In the proof of Theorem~\ref{thm:one-arc-difficile}, the gain of length is split at $\xi_0=(\mu\beta)^{\frac1{2q-1}}$, for a suitable $\mu>2\eta_0^{-2}$, and Lemma~\ref{lem:cost}(v) shows that $|Y(\xi)|\leq\eta_0\xi^q$ for all $\xi>\xi_0$, see~\eqref{eq:sign-ap}: the values $Y(\xi)$ of a competitor can reach the region where $g$ is negative only for $\xi\leq\xi_0$. Heuristically, the two terms in $\Upsilon_*$ are the coefficients of $\beta$, in the limit $\rho\to0$ and for $\mu\to 2\eta_0^{-2}$, in the estimates of the gain of length in $(0,\xi_0)$ and in $(\xi_0,x_+)$: the first one comes from Lemma~\ref{lem:near-degpoint-ap}(i), and only uses that the competitor is shorter than $\g_\rho$; the second one comes from the end-point constraint, which forces the variation of the end-point in $(\xi_0,x_+)$, controlled from below by Lemma~\ref{lem:g-ap}(ii), to compensate the negative part of $g$ in $(0,\xi_0)$, estimated in Lemma~\ref{lem:near-degpoint-ap}(ii).

Assumption~\ref{a:Splus}(ii) implies Assumption~\ref{a:C1isolata}(iii), but Assumption~\ref{a:Splus} does not imply Assumption~\ref{a:C1isolata}(i), see Section~\ref{ex:roberto}. Conversely, if $g(1,\eta)>0$ for all $\eta\neq0$ (which is stronger than Assumptions~\ref{a:C1isolata}(i)(iii)), then Assumption~\ref{a:Splus}(ii)(iii) holds for every $\eta_0>0$, $M_g>0$, and $p\in\big(0,\frac{d+q+1}q\big)$, and~\eqref{eq:def-Upsilon-star} holds if $\eta_0$ is large enough and $M_g$ is small enough; thus, if moreover $d>3q-3$, Assumption~\ref{a:Splus} holds. On the contrary, if $g(1,\eta_*)=0$ for some $\eta_*<0$, which is allowed by Assumption~\ref{a:C1isolata}(i), then Assumption~\ref{a:Splus}(ii) forces $\eta_0<|\eta_*|$, and~\eqref{eq:def-Upsilon-star} may fail. Hence Theorem~\ref{thm:one-arc-difficile} extends Theorem~\ref{thm:one-arc-facile} to curves for which $g(1,\cdot)$ takes negative values, but it does not contain it.
\end{remark}

In the next lemma we collect the properties of the function $g$ that follow from the $q$-homogeneity of $A_1$ and from Assumption~\ref{a:Splus}.

\begin{lemma}
\label{lem:g-ap}
Assume that $\g|_{[0,+\infty)}$ is abnormal and that Assumption~\ref{a:homogeneous} holds. Then
\begin{enumerate}[label=\textup{(\roman*)}]
\item for all $\xi>0$ and $\eta\in\R$, we have $g(\xi,\eta)=\xi^{d+q}g(1,\xi^{-q}\eta)$.
\end{enumerate}
Assume moreover that Assumption~\ref{a:Splus}(ii) holds. Then
\begin{enumerate}[label=\textup{(\roman*)}, resume]
\item $\partial_2A_1(1,c)\neq0$, $0<m<+\infty$, and $g(\xi,\eta)\geq m\,\xi^{d-q}\eta^2$ for all $\xi>0$ and $\eta>0$;
\item $g(\xi,\eta)\geq0$ for all $\xi>0$ and $\eta\in\R$ with $|\eta|\leq \eta_0\xi^q$.
\end{enumerate}
Assume moreover that Assumption~\ref{a:Splus}(iii) holds. Then
\begin{enumerate}[label=\textup{(\roman*)}, resume]
\item $g(\xi,\eta)\geq -M_g\,\xi^{d+q(1-p)}|\eta|^p$ for all $\xi>0$ and $\eta\in\R$.
\end{enumerate}
\end{lemma}

\begin{proof}
(i) Fix $\xi>0$ and $\eta\in\R$. Since $\varphi(\xi)=c\xi^q$, by Assumption~\ref{a:homogeneous} with $t=\xi$ we have, for all $\zeta\in\R$,
\begin{equation}
A_1\big(\xi,\varphi(\xi)+\zeta\big)=A_1\big(\xi,\xi^q(c+\xi^{-q}\zeta)\big)=\xi^dA_1\big(1,c+\xi^{-q}\zeta\big).
\end{equation}
With the change of variables $\zeta=\xi^q\tau$, we get
\begin{align}
g(\xi,\eta)&=\sigma_0\,\xi^{d}\int_0^{\eta}A_1\big(1,c+\xi^{-q}\zeta\big)\df\zeta
\\
&=\sigma_0\,\xi^{d+q}\int_0^{\xi^{-q}\eta}A_1(1,c+\tau)\df\tau=\xi^{d+q}g(1,\xi^{-q}\eta).
\end{align}

(ii) If $\partial_2A_1(1,c)=0$, then $\sigma_0=0$ and $g\equiv0$, which contradicts Assumption~\ref{a:Splus}(ii). Hence $\sigma_0\in\{-1,1\}$ and $\sigma_0\partial_2A_1(1,c)=|\partial_2A_1(1,c)|>0$. Denote $G(\eta)\ceq g(1,\eta)$. The function $G$ is a polynomial and, by~\eqref{eq:derivatives-g-ap} and since $\g|_{[0,+\infty)}$ is abnormal, we have
\begin{equation}
    G(0)=0, \qquad G'(0)=\sigma_0A_1(1,c)=0, \qquad G''(0)=|\partial_2A_1(1,c)|>0.
\end{equation}
In particular, $\deg G\geq2$ and $\eta^{-2}G(\eta)\to\frac12 G''(0)>0$ as $\eta\to0^+$. Moreover, since $G>0$ on $(0,+\infty)$ by Assumption~\ref{a:Splus}(ii), the leading coefficient $a_G$ of $G$ is positive, and, as $\eta\to+\infty$, $\eta^{-2}G(\eta)$ tends to $a_G$ if $\deg G=2$ and to $+\infty$ if $\deg G>2$. Therefore the function $\eta\mapsto\eta^{-2}G(\eta)$, which is continuous and positive on $(0,+\infty)$, has positive (possibly infinite) limits at $0$ and at $+\infty$, and its infimum $m$ is positive. Also, $m\leq G(1)<+\infty$. Finally, by (i), for $\xi>0$ and $\eta>0$ we have
\begin{equation}
g(\xi,\eta)=\xi^{d+q}G(\xi^{-q}\eta)\geq m\,\xi^{d+q}\big(\xi^{-q}\eta\big)^2=m\,\xi^{d-q}\eta^2.
\end{equation}

(iii) If $|\eta|\leq\eta_0\xi^q$, then $\xi^{-q}\eta\in[-\eta_0,\eta_0]$, so that $G(\xi^{-q}\eta)\geq0$ by Assumption~\ref{a:Splus}(ii) and $G(0)=0$. The claim follows from (i).

(iv) By Assumption~\ref{a:Splus}(iii), we have $G(z)\geq-M_g|z|^p$ for $z<-\eta_0$, while, by Assumption~\ref{a:Splus}(ii) and $G(0)=0$, we have $G(z)\geq0\geq-M_g|z|^p$ for $z\geq-\eta_0$. Hence, by (i), for $\xi>0$ and $\eta\in\R$,
\begin{equation}
g(\xi,\eta)=\xi^{d+q}G(\xi^{-q}\eta)\geq-M_g\,\xi^{d+q}\,\xi^{-qp}|\eta|^p=-M_g\,\xi^{d+q(1-p)}|\eta|^p.
\end{equation}
\end{proof}

When the degeneracy point is at the boundary, the transverse displacement of a competitor near the degeneracy point is controlled by $\beta$ only, by Lemma~\ref{lem:cost}(v). In the next lemma we use this fact, as in Lemma~\ref{lem:length-near-degpoint-1branch}, to estimate the gain of length and the negative part of $g$ near the degeneracy point. Unlike in Lemma~\ref{lem:length-near-degpoint-1branch}, here we keep track of the constants: the value $\Phi_1(0)$ below gives the first term of $\Upsilon_*$, and the value $\Phi_2(0)$ enters the second one. For $s\geq0$, we define
\begin{equation}
\label{eq:def-Phi-ap}
\Phi_1(s)\ceq\int_0^1t^{q-2}(t+2s)^{\frac12}\df t,\qquad \Phi_2(s)\ceq\int_0^1t^{d+q(1-p)}(t+2s)^{\frac p2}\df t,
\end{equation}
where $p>0$ is such that $d+q(1-p)>-1$ (in Lemma~\ref{lem:near-degpoint-ap}(ii) and in Theorem~\ref{thm:one-arc-difficile}, $p$ is given by Assumption~\ref{a:Splus}). Since $q-2>-1$ and $d+q(1-p)>-1$, for every $S>0$ the integrands are dominated on $[0,S]\times(0,1]$ by $(1+2S)^{\frac12}t^{q-2}$ and $(1+2S)^{\frac p2}t^{d+q(1-p)}$, respectively, which are integrable on $(0,1)$. Hence $\Phi_1$ and $\Phi_2$ are finite, continuous and nondecreasing on $[0,+\infty)$, and
\begin{equation}
\label{eq:Phi-zero-ap}
\Phi_1(0)=\int_0^1t^{q-\frac32}\df t=\frac{2}{2q-1},\qquad \Phi_2(0)=\int_0^1t^{d+q(1-p)+\frac p2}\df t=\frac1e,
\end{equation}
where $e=d+q(1-p)+\frac p2+1>0$, as in Assumption~\ref{a:Splus}(iv).

\begin{lemma}[Estimates near the degeneracy point]
\label{lem:near-degpoint-ap}
Assume $t_-=0$. Let $\rho_0>0$ be given by Lemma~\ref{lem:cost}. Then, for every $\rho\in(0,\rho_0)$, every competitor $\tilde u$ for $\g_\rho$, and every $\xi_0>0$, we have
\begin{enumerate}[label=\textup{(\roman*)}]
\item $\displaystyle \int_{(0,\xi_0)\cap(0,x_+)}\kappa(\xi)|Y(\xi)|\df\xi\leq \sqrt2\,\varphi''(1)\,h(\rho)^{\frac12}\,\Phi_1(\xi_0^{-1}\beta)\,\xi_0^{q-\frac12}\beta^{\frac12}$;
\item if Assumptions~\ref{a:homogeneous} and~\ref{a:Splus}(ii)(iii) hold, then
\begin{equation}
\int_{(0,\xi_0)\cap(0,x_+)}\max\{-g(\xi,Y(\xi)),0\}\df\xi\leq (2h(\rho))^{\frac p2}M_g\,\Phi_2(\xi_0^{-1}\beta)\,\xi_0^{e}\beta^{\frac p2},
\end{equation}
\end{enumerate}
where $h(\rho)=\frac{(1+\theta)^3}{1-\theta}$ is as in Lemma~\ref{lem:cost}(v), and $\Phi_1,\Phi_2$ are defined in~\eqref{eq:def-Phi-ap}.
\end{lemma}

\begin{proof}
Fix $\rho\in(0,\rho_0)$, a competitor $\tilde u$ for $\g_\rho$, and $\xi_0>0$. Let $\xi\in(0,\xi_0)\cap(0,x_+)$. By Lemma~\ref{lem:cost}(v) with $\tau=\tau^-(\xi)$ (recall that $Y(\xi)=\ww_2(\tau^-(\xi))$), we have
\begin{equation}
\label{eq:Y-near-ap}
|Y(\xi)|\leq \big(2h(\rho)(\xi+2\beta)\beta\big)^{\frac12}.
\end{equation}

(i) By~\eqref{eq:kappapiccolo}, for $\xi>0$ we have $0<\kappa(\xi)\leq\varphi''(\xi)=\varphi''(1)\xi^{q-2}$. Thus, by~\eqref{eq:Y-near-ap},
\begin{equation}
\int_{(0,\xi_0)\cap(0,x_+)}\kappa(\xi)|Y(\xi)|\df\xi\leq\varphi''(1)(2h(\rho)\beta)^{\frac12}\int_0^{\xi_0}\xi^{q-2}(\xi+2\beta)^{\frac12}\df\xi.
\end{equation}
With the change of variables $\xi=\xi_0t$, the last integral is equal to $\xi_0^{q-\frac12}\Phi_1(\xi_0^{-1}\beta)$, and (i) follows.

(ii) By Lemma~\ref{lem:g-ap}(iv) and~\eqref{eq:Y-near-ap}, we have
\begin{align}
\max\{-g(\xi,Y(\xi)),0\}&\leq M_g\,\xi^{d+q(1-p)}|Y(\xi)|^p
\\
&\leq M_g(2h(\rho)\beta)^{\frac p2}\xi^{d+q(1-p)}(\xi+2\beta)^{\frac p2}.
\end{align}
Integrating over $(0,\xi_0)\cap(0,x_+)\subset(0,\xi_0)$ and using the change of variables $\xi=\xi_0 t$ in the last integral, we get
\begin{equation}
\begin{split}
&\int_{(0,\xi_0)\cap(0,x_+)}\max\{-g(\xi,Y(\xi)),0\}\df\xi
\\
&\qquad\leq M_g(2h(\rho)\beta)^{\frac p2}\int_0^{\xi_0}\xi^{d+q(1-p)}(\xi+2\beta)^{\frac p2}\df\xi
\\
&\qquad=M_g(2h(\rho)\beta)^{\frac p2}\,\xi_0^{d+q(1-p)+\frac p2+1}\,\Phi_2(\xi_0^{-1}\beta),
\end{split}
\end{equation}
which is (ii), since $d+q(1-p)+\frac p2+1=e$.
\end{proof}

We are now ready to state and prove the minimality result of this appendix. As in Lemma~\ref{lem:length-near-degpoint-1branch} and Theorem~\ref{thm:one-arc-facile}, we use the objects of Section~\ref{sec:variations} with $\I_\rho=[0,\rho]$, so that $t_-=x_-=0$, $t_+=L_0=\rho$, and $\g_\rho=\g|_{[0,\rho]}$. If also $A_1(-1,c_-)=0$, so that $\I=\R$, this means that we apply Section~\ref{sec:variations} with $\I$ replaced by $[0,+\infty)$, see Remark~\ref{rem:dico}: the definitions and the results of Section~\ref{sec:variations} used below do not use the abnormality of $\g|_{(-\infty,0]}$, and in the proof of Proposition~\ref{prop:endpoint-ap} with $\I_\rho=[0,\rho]$ the Goh condition is used only at points $\xi>0$.

\begin{theorem}[Minimality of curves that are not $C^1$-isolated]
    \label{thm:one-arc-difficile}
    Assume that $\g|_{[0,+\infty)}$ is abnormal. Assume that Assumptions~\ref{a:homogeneous} and~\ref{a:Splus} hold, and that $d-q\leq 4q-4$, i.e., condition~\eqref{C} holds (see~\eqref{eq:C-coi-numeri}). Then there is $\rho>0$ such that $\gamma|_{[0,\rho]}$ is the unique length-minimizing curve between $\gamma(0)$ and $\gamma(\rho)$, up to reparameterization.
\end{theorem}

Assumption~\ref{a:niceabnormal} is not needed in Theorem~\ref{thm:one-arc-difficile}: by Lemma~\ref{lem:g-ap}(ii), Assumption~\ref{a:Splus}(ii) implies $\partial_2A_1(1,c)\neq0$, so that, by Proposition~\ref{lem:conto-c} and the $q$-homogeneity of $\partial_2A_1$, the Legendre coefficient $c_\g(t)$ does not vanish for $t>0$; hence, up to replacing $\lambda$ with $-\lambda$ (which changes the sign of $c_\g$), Assumption~\ref{a:niceabnormal} holds on $[0,+\infty)$.

\begin{proof}[Proof of Theorem~\ref{thm:one-arc-difficile}]
Let $C_0$ be as in Lemma~\ref{lem:cost}. For $\rho>0$, let $\theta=\theta_\rho$ be defined in~\eqref{eq:def-theta}, and let $h(\rho)=\frac{(1+\theta)^3}{1-\theta}$ be as in Lemma~\ref{lem:cost}(v); note that $\theta_\rho\to0$ and $h(\rho)\to1$ as $\rho\to0$. Let $\rho_1>0$ and $C_3\geq1$ be given by Proposition~\ref{prop:endpoint-ap}, and let $C_A$ be the constant from Remark~\ref{lem:g}. Let $\eta_0,p,M_g,m,\vartheta,e$ be as in Assumption~\ref{a:Splus}, and let $\Phi_1,\Phi_2$ be defined in~\eqref{eq:def-Phi-ap}. Set $C_4\ceq C_A\big(1+(c+4)^{\frac1q}\big)^d$.

For $\mu>0$ and $\epsilon\in[0,1)$, we define
\begin{equation}
\label{eq:def-Upsilon-ap}
\Upsilon(\mu,\epsilon)\ceq \frac{2\sqrt2\,\varphi''(1)}{2q-1}\,\mu^{\frac12}+2^{\frac p4}\varphi''(1)\Big(\frac{M_g}{m\,\vartheta\, e}\Big)^{\frac12}(1-\epsilon)^{-\frac12}\mu^{\frac{4-p}4}.
\end{equation}
A direct computation shows that $\Upsilon(2\eta_0^{-2},0)=\Upsilon_*$, see~\eqref{eq:def-Upsilon-star}. Since $\Upsilon_*<1$ by Assumption~\ref{a:Splus}(iv) and $\Upsilon$ is continuous, we fix $\mu>2\eta_0^{-2}$ and $\epsilon\in(0,1)$ such that $\Upsilon(\mu,\epsilon)<1$. Set
\begin{equation}
\mu_1\ceq\max\{1,\mu,64\eta_0^{-2}\}, \qquad \nu_\rho\ceq (\mu^{-1}C_0^{2q-2})^{\frac{1}{2q-1}}\rho^{2q-2},
\end{equation}
and, for $\rho>0$,
\begin{equation}
\label{eq:def-Upsilon-i-ap}
\begin{aligned}
    \Upsilon_1(\rho)\ceq{} &\sqrt2\,\varphi''(1)\,h(\rho)^{\frac12}\,\Phi_1(\nu_\rho)\,\mu^{\frac12},
    \\
    \Upsilon_2(\rho)\ceq{} &(2h(\rho))^{\frac p4}\varphi''(1)\Big(\frac{M_g\,\Phi_2(\nu_\rho)}{m\,\vartheta\,(1-\epsilon)}\Big)^{\frac12}\mu^{\frac{4-p}4},
    \\
    \Upsilon_3(\rho)\ceq{} &\frac{\varphi''(1)\,\mu^{-\frac{\vartheta}{4q-2}}}{(m\,\vartheta\,(1-\epsilon))^{\frac12}}\Big(\Big(\frac{C_3}{\epsilon}\Big)^{\frac12}C_0^{\frac{5q-4-d}{4q-2}}\rho^{2q-2}+2C_4^{\frac12}\mu_1^{\frac{d}{4q-2}}C_0^{\frac{3q-3}{4q-2}}\rho^{\frac{3q-3}2}\Big).
\end{aligned}
\end{equation}
Here we used that $5q-4-d\geq0$, since $d-q\leq4q-4$. The functions $\rho\mapsto\theta_\rho,h(\rho),\nu_\rho,\Upsilon_1(\rho),\Upsilon_2(\rho),\Upsilon_3(\rho)$ are continuous and nondecreasing on $(0,\rho_1)$ (where $\theta_\rho\leq\frac1{12}$), because $\Phi_1$ and $\Phi_2$ are nondecreasing and $2q-2>0$, $3q-3>0$. Moreover, as $\rho\to0$, we have $\nu_\rho\to0$, so that, by~\eqref{eq:Phi-zero-ap}, $\Upsilon_1(\rho)+\Upsilon_2(\rho)+\Upsilon_3(\rho)\to\Upsilon(\mu,\epsilon)$, and $2h(\rho)(1+2\nu_\rho)\to2$. Since $\Upsilon(\mu,\epsilon)<1$ and $\mu\eta_0^2>2$, the number
\begin{equation}
    \label{eq:rho2-ap}
    \begin{split}
    \rho_2\ceq \sup\Big\{\rho\in(0,\rho_1) \ \Big| \ &\Upsilon_1(\rho)+\Upsilon_2(\rho)+\Upsilon_3(\rho)+4\theta_\rho<1
    \\
    &\text{and } \ 2h(\rho)(1+2\nu_\rho)\leq\mu\eta_0^2\Big\}
    \end{split}
\end{equation}
is positive and, by monotonicity, every $\rho\in(0,\rho_2)$ satisfies the two inequalities in~\eqref{eq:rho2-ap}. Fix $\rho\in(0,\rho_2)$. We claim that $\gamma|_{[0,\rho]}$ is the unique length-minimizing curve between $\gamma(0)$ and $\gamma(\rho)$, up to reparameterization.

Let $\tilde u$ be a competitor for $\g|_{[0,\rho]}$ with $\End(\tilde u)=\End(u)$. Since $\rho<\rho_1$, Lemma~\ref{lem:cost} applies, $\theta\leq\frac1{12}$ (so that $h(\rho)\leq2$), and, by Lemma~\ref{lem:cost}(iii) and~\eqref{eq:rho1}, $\beta\leq C_0\rho^{2q-1}\leq1$. Assume by contradiction that $\beta>0$.

By Proposition~\ref{lem:variations}(i) and $\ell\leq L_0$, we have $\beta\leq\mathcal J[\kappa]$. We apply Lemma~\ref{lem:slicing} with $a(\xi,\eta)=\kappa(\xi)$, for which $\mathcal A(\xi,\eta)=\kappa(\xi)\eta$ and $|E_\kappa|\leq V|\kappa|$, and we use $\|V\|_\infty\leq2\beta$ (Lemma~\ref{lem:cost}(ii)) and $\int_{-3\rho}^{3\rho}|\kappa|\df\xi\leq2\theta$ (see the paragraph after~\eqref{eq:def-theta}). We get
\begin{equation}
\beta\leq\mathcal J[\kappa]\leq\int_0^{x_+}\kappa(\xi)Y(\xi)\df\xi+\|V\|_\infty\int_{-3\rho}^{3\rho}|\kappa(\xi)|\df\xi\leq\int_0^{x_+}\kappa(\xi)Y(\xi)\df\xi+4\theta\beta.
\end{equation}
Since $\kappa>0$ on $(0,+\infty)$, we deduce that, for all $\xi_0>0$,
\begin{equation}
\label{eq:split-ap}
(1-4\theta)\beta\leq \int_{(0,\xi_0)\cap(0,x_+)}\kappa(\xi)|Y(\xi)|\df\xi+\int_{\xi_0}^{x_+}(\kappa Y)_+(\xi)\df\xi\ceq I_1+I_2,
\end{equation}
where $(\kappa Y)_+\ceq\max\{\kappa Y,0\}$ and $I_2\ceq0$ if $\xi_0\geq x_+$. We choose
\begin{equation}
\label{eq:xi0-ap}
\xi_0\ceq(\mu\beta)^{\frac{1}{2q-1}}>0, \qquad\text{so that}\qquad \xi_0^{-1}\beta=\mu^{-\frac1{2q-1}}\beta^{\frac{2q-2}{2q-1}}\leq \nu_\rho,
\end{equation}
where the inequality follows from $\beta\leq C_0\rho^{2q-1}$. The rest of the proof consists of estimating $I_1$ and $I_2$.

\medskip

\emph{Estimate of $I_1$.} By Lemma~\ref{lem:near-degpoint-ap}(i), by~\eqref{eq:xi0-ap}, since $\Phi_1$ is nondecreasing, and since $\xi_0^{q-\frac12}=(\mu\beta)^{\frac12}$, we have
\begin{equation}
\label{eq:I1-ap}
I_1\leq\sqrt2\,\varphi''(1)\,h(\rho)^{\frac12}\,\Phi_1(\nu_\rho)\,\mu^{\frac12}\beta=\Upsilon_1(\rho)\beta.
\end{equation}

\medskip

\emph{Estimate of $I_2$.} If $\xi_0\geq x_+$, then $I_2=0$. Hence, we assume that $\xi_0<x_+$.

We first prove that
\begin{equation}
\label{eq:sign-ap}
g\big(\xi,Y(\xi)\big)\geq0, \quad \text{for all } \xi\in(\xi_0,x_+).
\end{equation}
Fix $\xi\in(\xi_0,x_+)$. By Lemma~\ref{lem:cost}(v) with $\tau=\tau^-(\xi)$, we have $|Y(\xi)|^2\le2h(\rho)(\xi+2\beta)\beta$. Since $\xi>\xi_0$, by~\eqref{eq:xi0-ap} we have $\beta=\mu^{-1}\xi_0^{2q-1}<\mu^{-1}\xi^{2q-1}$ and $2\beta\leq2\nu_\rho\xi_0<2\nu_\rho\xi$. Therefore,
\begin{equation}
|Y(\xi)|^2\leq 2h(\rho)(1+2\nu_\rho)\,\xi\,\beta\leq \frac{2h(\rho)(1+2\nu_\rho)}{\mu}\,\xi^{2q}\stackrel{\eqref{eq:rho2-ap}}{\leq}\eta_0^2\xi^{2q},
\end{equation}
that is, $|Y(\xi)|\leq\eta_0\xi^q$, and~\eqref{eq:sign-ap} follows from Lemma~\ref{lem:g-ap}(iii).

Next, let $\xi\in(\xi_0,x_+)$. If $Y(\xi)>0$, then Lemma~\ref{lem:g-ap}(ii) gives $Y(\xi)\leq m^{-\frac12}\xi^{-\frac{d-q}2}g(\xi,Y(\xi))^{\frac12}$, and, since $0<\kappa(\xi)\leq\varphi''(1)\xi^{q-2}$, we get
\begin{equation}
\label{eq:ptw-ap}
(\kappa Y)_+(\xi)\leq\varphi''(1)\,m^{-\frac12}\,\xi^{q-2-\frac{d-q}2}\,g\big(\xi,Y(\xi)\big)^{\frac12}.
\end{equation}
If $Y(\xi)\leq0$, then $(\kappa Y)_+(\xi)=0$ and~\eqref{eq:ptw-ap} holds by~\eqref{eq:sign-ap}. We integrate~\eqref{eq:ptw-ap} over $(\xi_0,x_+)$ and we use the Cauchy--Schwarz inequality. Since $2(q-2)-(d-q)=-1-\vartheta$ and $\vartheta>0$ by Assumption~\ref{a:Splus}(i), we have $\int_{\xi_0}^{+\infty}\xi^{-1-\vartheta}\df\xi=\vartheta^{-1}\xi_0^{-\vartheta}$, and we get
\begin{align}
I_2&\leq\varphi''(1)\,m^{-\frac12}\Big(\int_{\xi_0}^{x_+}\xi^{-1-\vartheta}\df\xi\Big)^{\frac12}\Big(\int_{\xi_0}^{x_+}g\big(\xi,Y(\xi)\big)\df\xi\Big)^{\frac12}
\\
&\leq\frac{\varphi''(1)\,\xi_0^{-\frac\vartheta2}}{(m\,\vartheta)^{\frac12}}\Big(\int_{\xi_0}^{x_+}g\big(\xi,Y(\xi)\big)\df\xi\Big)^{\frac12}.
\label{eq:I2-CS-ap}
\end{align}

We next estimate the last factor in~\eqref{eq:I2-CS-ap} by using the end-point constraint, through Proposition~\ref{prop:endpoint-ap}. Set
\begin{equation}
\xi_1\ceq(\mu_1\beta)^{\frac1{2q-1}}, \qquad \Omega\ceq[\xi_1,x_+)
\end{equation}
($\Omega=\emptyset$ if $\xi_1\geq x_+$). Since $\mu_1\geq\mu$, we have $\xi_1\geq\xi_0$, so that $\Omega\subset[\xi_0,x_+)\subset(0,x_+)$. Since $\mu_1\geq1$ and $\beta\leq1$, we have $\xi_1\geq\beta^{\frac1{2q-1}}\geq\beta$. We claim that $\Omega$ satisfies~\eqref{eq:ipotesi-Omega-ap}. Let $\xi\in\Omega$ and $|\eta|\leq2Z(\xi)$. By Definition~\ref{def:Lambda} and Lemma~\ref{lem:cost}(v), we have $Z(\xi)^2\leq2h(\rho)(\xi+2\beta)\beta$. Since $\beta\leq\xi_1\leq\xi$, $\beta=\mu_1^{-1}\xi_1^{2q-1}\leq\mu_1^{-1}\xi^{2q-1}$, and $h(\rho)\leq2$, we get $Z(\xi)^2\leq 12\,\mu_1^{-1}\xi^{2q}$. Hence
\begin{equation}
|\eta|\leq2Z(\xi)\leq 4\sqrt3\,\mu_1^{-\frac12}\xi^q\leq 8\mu_1^{-\frac12}\xi^q\leq\eta_0\xi^q,
\end{equation}
where in the last inequality we used $\mu_1\geq64\eta_0^{-2}$, and Lemma~\ref{lem:g-ap}(iii) gives $g(\xi,\eta)\geq0$. Therefore, we can apply Proposition~\ref{prop:endpoint-ap} with this set $\Omega$ and with the parameter $\epsilon$ fixed above, and we get
\begin{equation}
\label{eq:endpoint-applied-ap}
\begin{split}
\int_{0}^{x_+}g\big(\xi,Y(\xi)\big)\df\xi\leq{}&\epsilon\int_{\Omega}g\big(\xi,Y(\xi)\big)\df\xi+\frac{C_3}\epsilon\rho^{d-q}\beta^3
\\
&+\int_{(0,x_+)\setminus\Omega}V(\xi)\max_{\eta\in I_\xi}\big|A_1^\varphi(\xi,\eta)\big|\df\xi.
\end{split}
\end{equation}
Since $\Omega\subset[\xi_0,x_+)$, the interval $(0,x_+)$ is the union of the sets $\Omega$, $(0,\xi_0]$, and $(\xi_0,x_+)\setminus\Omega$, which are pairwise disjoint up to the point $\xi_0$. Therefore,~\eqref{eq:endpoint-applied-ap} gives
\begin{equation}
\begin{split}
&(1-\epsilon)\int_{\Omega}g\big(\xi,Y(\xi)\big)\df\xi+\int_{(\xi_0,x_+)\setminus\Omega}g\big(\xi,Y(\xi)\big)\df\xi
\\
&\qquad\leq-\int_0^{\xi_0}g\big(\xi,Y(\xi)\big)\df\xi+\frac{C_3}\epsilon\rho^{d-q}\beta^3+\int_{(0,x_+)\setminus\Omega}V(\xi)\max_{\eta\in I_\xi}\big|A_1^\varphi(\xi,\eta)\big|\df\xi.
\end{split}
\end{equation}
Since $g(\xi,Y(\xi))\geq0$ on $(\xi_0,x_+)\setminus\Omega$ by~\eqref{eq:sign-ap} and $1-\epsilon\leq1$, the left hand side is not smaller than $(1-\epsilon)\int_{\xi_0}^{x_+}g(\xi,Y(\xi))\df\xi$. Hence
\begin{equation}
\label{eq:endpoint-ap-2}
\begin{split}
(1-\epsilon)\int_{\xi_0}^{x_+}g\big(\xi,Y(\xi)\big)\df\xi\leq{} &\int_0^{\xi_0}\max\{-g(\xi,Y(\xi)),0\}\df\xi+\frac{C_3}\epsilon\rho^{d-q}\beta^3
\\
&+\int_{(0,x_+)\setminus\Omega}V(\xi)\max_{\eta\in I_\xi}\big|A_1^\varphi(\xi,\eta)\big|\df\xi.
\end{split}
\end{equation}

We estimate the last term in~\eqref{eq:endpoint-ap-2}. Let $\xi\in(0,x_+)\setminus\Omega$, so that $0<\xi<\xi_1$, and let $\eta\in I_\xi$. By Lemma~\ref{lem:cost}(v), $h(\rho)\leq2$, $\beta\leq\xi_1$, and $\beta=\mu_1^{-1}\xi_1^{2q-1}\leq\xi_1^{2q-1}$, we have $|\eta|^2\leq2h(\rho)(\xi+2\beta)\beta\leq12\,\xi_1^{2q}$, so that $|\eta|\leq4\xi_1^q$. Since $\varphi(\xi)=c\xi^q\leq c\xi_1^q$, we get $\|(\xi,\varphi(\xi)+\eta)\|_q\leq\xi_1+\big((c+4)\xi_1^q\big)^{\frac1q}=\big(1+(c+4)^{\frac1q}\big)\xi_1$, and~\eqref{eq:lem:g:item-iii} gives $|A_1^\varphi(\xi,\eta)|\leq C_4\xi_1^d$. Consequently, by Lemma~\ref{lem:cost}(ii), we have
\begin{equation}
\label{eq:terzo-ap}
\begin{split}
\int_{(0,x_+)\setminus\Omega}V(\xi)\max_{\eta\in I_\xi}\big|A_1^\varphi(\xi,\eta)\big|\df\xi&\leq C_4\xi_1^d\int_\R V(\xi)\df\xi
\\
&\leq4C_4\xi_1^d\beta^2=4C_4\mu_1^{\frac d{2q-1}}\beta^{2+\frac d{2q-1}}.
\end{split}
\end{equation}
We estimate the first term in the right hand side of~\eqref{eq:endpoint-ap-2} with Lemma~\ref{lem:near-degpoint-ap}(ii) (recall that $\xi_0<x_+$), \eqref{eq:xi0-ap}, and the monotonicity of $\Phi_2$, obtaining
\begin{equation}
\label{eq:neg-ap}
\int_0^{\xi_0}\max\{-g(\xi,Y(\xi)),0\}\df\xi\leq(2h(\rho))^{\frac p2}M_g\,\Phi_2(\nu_\rho)\,\xi_0^{e}\beta^{\frac p2}.
\end{equation}
Combining~\eqref{eq:I2-CS-ap}, \eqref{eq:endpoint-ap-2}, \eqref{eq:terzo-ap} and~\eqref{eq:neg-ap}, and using $\sqrt{a+b+c}\leq\sqrt a+\sqrt b+\sqrt c$ for $a,b,c\geq0$, we get
\begin{equation}
\label{eq:I2-quasi-ap}
\begin{split}
I_2\leq{}&\frac{\varphi''(1)\,\xi_0^{-\frac\vartheta2}}{(m\,\vartheta\,(1-\epsilon))^{\frac12}}\Big((2h(\rho))^{\frac p4}\big(M_g\Phi_2(\nu_\rho)\big)^{\frac12}\xi_0^{\frac e2}\beta^{\frac p4}
\\
&+\Big(\frac{C_3}{\epsilon}\Big)^{\frac12}\rho^{\frac{d-q}2}\beta^{\frac32}+2C_4^{\frac12}\mu_1^{\frac d{4q-2}}\beta^{1+\frac d{4q-2}}\Big).
\end{split}
\end{equation}
We now use the choice of $\xi_0$ in~\eqref{eq:xi0-ap}. Since $e-\vartheta=\frac{(2q-1)(4-p)}2$, we have
\begin{equation}
\xi_0^{\frac{e-\vartheta}2}\beta^{\frac p4}=(\mu\beta)^{\frac{4-p}4}\beta^{\frac p4}=\mu^{\frac{4-p}4}\beta.
\end{equation}
Moreover, $\xi_0^{-\frac\vartheta2}=\mu^{-\frac\vartheta{4q-2}}\beta^{-\frac\vartheta{4q-2}}$ and, since $\vartheta=d-3q+3$,
\begin{equation}
\frac32-\frac{\vartheta}{4q-2}=1+\frac{5q-4-d}{4q-2}, \qquad 1+\frac{d-\vartheta}{4q-2}=1+\frac{3q-3}{4q-2}.
\end{equation}
The exponents $\frac{5q-4-d}{4q-2}$ and $\frac{3q-3}{4q-2}$ are nonnegative, since $d-q\leq4q-4$ and $q>1$. Thus, using $\beta\leq C_0\rho^{2q-1}$ and $\frac{d-q}2+\frac{5q-4-d}2=2q-2$, we get
\begin{equation}
\rho^{\frac{d-q}2}\beta^{\frac{5q-4-d}{4q-2}}\leq C_0^{\frac{5q-4-d}{4q-2}}\rho^{2q-2},\qquad \beta^{\frac{3q-3}{4q-2}}\leq C_0^{\frac{3q-3}{4q-2}}\rho^{\frac{3q-3}2}.
\end{equation}
Substituting these identities and inequalities into~\eqref{eq:I2-quasi-ap}, and recalling the definitions of $\Upsilon_2$ and $\Upsilon_3$ in~\eqref{eq:def-Upsilon-i-ap}, we obtain
\begin{equation}
\label{eq:I2-ap}
I_2\leq\big(\Upsilon_2(\rho)+\Upsilon_3(\rho)\big)\beta.
\end{equation}

\medskip

\emph{Conclusion.} Combining~\eqref{eq:split-ap}, \eqref{eq:I1-ap}, and~\eqref{eq:I2-ap} (which holds trivially if $\xi_0\geq x_+$), and using~\eqref{eq:rho2-ap}, we get
\begin{equation}
(1-4\theta)\beta\leq\big(\Upsilon_1(\rho)+\Upsilon_2(\rho)+\Upsilon_3(\rho)\big)\beta<(1-4\theta)\beta.
\end{equation}
Since $\beta>0$, this is a contradiction. Hence $\beta=0$ and, by Proposition~\ref{lem:variations}(iii), $\ell=L_0$ and $\tilde u=u$. Since every horizontal curve joining $\g(0)$ to $\g(\rho)$ with length at most $\rho$ is, after an arc-length reparameterization, a competitor for $\g|_{[0,\rho]}$ with the same end-point, this proves the claim.
\end{proof}

\subsection{A non-$C^1$ isolated minimizer}
\label{ex:roberto}

This is the example we first discussed with Roberto Monti in 2024. For this reason, we decided to call it ``the curve of Roberto''. On $\R^3$ we consider the sub-Riemannian structure with orthonormal frame~\eqref{eq:frame}, where
\begin{equation}
A\ceq x_1x_2^2-\frac{x_1^4}4, \qquad\text{so that}\qquad A_1=x_2^2-x_1^3, \qquad X_2=\partial_2+\Big(x_1x_2^2-\frac{x_1^4}4\Big)\partial_3.
\end{equation}
The polynomial $A_1$ satisfies Assumption~\ref{a:homogeneous} with $q=\frac32$ and $d=3$. We have $A_1(1,1)=0$, while $A_1(-1,c_-)=c_-^2+1\neq0$ for every $c_-\in\R$. We take $c=1$ and $c_-=0$, so that $\I=[0,+\infty)$ (see Definition~\ref{def:I}) and $\varphi(x)=x^{\frac32}$ for $x\geq0$: the projection of $\g|_{[0,+\infty)}$ is the arc-length parameterization of the curve $\{x_2=x_1^{3/2},\ x_1\geq0\}$.

\begin{proposition}[The curve of Roberto]
\label{prop:roberto-ap}
Let $A\ceq x_1x_2^2-\frac{x_1^4}4$, and let $\g$ be the curve of Definition~\ref{def:gamma} with $q=\frac32$, $c=1$, and $c_-=0$. Then
\begin{enumerate}[label=\textup{(\roman*)}]
\item there is $\rho>0$ such that $\g|_{[0,\rho]}$ is the unique length-minimizing curve between $\g(0)$ and $\g(\rho)$, up to reparameterization;
\item Assumption~\ref{a:C1isolata}(i) does not hold, so that $\g$ is not $C^1$-isolated;
\item for every $t>0$, the curve $\pi\g|_{[0,t]}$ is of class $C^1$ but has no regular parameterization of class $C^2$.
\end{enumerate}
\end{proposition}

\begin{proof}
(i) We check the assumptions of Theorem~\ref{thm:one-arc-difficile}. The curve $\g|_{[0,+\infty)}$ is abnormal, since $A_1(\xi,\xi^{3/2})=0$ for all $\xi\geq0$. Assumption~\ref{a:homogeneous} holds with $q=\frac32$ and $d=3$, and $d-q=\frac32\leq2=4q-4$. Since $\partial_2A_1(1,1)=2$, we have $\sigma_0=1$ and
\begin{equation}
g(1,\eta)=\int_0^\eta\big((1+\zeta)^2-1\big)\df\zeta=\eta^2+\frac{\eta^3}3=\frac{\eta^2(\eta+3)}3, \qquad \eta\in\R.
\end{equation}
We check Assumption~\ref{a:Splus} with $\eta_0\ceq\frac52$, $p\ceq3$, and $M_g\ceq\frac13$.
\begin{itemize}
\item[(i)] We have $d=3>\frac32=3q-3$.
\item[(ii)] We have $g(1,\eta)>0$ for all $\eta\in(-3,+\infty)\setminus\{0\}$, and in particular for all $\eta\in[-\frac52,+\infty)\setminus\{0\}$.
\item[(iii)] We have $d+q(1-p)=0>-1$ and, for all $\eta<0$, $g(1,\eta)\geq\frac{\eta^3}3=-M_g|\eta|^p$.
\item[(iv)] We have $m=\inf_{\eta>0}\big(1+\frac\eta3\big)=1$, $\vartheta=d-3q+3=\frac32$, $e=0+\frac32+1=\frac52$, and $\varphi''(1)=q(q-1)c=\frac34$. Hence
\begin{equation}
\Upsilon_*=\frac{4\cdot\frac34}{2\cdot\frac52}+2\cdot\frac34\Big(\frac{1/3}{1\cdot\frac32\cdot\frac52}\Big)^{\frac12}\Big(\frac52\Big)^{-\frac12}=\frac35+\frac32\Big(\frac{8}{225}\Big)^{\frac12}=\frac{3+\sqrt2}5<1 .
\end{equation}
\end{itemize}
Thus Theorem~\ref{thm:one-arc-difficile} applies, and (i) follows.

(ii) We have $g(1,-4)=-\frac{16}3<0$.

(iii) The curve $\pi\g|_{[0,t]}$ is the arc-length parameterization of the graph of $\varphi|_{[0,\g_1(t)]}$, and $\varphi\in C^1([0,+\infty))$. By~\eqref{eq:kappapiccolo}, the curvature of $\pi\g$ at the point $(\xi,\varphi(\xi))$, $\xi>0$, is
\begin{equation}
\kappa(\xi)=\frac34\,\xi^{-\frac12}\Big(1+\frac94\,\xi\Big)^{-\frac32},
\end{equation}
which tends to $+\infty$ as $\xi\to0^+$. Since the curvature of a regular plane curve of class $C^2$ on a compact interval is a continuous function of the parameter, and it does not depend on the regular parameterization up to its sign, $\pi\g|_{[0,t]}$ has no regular parameterization of class $C^2$.
\end{proof}

\bibliographystyle{plain}
\bibliography{Biblio}

@misc{RSS25,
      title={Interior singularity and branching of geodesics in real-analytic sub-Riemannian manifolds}, 
      author={Tommaso Rossi and Alec Jacopo Almo Schiavoni Piazza and Alessandro Socionovo},
      year={2026},
      eprint={2603.23068},
      archivePrefix={arXiv},
      primaryClass={math.DG},
      url={https://arxiv.org/abs/2603.23068}, 
}

@article{BLP24,
  author  = {Bravo-Doddoli, Alejandro and Le Donne, Enrico and Paddeu, Nicola},
  title   = {Symplectic Reduction of the Sub-Riemannian Geodesic Flow
             for Metabelian Nilpotent Groups},
  journal = {Geometric Mechanics},
  volume  = {1},
  number  = {1},
  pages   = {2450002},
  year    = {2024},
  doi     = {10.1142/S2972458924500023}
}

@article{AgrachevSarychev1995,
  author  = {Agrachev, Andrei A. and Sarychev, Andrey V.},
  title   = {Strong Minimality of Abnormal Geodesics for 2-Distributions},
  journal = {Journal of Dynamical and Control Systems},
  volume  = {1},
  number  = {2},
  pages   = {139--176},
  year    = {1995}
}

@misc{CLN26,
      title={Carnot geodesics with H\"older controls}, 
      author={Nicola Cavallucci and Enrico Le Donne and Sebastiano Nicolussi Golo},
      year={2026},
      eprint={2610.38481},
      archivePrefix={arXiv},
      primaryClass={math.DG},
      url={https://arxiv.org/abs/2610.38481}, 
}

@article {S25,
    AUTHOR = {Socionovo, Alessandro},
     TITLE = {Sharp regularity of sub-{R}iemannian length-minimizing curves},
   JOURNAL = {Preprint arXiv},
  FJOURNAL = {},
    VOLUME = {},
      YEAR = {2025},
    NUMBER = {},
     PAGES = {},
      ISSN = {},
   MRCLASS = {},
  MRNUMBER = {},
       DOI = {},
       URL = {},
}

@article {Str89,
    AUTHOR = {Strichartz, Robert S.},
     TITLE = {Corrections to: Sub-{R}iemannian geometry},
   JOURNAL = {J. Differential Geom.},
  FJOURNAL = {},
    VOLUME = {30},
      YEAR = {1989},
    NUMBER = {2},
     PAGES = {595-596},
      ISSN = {},
   MRCLASS = {},
  MRNUMBER = {},
       DOI = {10.4310/jdg/1214443604},
       URL = {},
}

@article {Str86,
    AUTHOR = {Strichartz, Robert S.},
     TITLE = {Sub-{R}iemannian geometry},
   JOURNAL = {J. Differential Geom.},
  FJOURNAL = {},
    VOLUME = {24},
      YEAR = {1986},
    NUMBER = {2},
     PAGES = {221-263},
      ISSN = {},
   MRCLASS = {},
  MRNUMBER = {},
       DOI = {10.4310/jdg/1214440436},
       URL = {},
}

@article {LPS24,
    AUTHOR = {Le Donne, Enrico and Paddeu, Nicola and Socionovo, Alessandro},
     TITLE = {Metabelian distributions and ${C}^1$ regularity of sub-Riemannian geodesics},
   JOURNAL = {Preprint arXiv},
  FJOURNAL = {},
    VOLUME = {},
      YEAR = {2024},
    NUMBER = {},
     PAGES = {},
      ISSN = {},
   MRCLASS = {},
  MRNUMBER = {},
       DOI = {.},
       URL = {},
}

@misc{libro_Enrico,
      title={Metric Lie Groups. Carnot-Carath\'eodory spaces from the homogeneous viewpoint}, 
      author={Enrico Le Donne},
      year={2024},
      eprint={2410.07291},
      archivePrefix={arXiv},
      primaryClass={math.DG},
      url={https://arxiv.org/abs/2410.07291}, 
}

@article {CJMRSSS25,
    AUTHOR = {Chitour, Yacine and Jean, Frédéric and Monti, Roberto and Rifford, Ludovic and Sacchelli, Ludovic and Sigalotti, Mario and Socionovo, Alessandro},
     TITLE = {Not all sub-{R}iemannian minimizing geodesics are smooth},
   JOURNAL = {Preprint arXiv},
  FJOURNAL = {},
    VOLUME = {},
      YEAR = {2025},
    NUMBER = {},
     PAGES = {},
      ISSN = {},
   MRCLASS = {},
  MRNUMBER = {},
       DOI = {.},
       URL = {},
}

@book {Mon02,
    AUTHOR = {Montgomery, Richard},
     TITLE = {A tour of subriemannian geometries, their geodesics and
              applications},
    SERIES = {Mathematical Surveys and Monographs},
    VOLUME = {91},
 PUBLISHER = {American Mathematical Society, Providence, RI},
      YEAR = {2002},
     PAGES = {xx+259},
      ISBN = {0-8218-1391-9},
   MRCLASS = {53C17 (37J99 53C60 58E10 70G45 70H05)},
  MRNUMBER = {1867362},
MRREVIEWER = {Andrey V. Sarychev},
       DOI = {10.1090/surv/091},
       URL = {https://doi.org/10.1090/surv/091},
}

@article {LS95,
    AUTHOR = {Liu, Wensheng and Sussman, H\'{e}ctor J.},
     TITLE = {Shortest paths for sub-{R}iemannian metrics on rank-two
              distributions},
   JOURNAL = {Mem. Amer. Math. Soc.},
  FJOURNAL = {Memoirs of the American Mathematical Society},
    VOLUME = {118},
      YEAR = {1995},
    NUMBER = {564},
     PAGES = {x+104},
      ISSN = {0065-9266},
   MRCLASS = {53C22 (49K15 58E10)},
  MRNUMBER = {1303093},
MRREVIEWER = {Constantin Udri\c{s}te},
       DOI = {10.1090/memo/0564},
       URL = {https://doi.org/10.1090/memo/0564},
}

@article {Mon94,
    AUTHOR = {Montgomery, Richard},
     TITLE = {Abnormal minimizers},
   JOURNAL = {SIAM J. Control Optim.},
  FJOURNAL = {SIAM Journal on Control and Optimization},
    VOLUME = {32},
      YEAR = {1994},
    NUMBER = {6},
     PAGES = {1605--1620},
      ISSN = {0363-0129},
   MRCLASS = {49J15 (49K40 49Q20 58E25)},
  MRNUMBER = {1297101},
MRREVIEWER = {Constantin Udri\c{s}te},
       DOI = {10.1137/S0363012993244945},
       URL = {https://doi.org/10.1137/S0363012993244945},
}

\end{document}